\documentclass[10pt,a4paper]{amsart}
\usepackage[T1]{fontenc}
\usepackage{times}
\usepackage[left=3.3cm,right=3.3cm,top=3.7cm,bottom=3.2cm]{geometry}
\renewcommand{\baselinestretch}{1.03}
\usepackage{amsmath,amssymb,mathrsfs,mathtools}
\usepackage{esint}
\usepackage{microtype}
\usepackage[hidelinks]{hyperref}
\hypersetup{bookmarksdepth=2}
\hypersetup{pdftitle={G\aa rding inequalities, uniqueness and full regularity for small data},pdfauthor={Judith Campos Cordero and Jan Kristensen}}
\newtheorem{theorem}{Theorem}[section]
\newtheorem{proposition}[theorem]{Proposition}
\newtheorem{lemma}[theorem]{Lemma}
\newtheorem{corollary}[theorem]{Corollary}
\newtheorem{introtheorem}{Theorem}

\theoremstyle{definition}

\theoremstyle{remark}
\newtheorem{remark}[theorem]{Remark}
\numberwithin{equation}{section}
\newcommand{\R}{\mathbb{R}}
\newcommand{\M}{\R^{N\times n}}
\newcommand{\F}{\mathbf{F}}
\newcommand{\G}{\mathbf{G}}
\newcommand{\dd}{\,\mathrm dx}
\newcommand{\loc}{\mathrm{loc}}
\newcommand{\qc}{\mathrm{qc}}
\newcommand{\cE}{\mathcal E}
\newcommand{\cJ}{\mathcal J}
\newcommand{\norm}[1]{\left\|#1\right\|}
\DeclareMathOperator{\diver}{div}
\DeclareMathOperator{\diam}{diam}
\DeclareMathOperator{\dist}{dist}

\author[J.~Campos Cordero]{Judith Campos Cordero}
\address{Departamento de Matem\'{a}ticas, Facultad de Ciencias, Universidad Nacional Aut\'{o}noma de M\'{e}xico, Circuito exterior s/n, Ciudad Universitaria, C.P. 04510, Ciudad de M\'{e}xico, M\'{e}xico}
\email{judith@ciencias.unam.mx}
\author[J.~Kristensen]{Jan Kristensen}
\address{Mathematical Institute, Andrew Wiles Building, University of Oxford, Oxford OX2 6GG, United Kingdom}
\email{kristens@maths.ox.ac.uk}
\title[Uniqueness and full regularity for small data]{G\aa rding inequalities, uniqueness\\ and full regularity for small data}
\date{16 December 2026}
\begin{document}
\begin{abstract}
We study the Dirichlet problem for strongly quasiconvex variational integrals. At a weak extremal we form the nonlinear Rayleigh quotient by dividing the energy increment by the squared $\mathrm L^2$ distance from the extremal. Under quadratic growth, a nonlinear G\aa rding inequality and a bound on stress increments, the minimum of this quotient at prescribed distance $t$ tends to half the lowest eigenvalue of the second variation as $t\downarrow0$. A higher integrability estimate uniform in $t$ gives a quantitative criterion for uniqueness. Quasiconvex surgery allows comparisons between maps with a prescribed gradient bound without growth assumptions.

For integrands with bounded, uniformly continuous Hessian we prove a global $\varepsilon$-regularity result. A small Lipschitz perturbation of affine boundary values and a small body force in $\mathrm L^q$, $q>n$, give a unique minimizer whose gradient is locally H\"older continuous throughout a smooth bounded domain. The estimates are uniform in the affine map and allow logarithmic growth of the gradient at the boundary. For small boundary perturbations of size $H$ in $\mathrm C^b$, $1/2<b<1$, and zero force, we obtain regularity at distances greater than $CH^{1/(1-b)}$ from the boundary and
GPT Astra 6.3 shows that this order is sharp. Finally, under quadratic growth alone, GPT Astra 6.3 gives a planar example of a smooth uniformly convex integrand whose minimizer has polynomial boundary values and an unbounded gradient.
\end{abstract}
\maketitle
\enlargethispage{3pt}
\tableofcontents

\section{Introduction}
For a strongly quasiconvex variational integral, as in \eqref{intro-strong-qc} below, the Dirichlet problem with affine boundary values and no body force has a particularly simple solution. The affine map is the unique minimizer, and the difference in energy controls the squared $\mathrm L^2$ distance between the gradients of the competitor and the minimizer. How much can we perturb the data and still have a minimizer which is regular throughout the domain? When is the minimizer unique?

To answer the regularity question we estimate the mean oscillation of the gradient on balls of all sufficiently small radii. For uniqueness we first suppose that a solution of the Euler--Lagrange equation is given. What is the least energy increment at a prescribed $\mathrm L^2$ distance from this solution? This leads us to a nonlinear Rayleigh quotient.

We shall also deduce uniqueness and regularity from assumptions on the data alone. A difficulty here is that even for the Dirichlet integral $\int_\Omega |Dv|^2\dd$, a small Lipschitz perturbation of affine boundary values need not give a Lipschitz minimizer (see p.~\pageref{harmonic-comparison-examples}).

Let $n,N\geq2$, and let $\Omega\subset\R^n$ be a bounded domain, that is, a bounded connected open set. We consider the Dirichlet problem for
\begin{equation}\label{energy-intro}
 \cE_f(v)=\int_\Omega \F(Dv)\dd+\int_\Omega f\cdot v\dd,
 \qquad v\in \mathrm{W}^{1,2}_g(\Omega,\R^N):=g|_\Omega+\mathrm{W}^{1,2}_0(\Omega,\R^N),
\end{equation}
where $g\in\mathrm W^{1,2}_{\loc}(\R^n,\R^N)$, $f\in\mathrm L^2(\Omega,\R^N)$ and $\F\colon\R^{N\times n}\to\R$ is of class $\mathrm C^2$. Here $Dv$ denotes the matrix of weak first derivatives of $v$, and $\mathrm W^{1,2}_0$ is the closure of the smooth compactly supported maps in $\mathrm W^{1,2}$. Thus the boundary condition makes sense without any regularity assumption on $\partial\Omega$. We refer to Section~\ref{sec:space-conventions}, p.~\pageref{sec:space-conventions}, for our notation concerning function spaces and traces. Norms without indication of a domain are taken over $\Omega$.

We call $u\in\mathrm W^{1,2}_g(\Omega,\R^N)$ a \emph{minimizer} if $\cE_f(u)\leq\cE_f(v)$ for all $v$ in this class, and a \emph{weak extremal} if it satisfies the Euler--Lagrange equation
\begin{equation}\label{intro-extremal}
 \int_\Omega\F'(Du):D\psi\dd+\int_\Omega f\cdot\psi\dd=0
 \qquad\bigl(\psi\in\mathrm{W}^{1,2}_0(\Omega,\R^N)\bigr).
\end{equation}
The colon denotes the Euclidean inner product of matrices. We call $\F'(Du)$ the stress at $u$. We write $\cE_0$ for the unforced problem, in which $f=0$.

Unless otherwise indicated we assume that $\|\F''\|_\infty\leq L$ and that $\F$ is \emph{strongly quasiconvex}, in the sense that for some $\ell>0$
\begin{equation}\label{intro-strong-qc}
 \int_Q\bigl(\F(A+D\psi)-\F(A)\bigr)\dd
 \geq\ell\int_Q|D\psi|^2\dd
\end{equation}
for every $A\in\R^{N\times n}$, every cube $Q\subset\R^n$ and every $\psi\in\mathrm W^{1,2}_0(Q,\R^N)$. With $\ell=0$ this is Morrey's condition of quasiconvexity~\cite{Morrey52}. Several of our results require only the \emph{natural quadratic growth} condition $|\F(X)|\leq L(1+|X|^2)$ in place of the bound on $\F''$. Under either hypothesis a minimizer exists and is a weak extremal. For the role of the Dirichlet condition when $\F$ can change sign we refer to Chen and the second author~\cite{CK17} and to Section~\ref{sec:prelim} below.

Indeed, for $a(x)=Ax+c$, extension of $v-a$ by zero to a cube containing $\Omega$ gives
\[
 \cE_0(v)-\cE_0(a)\geq\ell\|Dv-A\|_2^2
 \qquad(v\in\mathrm W^{1,2}_a(\Omega,\R^N)).
\]
This is the estimate we wish to retain. Uniqueness of \emph{extremals} for affine boundary values is a different question, studied on star-shaped domains by Knops and Stuart~\cite{KnopsStuart} and by Taheri~\cite{Taheri03}. In the latter work one also considers stationarity under inner variations, i.e.\ vanishing of the first derivative at $t=0$ of the energy of $u(x+t\eta(x))$ for every $\eta\in\mathrm C^\infty_c(\Omega,\R^n)$.

For nonaffine boundary values even two distinct minimizers can both be analytic up to the boundary. In the proof of their Theorem~5.1, Lawson and Osserman~\cite{LO77} construct two area-minimizing disks spanning the same curve, both graphs over the unit disk. Spadaro~\cite{Spadaro} gives a simpler construction and modifies the area integrand so as to obtain a \emph{strongly polyconvex} integrand with the same two minimizers. This means that for some $t>0$ the function $\F(X)-t|X|^2$ is a convex function of the minors of $X$, including its entries. Spadaro uses the term strict polyconvexity. Strong polyconvexity implies \eqref{intro-strong-qc} with $\ell=t$ under quadratic growth, since the integral of each minor is unchanged by smooth compactly supported perturbations of an affine map. The area integrand $\sqrt{1+|X|^2+(\det X)^2}$ on $\R^{2\times2}$ itself cannot be strongly polyconvex, since it grows only linearly along rays through matrices of rank one.

The observation underlying the modification is that one is free to increase the integrand outside a ball containing both gradient ranges. Applying the same observation once more, now with the majorant in Proposition~\ref{majorant-surgery}, we may even take the integrand to be quadratic outside a ball. Indeed the smooth maximum used there preserves polyconvexity after subtraction of a common quadratic term. Thus the nonuniqueness occurs within the hypotheses of this paper.

\smallskip\noindent\textit{The G\aa rding inequality.}\par\nobreak

For $A\in\R^{N\times n}$ we introduce the \emph{shifted integrand}
\[
 \F_A(Z)=\F(A+Z)-\F(A)-\F'(A):Z
\]
and consider a \emph{nonlinear G\aa rding inequality at $u$}, by which we mean an estimate of the form
\begin{equation}\label{intro-garding}
 \int_\Omega\F_{Du}(D\varphi)\dd
 \geq a\|D\varphi\|_2^2-b\|\varphi\|_2^2
 \qquad\bigl(\varphi\in\mathrm{W}^{1,2}_0(\Omega,\R^N)\bigr),
\end{equation}
with $a>0$ and $b\geq0$. The inequality makes sense also when $u$ is not an extremal.

In her doctoral thesis~\cite{CamposThesis} the first author proved a nonlinear G\aa rding inequality and used it to establish a new proof of the sufficiency result for strong local minimizers of Grabovsky and Mengesha \cite{GM}. See also \cite{CamposJFA} and her work with Koumatos \cite{CampKoum}. Her proof by contradiction provided the model for the argument of Koumatos and Spirito~\cite{KS19}, who used a G\aa rding-type inequality in quasiconvex elastodynamics to show that an admissible measure-valued solution agrees with a strong solution with the same initial data for as long as the latter exists. Koumatos and Vikelis~\cite{KoVi} also used a G\aa rding inequality for their uniqueness argument under differential constraints. 

We give a direct proof of \eqref{intro-garding} for $u\in\mathrm C^1(\overline\Omega,\R^N)$ under natural quadratic growth. We freeze $Du$ on cubes and average over translations of the partition. If $\F''$ is bounded and uniformly continuous, the constants can be chosen in terms of a modulus of continuity of $Du$, independently of its supremum norm (Theorem~\ref{garding}, p.~\pageref{garding}). Here a modulus of continuity of a map $v$ is a nondecreasing function $m$ with $m(0+)=m(0)=0$ and $|v(x)-v(y)|\leq m(|x-y|)$. A bound on $\|Du\|_\infty$ alone does not suffice for uniformity. In fact, even a unique Lipschitz minimizer need not satisfy \eqref{intro-garding}, as we explain below.

Standard spectral properties of the Dirichlet Laplacian on $\Omega$ provide a useful interpretation of \eqref{intro-garding}. Removing finitely many eigenfunction components leaves a closed subspace $Z$ of finite codimension in $\mathrm W^{1,2}_0(\Omega,\R^N)$ on which
\[
 \cE_f(u+\varphi)\geq \cE_f(u)+\cE_f'(u)[\varphi]+c\|D\varphi\|_2^2
 \qquad(\varphi\in Z)
\]
for some $c>0$. Here the first variation $\cE_f'(u)[\varphi]$ is the left side of \eqref{intro-extremal} with $\psi=\varphi$. We say that the integral is \emph{convex at $u$ along $Z$} if this inequality holds with $c=0$. For the spectral estimate see Corollary~\ref{finite-modes}. Kalayanamit~\cite[Chapter~4, Propositions~4.16 and~4.31]{Kalayanamit} discusses an earlier version of our argument and treats integrands of $p$-growth.

Requiring this inequality with $c=0$ at every $u$ and in every zero boundary direction amounts to \emph{functional convexity}, i.e.\ convexity of the integral on each Dirichlet class. Under our standing assumptions we have shown, jointly with Kirchheim and Kol\'a\v r~\cite[Theorem~1.4]{CCKK}, that if functional convexity fails, then for any given $g$ and any nonempty open $U\subset\Omega$ there is an $f\in\mathrm C^\infty_c(U,\R^N)$ for which \eqref{energy-intro} has at least two minimizers differing on $U$.

\smallskip\noindent\textit{Nonlinear Rayleigh quotients.}
The difficulty in deducing minimality from \eqref{intro-garding} at an extremal lies in the term $b\|\varphi\|_2^2$. We therefore prescribe the $\mathrm L^2$ norm of the variation. For $t>0$ put
\begin{equation}\label{intro-rayleigh}
 \lambda_u(t)=\inf_{\varphi\in\mathcal S}
 \int_\Omega t^{-2}\F_{Du}(tD\varphi)\dd,
 \qquad
 \mathcal S=\{\varphi\in\mathrm{W}^{1,2}_0(\Omega,\R^N):\|\varphi\|_2=1\}.
\end{equation}
We call $t$ the \emph{amplitude}, $\lambda_u(t)$ the \emph{Rayleigh value at amplitude $t$} and a map $\varphi_t\in\mathcal S$ attaining the infimum a \emph{normalized minimizer}. At an extremal, $t^2\lambda_u(t)$ is the least change in energy among competitors at $\mathrm L^2$ distance $t$ from $u$.

Nonlinear Rayleigh quotients for the $p$-Dirichlet integral were studied by de Th\'elin~\cite{Thelin84,Thelin86} and subsequently by Lindqvist~\cite{Lindqvist93}. There the quotient is invariant under multiplication by a nonzero constant. For a nonhomogeneous scalar problem Fern\'andez Bonder and Salort~\cite{FBS} study the minimum of $\int_\Omega\Phi(|Dv|)\dd$ at prescribed $\int_\Omega\Phi(|v|)\dd$, with $\Phi$ convex. In \eqref{intro-rayleigh} the constraint is always quadratic and the energy increment at a nonaffine map can have either sign. We first consider the passage from this increment to the second variation, that is, the integral of $\F''(Du)[D\varphi,D\varphi]$.

For the global higher integrability estimate we use the following \emph{exterior density condition}\phantomsection\label{intro-exterior-density}. For some $\delta,r_*>0$,
\begin{equation*}
 |B_r(x)\setminus\Omega|\geq\delta |B_r(x)|
 \qquad(x\in\partial\Omega,\ 0<r<r_*).
\end{equation*}
Here $B_r(x)$ denotes the open ball of radius $r$ about $x$. Every bounded Lipschitz domain satisfies this condition.
\begin{introtheorem}[Rayleigh values]\label{intro-thm-rayleigh}
Let $\F\in\mathrm C^2(\R^{N\times n})$ satisfy \eqref{intro-strong-qc} and $|\F(X)|\leq L(1+|X|^2)$. For every $u\in\mathrm W^{1,2}(\Omega,\R^N)$ and every $t>0$ the infimum in \eqref{intro-rayleigh} is finite and attained. Moreover $\lambda_u$ is locally Lipschitz on $(0,\infty)$.

Assume in addition that \eqref{intro-garding} holds at $u$ with constants $a,b$ and that, for some $H<\infty$,
\[
 |\F'(Du(x)+Z)-\F'(Du(x))|\leq H|Z|
 \qquad\text{for a.e. }x\in\Omega\text{ and all } Z\in\R^{N\times n}.
\]
Then
\[
 \lim_{t\downarrow0}\lambda_u(t)=\lambda_u(0)
 :=\min_{\varphi\in\mathcal S}\frac12
       \int_\Omega\F''(Du)[D\varphi,D\varphi]\dd .
\]
For every sequence $t_j\downarrow0$, any sequence $(\varphi_{t_j})$ of normalized minimizers has a subsequence converging strongly in $\mathrm W^{1,2}$ to a minimizer defining $\lambda_u(0)$. If, in addition, $\Omega$ satisfies the exterior density condition, there are $p>2$ and $K<\infty$, depending only on $n,N,\Omega,H,a,b$, such that every normalized minimizer $\varphi_t$ of \eqref{intro-rayleigh} satisfies $\|D\varphi_t\|_p\leq K\|D\varphi_t\|_2$.
\end{introtheorem}

For a fixed $\varphi$ the limit follows from Taylor's formula and dominated convergence. In taking the infimum one has to allow for concentration of the gradients of the minimizing maps. In Section~\ref{sec:rayleigh} we expand only in the direction of their weak limit and apply \eqref{intro-garding} to the remainder. The bound on stress increments holds if $\F''$ is bounded or if $Du$ is bounded (Lemma~\ref{bounded-base-estimates}). Without it the limit can be $+\infty$ even for a smooth uniformly convex integrand, i.e.\ one whose Hessian dominates a positive multiple of the identity. In this example (Proposition~\ref{rayleigh-infinite-limit}) the reference map is not assumed to be an extremal.

At a weak extremal the exact identity
\begin{equation}\label{intro-energy-identity}
 \cE_f(u+\psi)-\cE_f(u)=\int_\Omega\F_{Du}(D\psi)\dd
\end{equation}
shows, in view of attainment, that $u$ is the unique minimizer if and only if $\lambda_u(t)>0$ for every $t>0$. Under the hypotheses for the limit in Theorem~\ref{intro-thm-rayleigh}, uniqueness together with $\lambda_u(0)>0$ is equivalent to a quadratic energy gap $\cE_f(u+\psi)-\cE_f(u)\geq c\|D\psi\|_2^2$ for all zero boundary variations, with $c>0$ (p.~\pageref{rayleigh-gap-equivalence}). The condition $\lambda_u(0)>0$ by itself gives this gap for all competitors sufficiently close to $u$ in $\mathrm L^2$, again in connection with the theory of sufficient conditions at smooth extremals established by Grabovsky and Mengesha~\cite{GM}.

\smallskip\noindent\textit{Uniqueness near an affine map.}
In her doctoral thesis, the first author established uniqueness of minimizers for small Dirichlet data. For integrands of $p$-growth, that is, $|\F(X)|\leq C(1+|X|^p)$, the smallness was imposed on $\|Dg\|_{\mathrm L^p}$ subject to a fixed bound on $\|Dg\|_{\mathrm C^{0,\alpha}}$.

We next ask for a condition ensuring positivity of $\lambda_u(t)$ simultaneously for all $t$. Denote by $\mu_1$ the first eigenvalue of the Dirichlet Laplacian on $\Omega$, so that
\[
 \mu_1=\inf_{0\ne\psi\in\mathrm{W}^{1,2}_0(\Omega,\R^N)}
       \frac{\|D\psi\|_2^2}{\|\psi\|_2^2}>0.
\]
Thus $\mu_1^{-1}$ is the best constant in the squared Poincar\'e inequality. For a bounded Hessian we express uniform continuity by
\begin{equation}\label{intro-hessian-modulus}
 |\F''(A)-\F''(B)|\leq2L\omega(|A-B|),
\end{equation}
where $\omega\colon[0,\infty)\to[0,1]$ is nondecreasing, concave and continuous, with $\omega(0)=0$. For uniqueness near one matrix $A$, it suffices to control the loss in comparing shifted integrands with those at $A$. Write
\[
 d_A(B)=\sup_{Z\ne0}\frac{(\F_A(Z)-\F_B(Z))_+}{|Z|^2},
 \qquad r_+=\max\{r,0\}.
\]

\begin{introtheorem}[Quantitative uniqueness]\label{intro-thm-uniqueness}
Assume all the hypotheses in the second part of Theorem~\ref{intro-thm-rayleigh}, including exterior density and the G\aa rding and stress-increment estimates, and let $p,K$ be as there. Suppose that $u$ is a weak extremal. If for some matrix $A$ we have $K^2\|d_A(Du)\|_{p/(p-2)}\leq\ell/2$, then, with $\kappa=\ell\mu_1/2$,
\[
 \cE_f(u+\psi)-\cE_f(u)
 \geq \max\left\{\kappa\|\psi\|_2^2,
              \frac{a\kappa}{b+\kappa}\|D\psi\|_2^2\right\}
 \qquad(\psi\in\mathrm W^{1,2}_0(\Omega,\R^N)).
\]
In particular $u$ is the unique global minimizer in its Dirichlet class.
\end{introtheorem}

The point is that we need to compare $\F_{Du}$ with $\F_A$ only along minimizing variations for \eqref{intro-rayleigh}. Where $Du$ is close to $A$ the loss is small by continuity. The remaining set has small measure if $\|Du-A\|_2$ is small, and on this set the last assertion of Theorem~\ref{intro-thm-rayleigh} prevents concentration, uniformly in $t$. A single condition thus serves for all distances from $u$. In the setting of elasticity Sivaloganathan and Spector~\cite[Theorem~5.1]{SS18} give a version of Zhang's uniqueness result for a class of polyconvex energies under uniform closeness of the equilibrium gradient to a matrix. Here the G\aa rding and stress bounds allow us to use closeness in $\mathrm L^2$.

In Section~\ref{sec:uniqueness} we use Theorem~\ref{intro-thm-uniqueness} to give an explicit sufficient bound on $\|Du-A\|_2$. For fixed $A$ we use only a local modulus of continuity of $\F''$ in addition to the stated bounds. Under \eqref{intro-hessian-modulus} and a global Hessian bound the threshold is independent of $A$. If $u$ is already known to minimize, one may impose smallness directly on $f$ and on the least Dirichlet energy of an extension of $g-Ax$ (Corollary~\ref{small-data}). The dependence on the G\aa rding constants at $u$ remains. A separate compactness argument, Proposition~\ref{q-unique}, gives a qualitative smallness criterion on every bounded domain.

\smallskip\noindent\textit{What does the G\aa rding inequality imply about regularity?}
At a weak extremal the Faber--Krahn inequality and \eqref{intro-garding} give minimality against all variations whose support has sufficiently small measure. The bound on the measure depends only on $n,a,b$. For this notion of spatial local minimality in the case of smooth extremals see Zhang~\cite{Zhang92}. In the absence of a force we adapt the method of inner variations of Bitew and Grabovsky~\cite{BG}. Assuming $\F_{Du(x)}(Z)\leq C|Z|^2$ for a.e.\ $x$ and all $Z$ of rank one, as holds in particular if $\F''$ is bounded, we obtain a reverse H\"older inequality for $D^2u$ (p.~\pageref{spatial-regularity}). We deduce that $u\in\mathrm W^{2,p}_{\loc}$ for some $p>2$ and hence that $Du$ is locally H\"older continuous if $n=2$ (Corollary~\ref{spatial-regularity}).

In particular, the Lipschitz minimizer of Guerra and Tione~\cite{GT} cannot satisfy \eqref{intro-garding}, since it fails to be differentiable at an interior point. There is a second, quite different obstruction. Under natural quadratic growth alone even uniform convexity, which gives \eqref{intro-garding} with $b=0$, does not yield the asserted gain in integrability. In Proposition~\ref{planar-growth}, p.~\pageref{planar-growth}, GPT Astra 6.3 constructs a smooth uniformly convex integrand on $\R^{4\times2}$ whose minimizer on the disk has polynomial boundary values, unbounded gradient and $D^2u\in\mathrm L^2$ but $D^2u\notin\mathrm L^p_{\loc}$ for every $p>2$. In the planar regularity theory the distinction between an upper bound on the Hessian and a quadratic bound on the integrand is therefore essential. Compare Beck~\cite[(1.3), Theorem~1.1]{Beck13} and, in higher dimensions, the examples of \v Sver\'ak and Yan~\cite{SY02}.

\smallskip\noindent\textit{Beyond quadratic growth.}\par\nobreak
Suppose now that $|\F(X)|\le L(1+|X|^q)$ for $2<q<\min\{3,2n/(n-1)\}$ and that $\F-\ell|\cdot|^2$ is quasiconvex for some $\ell>0$ (see \eqref{q-hyp}). The lower bound is an integral one. In particular $\F$ may tend to $-\infty$ at the rate of $|X|^q$ along a sequence of matrices (see Section~\ref{sec:q-rayleigh}). For $u\in\mathrm C^1(\overline\Omega,\R^N)$, extending the traces of the variations outwards from small cubes gives \eqref{intro-garding} on $\mathrm W^{1,q}_0$ (Theorem~\ref{q-garding}). The Rayleigh values over these variations converge to the same quadratic minimum on the full $\mathrm W^{1,2}_0$ sphere as in Theorem~\ref{intro-thm-rayleigh}. Attainment at positive distances is more delicate, since a bound in $\mathrm W^{1,2}$ gives no bound in $\mathrm W^{1,q}$. For smooth $\partial\Omega,u$ and $\F$ we prove attainment for all sufficiently small $t>0$ and compute the first correction to the limit, allowing a multiple first eigenvalue (Proposition~\ref{q-branch}).

\smallskip\noindent\textit{Quasiconvex surgery and a priori gradient bounds.}\par\nobreak

We use the term \emph{quasiconvex surgery} for a modification of $\F$ outside a prescribed ball in matrix space which preserves quasiconvexity. A local extension result of the second author~\cite[Lemma~2]{Kri99} gives a quasiconvex integrand of quadratic growth agreeing with the given one near a point of strict rank-one ellipticity (see \eqref{LH}). For an integrand quasiconvex on the whole space we may prescribe the ball of agreement and any larger concentric ball outside which the new integrand is quadratic. The construction preserves smoothness and the constant of strong quasiconvexity (Theorem~\ref{extqc}). In particular we can dispense with growth assumptions when comparing maps subject to an a priori gradient bound (Corollary~\ref{bounded-comparison}). 

How large may we take the gradient bound on the competitors? For an extremal with bounded gradient satisfying the G\aa rding inequality for Lipschitz variations, Proposition~\ref{lipschitz-radii} relates this bound to $\|Du-A\|_2$ and the size of the stress on increasing balls. On a Lipschitz domain, if the stress grows at most quadratically, a single smallness condition gives uniqueness among all Lipschitz competitors.

For unrestricted comparisons it matters which of the two integrands is larger. Under natural quadratic growth we construct decreasing majorants agreeing with $\F$ on larger and larger balls and use these to approximate the minima in \eqref{intro-rayleigh} at each fixed $t>0$. A corresponding strongly quasiconvex minorant with a positive quadratic coefficient at infinity exists precisely when $\liminf_{|X|\to\infty}\F(X)/|X|^2>0$ (Theorem~\ref{surgery-minorant}).

\smallskip\noindent\textit{Global $\varepsilon$-regularity results.}\par\nobreak

We return to the regularity question. We now wish to impose a smallness condition solely on the data, without assuming that any minimizer satisfies a G\aa rding inequality. By a \emph{global $\varepsilon$-regularity result} we mean one in which such a condition ensures regularity at every point of $\Omega$. The behaviour of the gradient as we approach $\partial\Omega$ depends on the boundary values.

For smooth data one can proceed by perturbation. For example, on a domain of class $\mathrm C^{1,\alpha}$ let $0<\beta<\alpha<1$ and suppose
\[
 \|Dg-A\|_{\mathrm C^{0,\alpha}(\overline\Omega)}\leq M,
 \qquad e:=\|Dg-A\|_2<\varepsilon .
\]
By interpolation the $\mathrm C^{0,\beta}$ norm of $Dg-A$ is at most $CM^{1-\vartheta}e^\vartheta$, where $\vartheta=2(\alpha-\beta)/(n+2\alpha)$ (cf.~H\"ormander~\cite[Appendix~A]{Hormander}). With one further derivative on $\F$ the implicit function theorem now gives a solution of \eqref{intro-extremal} for $f=0$ near the affine map. The relation between this solution and the variational problem is central to the work of Zhang~\cite{Zhang91} in elasticity. See also Valent~\cite{Valent} for the local existence theory.

In Theorem~\ref{global-regularity} we use a contraction in the Dirichlet norm on a small H\"older ball. This allows us to retain the $\mathrm C^2$ hypothesis and natural quadratic growth. Comparison with the affine map gives a quadratic energy gap against all competitors, and the bound above holds also for $Du-A$. A small force in $\mathrm L^q$, $q>n$, adds $C\|f\|_q$ to the estimate if $\beta\leq1-n/q$ (p.~\pageref{forced-smooth-data}). Proposition~\ref{planar-growth} explains why under natural growth the threshold must in general depend on $A$.

There is a difficulty with this approach for Lipschitz boundary values. Even in the harmonic case the gradient may grow logarithmically near the boundary. We therefore allow the matrix used for comparison to vary with the point and the radius. The relevant quantity is now the \emph{excess}, i.e.\ the average of $|Du-(Du)_B|^2$ over a ball $B$, where $(Du)_B$ denotes the average gradient. In the partial regularity theory one starts with a ball on which the excess is small. Here we must find such a ball about \emph{each} interior point, with a radius comparable to its distance from the boundary.

We first state the result for Lipschitz data. Put $a(x)=Ax+c$, $d(x)=\operatorname{dist}(x,\partial\Omega)$ and use $g$ also for its trace. We write $\mathrm C^{0,1}$ for the space of Lipschitz maps with the sum of the supremum norm and the Lipschitz constant as norm.

\begin{introtheorem}[Global $\varepsilon$-regularity for small boundary data and body forces]\label{intro-thm-critical}
Suppose $\Omega$ is bounded and smooth and $\F$ satisfies \eqref{intro-strong-qc}, $\|\F''\|_\infty\leq L$ and \eqref{intro-hessian-modulus}. Let $n<q\leq\infty$, $D=1+\operatorname{diam}\Omega$, and $0<\beta<1$ with $\beta\leq1-n/q$, where $1/\infty=0$. If
\[
 K=\|g-a\|_{\mathrm C^{0,1}(\partial\Omega)}
       +D^{1-n/q}\|f\|_{\mathrm L^q(\Omega)}
\]
is sufficiently small, $\cE_f$ has a unique global minimizer in the prescribed Dirichlet class. It belongs to $\mathrm C^{1,\beta}_{\loc}(\Omega)$, with
\[
 |Du(x)-A|\leq CK\bigl(1+\log(D/d(x))\bigr),\qquad
 d(x)^\beta[Du]_{\mathrm C^{0,\beta}(B_{d(x)/2}(x))}\leq CK .
\]
The mean absolute deviation of $Du$ from its average on any relative ball $\Omega\cap B_r(x)$, $x\in\overline\Omega$, is at most $CK$.
The smallness threshold depends only on $n,N,\ell,L,\omega,\Omega,q,\beta$. If the tangential derivative of the trace in smooth boundary coordinates has a Dini modulus $m$, meaning $\int_0^1 m(t)\,\mathrm dt/t<\infty$, then $Du$ extends continuously to $\overline\Omega$.

If $g\in\mathrm C^{1,\gamma}(\partial\Omega,\R^N)$, $0<\gamma<1$, then $u\in\mathrm C^{1,\alpha}(\overline\Omega,\R^N)$ with $\alpha=\min\{\gamma,1-n/q\}$. No smallness of the H\"older seminorm of the tangential derivative is required.
\end{introtheorem}

In fact, Theorem~\ref{forced-global}, p.~\pageref{forced-global}, requires less of the boundary values and of the force. In boundary coordinates we need only approximate $g-a$ uniformly on each ball of radius $r$ by an affine map with error at most $Hr$, where $H$ is small and also bounds $\|g-a\|_\infty$. This is the Zygmund condition of order one, made precise in \eqref{critical-affine-trace}. The weighted estimates are in the spaces of Gilbarg and H\"ormander~\cite{GH}, described on p.~\pageref{critical-gh-bmo}.

The boundary estimates of Kronz~\cite{Kronz}, Beck~\cite{Be} and the first author~\cite{CamposJFA} explain how to pass from boundary to interior balls. In our case we subtract an extension of the boundary values and correct its normal derivative separately at each scale. The errors in the gradients stay small, although the normal corrections can accumulate. This accounts for the logarithm in Theorem~\ref{intro-thm-critical}. The resulting small mean oscillation of the gradients of \emph{all} minimizers also gives uniqueness, by comparison of their Euler--Lagrange equations (Corollary~\ref{ift-uniqueness-cor}).

Irving~\cite{Irving} obtains regularity of weak solutions under hypotheses on the mean oscillation of their gradients. Here this control is deduced from the data. For $\mathrm C^{1,\gamma}$ traces we recover the full exponent up to the boundary by resuming the iteration once continuity of $Du$ on $\overline\Omega$ is known (p.~\pageref{holder-boundary-endpoint}). The resulting H\"older bound may depend on the full $\mathrm C^{1,\gamma}$ norm of the trace.

At the limiting integrability exponent $q=n$ for the force, summing the errors in the comparison leads to the truncated potential used by De Filippis~\cite{DF22} (see p.~\pageref{forced-potential-continuity}). In particular a small load in the Lorentz space $\mathrm L(n,1)$, defined on p.~\pageref{lorentz-load-norm}, together with small boundary data of order one gives continuity of the gradient throughout $\Omega$ (Corollary~\ref{forced-potential-continuity}).

\smallskip\noindent\textit{Sharpness of the trace assumption.}\par\nobreak

Finally, suppose $f=0$ and $H_b=\|g-a\|_{\mathrm C^b(\partial\Omega)}$ is small, where $1/2<b<1$. The perturbation $g-a$ can now oscillate by as much as $H_b r^b$ over distances of order $r$. In estimating the gradient this gives a term $H_b r^{b-1}$, which increases as $r$ decreases. Theorem~\ref{rough-natural-core} gives regularity down to distance $C H_b^{1/(1-b)}$ from $\partial\Omega$. Is this restriction merely a consequence of the proof?

To answer this question we asked GPT Astra 6.3. For one fixed ball in $\R^3$ and one smooth uniformly convex integrand it constructs smooth boundary values of $\mathrm C^b$ norm comparable to $r^{1-b}$ whose unique minimizer fails to be differentiable at distance $r$ from the boundary. Thus even a weighted estimate for the gradient throughout $\Omega$ is impossible. The construction localizes the example of \v Sver\'ak and Yan~\cite{SY00}, using an additional harmonic component to preserve the Euler--Lagrange equation. An analogous construction, also by GPT Astra 6.3, starting from Guerra and
Tione~\cite{GT} gives a planar example with a strongly polyconvex integrand. Both integrands can be taken quadratic outside a ball (Theorem~\ref{rough-natural-core-sharp} and
Proposition~\ref{planar-rough-sharp}). In the first example the G\aa rding inequality holds without a lower-order term. In the second it fails at the unique minimizer.
\bigskip

\noindent
\textbf{Use of AI.} Proposition 4.6, Theorem 9.4 and Proposition 9.5 are due to GPT Astra 6.3.
Furthermore, we have used LLMs to assist with language editing, presentation and optimization of the proofs.
\bigskip

\noindent
\textbf{Acknowledgments.} 
J.C.C. was partially funded by UNAM-DGAPA-PAPIIT grant IA105323 (Mexico) and by the Sofía Kovalévskaya Grant from the Mexican Mathematical Society (SMM) and the Sofía Kovalévskaya Foundation.

\section{Notation and structural hypotheses}\label{sec:prelim}
Throughout, $\Omega$ is a bounded domain in $\R^n$. We take $n,N\geq2$, allowing also $N=1$ in the scalar examples. We use $|\cdot|$ for the Euclidean norm of vectors and matrices, and for Lebesgue measure of sets. Unspecified positive constants $C$ may change from one estimate to the next. By the structural data in the quadratic estimates we mean $n,N,\ell,L$ and, when imposed, the modulus $\omega$ in \eqref{H3}. We refer to Giusti~\cite{Giusti} for background on Sobolev spaces, the direct method and regularity.

\subsection{Function spaces, domains and variations}\label{sec:space-conventions}
For a measurable set $U$ of positive finite measure we write $v_U$ or $(v)_U$ for the integral average $\fint_Uv\dd=|U|^{-1}\int_Uv\dd$. We use $U\Subset\Omega$ to mean that $\overline U$ is a compact subset of $\Omega$. The open ball of radius $r$ about $x$ is denoted by $B_r(x)$ or $B(x,r)$, and $Q_r(x)$ is the open cube of side $r$ centred at $x$ with faces parallel to the coordinate planes. If the centre is omitted, it is the origin or a point fixed in the discussion. We put $\mathbb S^{n-1}=\partial B_1(0)$ and denote surface measure by $\mathscr H^{n-1}$. On an open set $U$ we use the following conventions for translations and finite differences,
\begin{equation}\label{translation-difference-convention}
 (\tau_hv)(x)=v(x+h),\qquad
 \Delta_hv=\tau_hv-v,\qquad \Delta_h=\tau_h-\mathrm{Id}.
\end{equation}
When $v$ is defined on an open set $U$, these expressions are used on $U\cap(U-h)$, or on a smaller set whose translate remains in $U$. The same notation applies to vector, matrix and tensor fields.

For an open set $U\subset\R^n$ and $1\leq p\leq\infty$, $\mathrm{L}^p(U,\R^m)$ is the Lebesgue space, and $\mathrm{W}^{k,p}(U,\R^m)$ consists of its elements with weak derivatives through order $k$ in $\mathrm{L}^p$. The space $\mathrm{W}^{1,p}_0(U,\R^m)$, for $p<\infty$, is the closure of $\mathrm{C}^\infty_c(U,\R^m)$ in $\mathrm{W}^{1,p}$. A subscript $\loc$ means that the stated property holds on every relatively compact open subset. For $p=\infty$, $\mathrm{W}^{1,\infty}_0$ denotes the Lipschitz maps whose continuous extensions vanish on the boundary. Target spaces are omitted when they are clear. We use $\mathrm{C}^k$ for continuously differentiable maps through order $k$ and, for $0<\alpha<1$, write
\[
 [v]_{\mathrm{C}^{0,\alpha}(E)}
 =\sup_{\substack{x,y\in E\\x\ne y}}
       \frac{|v(x)-v(y)|}{|x-y|^\alpha}.
\]
The space $\mathrm{C}^{k,\alpha}$ requires bounded continuous derivatives through order $k$ and a finite $\alpha$-H\"older seminorm of the derivatives of order $k$. Its norm is the sum of these quantities. The notation $\mathrm{C}^{0,1}$ denotes Lipschitz continuity, with the corresponding difference-quotient seminorm. We also write $\mathrm{C}^\alpha=\mathrm{C}^{0,\alpha}$ and $\mathrm{C}^{k+\alpha}=\mathrm{C}^{k,\alpha}$. We write $\mathrm C^k(\overline U)$ when the derivatives through order $k$ extend continuously from $U$ to $\overline U$, and $\mathrm C^{k,1}$ when also the derivatives of order $k$ are Lipschitz. On a smooth boundary, these conventions use local coordinate charts, or equivalently the displayed metric seminorm when $k=0$.

For $0<s<1$ and $1\leq p<\infty$, the fractional Sobolev space $\mathrm{W}^{s,p}(U,\R^m)$ consists of the maps $v\in\mathrm{L}^p$ with
\begin{equation}\label{fractional-seminorm}
 [v]_{\mathrm{W}^{s,p}(U)}^p
 =\int_U\int_U\frac{|v(x)-v(y)|^p}{|x-y|^{n+sp}}
       \,\mathrm dx\,\mathrm dy<\infty.
\end{equation}
We set $\|v\|_{\mathrm{W}^{s,p}}^p=\|v\|_p^p+[v]_{\mathrm{W}^{s,p}}^p$. Membership in $\mathrm{W}^{k+s,p}$ means membership in $\mathrm{W}^{k,p}$ with all derivatives of order $k$ in $\mathrm{W}^{s,p}$. These definitions apply componentwise to matrix and tensor fields and, in local charts with dimension $n-1$, to boundary traces.

On an arbitrary domain we say that two $\mathrm W^{1,p}$ maps have the same boundary values, or the same trace in the variational sense, if their difference belongs to $\mathrm W^{1,p}_0$, $1\leq p<\infty$. We write $\mathrm W^{1,p}_g=g|_\Omega+\mathrm W^{1,p}_0$ and usually omit the restriction symbol. A Lipschitz domain is one which locally at each boundary point lies on one side of the graph of a Lipschitz function in suitable orthonormal coordinates. Requiring these functions to be of class $\mathrm C^{k,\alpha}$ or smooth gives the corresponding classes of domains. On a bounded Lipschitz domain the trace operator, obtained by continuous extension of boundary restriction from smooth maps, has kernel $\mathrm W^{1,p}_0$. Thus we can equally well prescribe a trace and take for $g$ any Sobolev extension of it. We also call such an extension a \emph{lift} of the trace. For the trace and extension theorems see~\cite{Giusti,GiaquintaMartinazzi}.

An unqualified minimizer is a global minimizer in the prescribed class. We say that a map is locally minimizing in $\Omega$ if no Sobolev perturbation compactly supported in $\Omega$ decreases its energy. A \emph{strong local minimizer} on a Dirichlet class minimizes among competitors sufficiently close in the supremum norm. When working near the boundary we call $U_r=\Omega\cap B_r(x)$ a relative ball and, for $x\in\partial\Omega$, a boundary cap. On a cap we distinguish the physical boundary $B_r(x)\cap\partial\Omega$ from the spherical part $\partial B_r(x)\cap\Omega$. Variations of a minimizer may meet the physical boundary provided they have zero trace there, and we take them to vanish near the spherical part or have zero trace on it.

For matrices $A:Z=\sum_{i,j}A_{ij}Z_{ij}$ and $|A|^2=A:A$. We write $(a\otimes b)_{\alpha i}=a_\alpha b_i$ and denote the standard basis vectors by $e_i$. For a bilinear form $\mathbb A$ on matrices, $(\mathbb A P):Q=\mathbb A[P,Q]$ and $|\mathbb A|$ denotes its operator norm. We use $I$ for the identity and $\operatorname{cof}P$ for the matrix of first derivatives of the determinant at a square matrix $P$. Divergence of a matrix field is taken row by row. The notation $a\asymp b$ or $a\simeq b$ means that $a\leq Cb$ and $b\leq Ca$ for some $C$ with the indicated dependencies.

\subsection{The integrand and the Euler--Lagrange equation}

For a finite continuous integrand, quasiconvexity means the inequality \eqref{intro-strong-qc} with $\ell=0$, tested with $\psi\in\mathrm{C}^\infty_c(Q,\R^N)$. This definition requires no growth assumption. Under an absolute quadratic growth bound, smooth approximation gives the equivalent formulation with $\mathrm{W}^{1,2}_0$ test maps. An integrand is \emph{rank-one convex} if its restriction to every line $A+t(a\otimes b)$ is convex. Quasiconvexity implies this property. Quasiconvexity \emph{at $A$} means that the test inequality is required only at that matrix. We call it strongly quasiconvex when subtraction of some $\ell|A|^2$, $\ell>0$, preserves quasiconvexity.

Our basic quadratic hypotheses are
\begin{align}
 &\F\in \mathrm{C}^2(\M),\qquad \norm{\F''}_{\mathrm{L}^\infty(\M)}\leq L,\label{H1}\\
 &\int_Q\bigl(\F(A+D\psi)-\F(A)\bigr)\dd
       \geq\ell\int_Q|D\psi|^2\dd,
       \quad A\in\M,\quad\psi\in \mathrm{W}^{1,2}_0(Q,\R^N),\label{H2}
\end{align}
where $\ell>0$ and $Q$ is any cube. Under quadratic growth, testing initially with smooth maps gives the same condition by density. Equivalently, $\F-\ell|\cdot|^2$ is quasiconvex. When needed we assume, in addition,
\begin{equation}\label{H3}
 |\F''(A)-\F''(B)|\leq 2L\omega(|A-B|),
\end{equation}
where $\omega\colon[0,\infty)\to[0,1]$ is nondecreasing, concave and continuous, with $\omega(0)=0$. An integrand which is quadratic outside a compact set has such a modulus. We write $\F_A'(Z)=\F'(A+Z)-\F'(A)$ for the derivative of the shifted integrand with respect to its argument $Z$.

Taylor's formula and \eqref{H1} give
\begin{align}
 \F_A(Z)&=\int_0^1(1-\theta)\F''(A+\theta Z)[Z,Z]\,\mathrm d\theta,\label{taylor}\\
 |\F_A(Z)|&\leq\tfrac L2|Z|^2,\qquad
 |\F'_A(Z)|\leq L|Z|,\label{basic-bounds}\\
 |\F_A(Z)-\F_B(Z)|&\leq L\omega(|A-B|)|Z|^2.\label{base-comparison}
\end{align}
The last estimate uses \eqref{H3}. Strong quasiconvexity implies the Legendre--Hadamard inequality
\begin{equation}\label{LH}
 \F''(A)[a\otimes b,a\otimes b]\geq2\ell|a|^2|b|^2,
 \quad a\in\R^N,\ b\in\R^n.
\end{equation}
For a constant tensor $\F''(A)$, the Fourier transform therefore gives
\begin{equation}\label{linear-coercivity}
 \int_U\F''(A)[D\psi,D\psi]\dd\geq2\ell\norm{D\psi}_{\mathrm{L}^2(U)}^2,
 \quad \psi\in \mathrm{W}^{1,2}_0(U,\R^N).
\end{equation}
We use~\cite{Dacorogna,Giusti} for these standard facts.

Signed integrands require attention to the Dirichlet constraint. Chen and the second author~\cite[Theorem 5.1]{CK17} prove sequential lower semicontinuity for signed quasiconvex integrands of natural growth on fixed Dirichlet classes. In particular, a continuous quasiconvex $\F$ with $|\F(Z)|\leq C(1+|Z|^p)$ gives a sequentially weakly lower semicontinuous integral on $g+\mathrm{W}^{1,p}_0$, for $1<p<\infty$. Here sequential weak lower semicontinuity means that $v_j\rightharpoonup v$ in the fixed Sobolev class implies $\int_\Omega\F(Dv)\dd\leq\liminf_j\int_\Omega\F(Dv_j)\dd$. No pointwise lower bound is required. For ambient data $g$ one can work on a cube containing $\overline\Omega$, extending the variations by zero and subtracting the common exterior integral. The same extension gives Poincar\'e's inequality and compactness of the embedding of $\mathrm W^{1,2}_0(\Omega)$ into $\mathrm L^2(\Omega)$.

For clarity, the lower semicontinuity argument also works for a reference map $v\in\mathrm W^{1,2}(\Omega,\R^N)$ without an ambient extension. Let $w_j\rightharpoonup0$ in $\mathrm W^{1,2}_0$ and pass to a subsequence realizing the lower limit for $v+w_j$. In a boundary neighbourhood where $\|1+|Dv|\|_2<\epsilon$, choose $m$ disjoint transition layers between successive positive levels of the distance to the boundary. After a further subsequence one fixed layer has $\int |Dw_j|^2\leq C/m$ there. Split $w_j$ into $\eta w_j$ and $(1-\eta)w_j$ with a Lipschitz cutoff changing from zero to one across this layer towards the interior. Since $w_jD\eta\to0$ in $\mathrm L^2$, quadratic growth bounds the error in adding the two energy increments by $C(\epsilon^2+1/m)+o(1)$. The interior increment has nonnegative lower limit by the cube argument, cutting off $v$ outside a compact neighbourhood of the interior variation. In the outer increment replacing $Dv$ by zero costs at most $C\epsilon+o(1)$ by $|\F'(X)|\leq C(1+|X|)$, recalled below. The resulting increment is nonnegative by quasiconvexity. Let $m\to\infty$ and then $\epsilon\downarrow0$.

For $p=2$ Chen and the second author~\cite{CK17} prove the equivalence of coercivity (the energy tends to infinity as $\|Dv\|_2\to\infty$ within the Dirichlet class), a bound
\[
 \int_\Omega \F(Dv)\dd\geq c\int_\Omega|Dv|^2\dd-C
 \quad(v\in g+\mathrm{W}^{1,2}_0),
\]
and quasiconvexity of $\F-c_0|\cdot|^2$ at some matrix, for suitable $c,c_0>0$. This is weaker than \eqref{H2}, which imposes a uniform condition at every matrix. Neither statement supplies a G\aa rding inequality at an arbitrary extremal.

Such an integral lower bound is called mean coercivity. For linear growth, Gmeineder and the second author~\cite[Proposition 3.1]{GK19} also characterize boundedness of all minimizing sequences by mean coercivity and quasiconvexity at one matrix of $\F-\ell E$, where $E(Z)=\sqrt{1+|Z|^2}-1$. Here $\mathrm{BV}$ consists of integrable maps whose distributional gradients are finite Radon measures. Relaxation extends the energy by taking infima of lower limits along Sobolev approximations converging in $\mathrm{L}^1$. The same authors~\cite{GK24} subsequently proved partial regularity, i.e.\ regularity on an open set of full measure, under general $(p,q)$-growth conditions (cf.~Section~\ref{sec:q-rayleigh}). They use approximation by solutions of a linear system with constant coefficients, the $\mathbb A$-harmonic approximation discussed in Section~\ref{sec:global-iteration}.

Under \eqref{H2} and natural quadratic growth, mean coercivity and Poincar\'e's inequality give a bound in $\mathrm W^{1,2}$ for minimizing sequences of $\cE_f$ when $f\in\mathrm L^2$. Weak lower semicontinuity then gives existence. Since $|\F'(X)|\leq C(1+|X|)$ by Lemma~\ref{natural-first-derivative}, we may differentiate along every zero boundary direction. Hence every minimizer is a weak extremal, or briefly an \emph{extremal}, in the sense that
\begin{equation}\label{EL}
 \int_\Omega\F'(Du):D\psi\dd+\int_\Omega f\cdot\psi\dd=0
 \quad(\psi\in \mathrm{W}^{1,2}_0).
\end{equation}
At such a map the exact identity
\begin{equation}\label{energy-remainder}
 \cE_f(u+\psi)-\cE_f(u)=\int_\Omega\F_{Du}(D\psi)\dd
\end{equation}
holds. We denote by $\mu_1>0$ the first eigenvalue of the Dirichlet Laplacian on $\Omega$. Our sign convention is the positive operator $-\Delta$, realized as the densely defined self-adjoint operator on $\mathrm{L}^2(\Omega)$ associated with the closed quadratic form $\int_\Omega|D\psi|^2\dd$ on $\mathrm{W}^{1,2}_0(\Omega)$. Thus $\norm{\psi}_2^2\leq\mu_1^{-1}\norm{D\psi}_2^2$, also for vector-valued maps.

\section{Quasiconvex surgery}\label{sec:surgery}
Suppose that we know a priori that the gradients of the maps under consideration take values in a given ball. We would like to impose convenient growth conditions on the integrand without changing its values in this ball. The point is to do so whilst retaining quasiconvexity. We show first that we can prescribe both the ball of agreement and a larger concentric ball outside which the new integrand is quadratic. We impose no growth condition on $\F$.

In this section $B_r$ denotes the open ball of radius $r$ about zero in matrix space. For an integrand $h\colon\M\to\R$ we denote by $h^{\mathrm c}$ and $h^{\qc}$ its convex and quasiconvex envelopes. These are the pointwise suprema of the convex and, respectively, quasiconvex integrands majorized by $h$, with the convention $\sup\varnothing=-\infty$. In particular $h^{\mathrm c}\leq h^{\qc}\leq h$.

\begin{theorem}\label{extqc}
Let $0<r<R$ and let $\F\colon\M\to\R$ be quasiconvex and $\mathrm C^2$. There are a quasiconvex $\mathrm C^2$ integrand $\G$, a number $a>0$ and $b\in\R$ such that
\[
 \G=\F\quad\text{on }\overline B_r,\qquad
 \G(X)=\G^{\mathrm c}(X)=a|X|^2+b\quad (|X|\ge R).
\]
In particular $\G''$ is bounded and uniformly continuous. If $\F-\ell|\cdot|^2$ is quasiconvex for some $\ell>0$, then $\G-\ell|\cdot|^2$ can be taken quasiconvex for the same $\ell$. If $\F$ is $\mathrm C^k$ or $\mathrm C^{k,\gamma}_{\loc}$, $k\ge 2$, $0<\gamma\le 1$, then $\G$ retains this regularity, including $k=\infty$ in the smooth case.
\end{theorem}

For the proof we shall require a truncation of Lipschitz maps which are periodic up to an affine map. The idea is to project each component in $\mathrm L^2$ onto the class of maps having a prescribed bound on the gradient. For scalar maps Buccheri, Leonori and Rossi~\cite[Theorem~1.1]{BLR25} give a representation of the projection by cones. In the planar periodic case Agazzi et al.\,\cite[Lemma~4]{Agazzi26} show, for a convex constraint on the gradient, that the gradient of the projection lies on the boundary of the constraint wherever the map has been changed, up to a null set. We give their argument for a ball in $\R^n$. We shall use the estimate for a single level in the proof of Theorem~\ref{extqc}, and the sum over levels in the proof of Theorem~\ref{surgery-minorant}.

\begin{lemma}[Periodic Lipschitz truncation]\label{periodic-projection-truncation}
Let $Q=(0,1)^n$ and $v(x)=Ax+\phi(x)$, where $\phi\colon\R^n\to\R^N$ is Lipschitz and $Q$-periodic, i.e.\ invariant under translations by $\mathbb Z^n$. Given $\lambda_0>0$ with $|A|\le\lambda_0$ and an integer $m\ge1$, put $\lambda_j=2^j\lambda_0$ for $0\le j<m$. There are maps $w_j(x)=Ax+\psi_j(x)$ with Lipschitz periodic $\psi_j$ such that, with $E_j=\{x\in Q:w_j(x)\ne v(x)\}$,
\begin{equation}\label{truncation}
 |Dw_j|\le\sqrt N\,\lambda_j\quad\text{a.e.},\qquad
 \sum_{j=0}^{m-1}\lambda_j^2|E_j|
 \le 8\int_{Q\cap\{|Dv|>\lambda_0/2\}}|Dv|^2\dd .
\end{equation}
Moreover $Dw_j=Dv$ almost everywhere on $Q\setminus E_j$.
\end{lemma}
\begin{proof}
First let $v(x)=p\cdot x+\eta(x)$ be scalar and $|p|\le\lambda$. Identify periodic functions with functions on the flat torus $\R^n/\mathbb Z^n$. The subscript $\mathrm{per}$ denotes restriction of such periodic functions to $Q$. The set
\[
 \mathcal C=\{\xi\in\mathrm W^{1,\infty}_{\mathrm{per}}(Q):
                         |p+D\xi|\le\lambda\ \text{a.e.}\}
\]
is convex and contains zero. It is closed in $\mathrm L^2(Q)$ since each convergent sequence in $\mathcal C$ has bounded means and a common Lipschitz bound, and a uniformly convergent subsequence preserves the $\lambda$-Lipschitz bound on $p\cdot x+\xi(x)$. By the projection theorem in Hilbert space there is a unique $\zeta\in\mathcal C$ minimizing $\|\eta-\zeta\|_{\mathrm L^2(Q)}$. It satisfies
\[
 \int_Q(\eta-\zeta)(\xi-\zeta)\dd\le0\qquad(\xi\in\mathcal C).
\]
Set $w(x)=p\cdot x+\zeta(x)$. On $\{w=v\}$ the gradients agree almost everywhere, since a Sobolev function has zero gradient almost everywhere on each of its level sets. We claim that $|Dw|=\lambda$ almost everywhere on $E=\{w\ne v\}\cap Q$. Suppose $v(x_0)>w(x_0)$ at a differentiability point of $w$ with $|Dw(x_0)|<\lambda$. There are $d>0$ and a small ball $B_t(x_0)$ on which $v>w$, with
\[
 w(y)\ge w(x_0)-(\lambda-d)t\qquad(y\in\partial B_t(x_0)).
\]
For $0<\delta<dt$ the cone $c(y)=w(x_0)+\delta-\lambda|y-x_0|$ lies below $w$ on the sphere and above it at the centre. Replacing $w$ by $\max\{w,c\}$ in this ball and its periodic translates gives an admissible perturbation. Indeed, the change in its periodic part is the periodic extension of $(c-w)_+$ from the ball, which can be chosen to project injectively onto the torus. This change is positive on an open set where $v>w$ and nonnegative throughout its support, contradicting the projection inequality. Applying the same argument to $-v,-w$ treats $v<w$ and proves the claim.

Translations $\tau_{\pm he_i}\zeta$ are admissible for each coordinate direction $e_i$. Adding their projection inequalities and translating the integrals yields
\[
 0\le\int_Q\Delta_{he_i}(\eta-\zeta)\,\Delta_{he_i}\zeta\dd .
\]
Divide by $h^2$, pass to the limit in $\mathrm L^2$ in both difference quotients and sum over $i$. Since the mean of $D(\eta-\zeta)$ is zero, this gives $\int_Q Dw\cdot(Dv-Dw)\dd\ge0$. The integrand vanishes off $E$. Hence
\[
 \lambda^2|E|\le\int_E Dw\cdot Dv\dd\le\lambda\int_E|Dv|\dd,
 \qquad
 \lambda |E|\le2\int_{Q\cap\{|Dv|>\lambda/2\}}|Dv|\dd.
\]
In the last inequality we split the integral at $\lambda/2$.

Returning to the vector-valued map $v$, apply this bound to each component $v_i$ at each level $\lambda_j$. For $t\ge0$ the sum of those $\lambda_j$ with $\lambda_j<2t$ is at most $4t$ and is zero if $t\le\lambda_0/2$. Thus the sum of $\lambda_j^2$ times the row exceptional measures is bounded by $8\int_{\{|Dv_i|>\lambda_0/2\}\cap Q}|Dv_i|^2\dd$. Taking the union of the exceptional sets at each level and using $|Dv|^2=\sum_{i=1}^N|Dv_i|^2$ gives \eqref{truncation}.
\end{proof}

The next step is to modify a quasiconvex integrand outside a prescribed ball so that the quasiconvex envelope of the modification agrees with the original integrand on the ball. Recall Dacorogna's formula~\cite[Theorem~6.9]{Dacorogna} for a continuous $g\colon\M\to\R$ bounded below,
\[
 g^{\qc}(A)=\inf_{\phi\in\mathrm W^{1,\infty}_0(Q,\R^N)}
                  \int_Q g(A+D\phi)\dd,\qquad Q=(0,1)^n.
\]
Here and below we may test quasiconvexity with Lipschitz periodic maps. Indeed, tile $(0,m)^n$ by translates of $Q$ and cut off the periodic perturbation in a layer of width one along the boundary. The gradients remain bounded independently of $m$, so the contribution of the layer to the average tends to zero as $m\to\infty$. Mollifying the cut-off map first justifies the use of Lipschitz test maps, by continuity on bounded sets. Conversely a Lipschitz map vanishing on $\partial Q$ extends periodically to a Lipschitz map.

\begin{lemma}\label{stepping}
Let $f\colon\M\to\R$ be continuous and quasiconvex, and let $s>0$. There is a continuous integrand $g$ satisfying $|g(X)|\leq C(1+|X|^2)$ such that $q=g^{\qc}$ agrees with $f$ on $\overline B_s$ and
\[
 q(X)=g^{\mathrm c}(X)=k(s^2+|X|^2)\qquad (|X|\ge6s)
\]
for some $k>0$. Only the values of $f$ on $\overline B_{4\sqrt N s}$ are needed for the construction.
\end{lemma}
\begin{proof}
Put $K=1+\sup_{|X|\le4\sqrt N s}|f(X)|$ and $k=2K/s^2$. Choose a continuous cutoff $0\le\chi\le1$, equal to one on $\overline B_s$ and zero outside $B_{2s}$, and set
\[
 P(X)=k(s^2+|X|^2),\qquad g=\chi f+(1-\chi)P .
\]
Then $g\ge f$ on $\overline B_{2s}$, $g=f$ on $\overline B_s$, and $g=P$ outside $B_{2s}$. To check contact with the quasiconvex envelope, fix $|A|\le s$ and take $v(x)=Ax+\phi(x)$ with Lipschitz periodic $\phi$. Write $D=Q\cap\{|Dv|>2s\}$ and $I=\int_D|Dv|^2\dd$. Lemma~\ref{periodic-projection-truncation} with $\lambda_0=4s$, $m=1$ gives $w$ with $|Dw|\le4\sqrt N s$ and $|E|\le I/(2s^2)$, where $E=Q\cap\{w\ne v\}$. Also $|D|\le I/(4s^2)$. On $D$ we have $g(Dv)-f(Dw)\ge k|Dv|^2-K$. On $E\setminus D$ the difference is at least $-2K$, and off $D\cup E$ it is nonnegative almost everywhere. Consequently
\[
 \int_Q [g(Dv)-f(Dw)]\dd\ge k I-K|D|-2K|E|\ge 0.
\]
By quasiconvexity of $f$ we have $\int_Q f(Dw)\dd\geq f(A)$. Taking the infimum over $\phi$ in Dacorogna's formula we infer $g^{\qc}(A)\geq f(A)$. The reverse inequality follows from $g(A)=f(A)$.

For $|X_0|\ge6s$ the tangent plane to $P$ at $X_0$ has maximum at most $k(s^2+4s|X_0|-|X_0|^2)\le-11ks^2$ on $\overline B_{2s}$. There $g\ge-K$ and elsewhere $g=P$. The tangent plane thus lies below $g$ on all of $\M$, proving the last equality by $g^{\mathrm c}\le g^{\qc}\le g$.
\end{proof}

\begin{proof}[Proof of Theorem~\ref{extqc}]
It remains to prescribe the two radii and to recover the smoothness of the original integrand. For $\epsilon>0$ put
\[
 \mathsf M_\epsilon(s,t)=\int_{-1}^1\max\{s,t+\epsilon z\}\rho(z)\,\mathrm dz,
\]
where $\rho\in\mathrm C_c^\infty((-1,1))$ is an even, nonnegative probability density. This regularized maximum is smooth, jointly convex and nondecreasing in each argument. It lies above $\max\{s,t\}$ by Jensen's inequality, equals that maximum when $|s-t|\ge\epsilon$, and commutes with addition of a common constant. If $q$ and $P$ are quasiconvex, then $\mathsf M_\epsilon(q,P)$ is quasiconvex by monotonicity and Jensen's inequality.

Take $\ell\geq0$ such that $f=\F-\ell|\cdot|^2$ is quasiconvex. Apply Lemma~\ref{stepping} to $f$ with $s=2R$. The resulting $q=g^{\qc}$ equals $f$ on $\overline B_{2R}$ and is bounded above by $C(1+|X|^2)$ everywhere. Choose $r<t<R$, fix $\epsilon>0$ and put $P_d(X)=d(|X|^2-t^2)$. For all sufficiently large $d>0$,
\[
 P_d+\epsilon\le q\quad\text{on }\overline B_r,
 \qquad P_d-\epsilon\ge q\quad\text{on }\{|X|\ge R\}.
\]
Indeed $q=f$ is bounded below on $\overline B_r$, and $(1+|X|^2)/(|X|^2-t^2)$ is bounded for $|X|\ge R$. Set $\G=\mathsf M_\epsilon(q,P_d)+\ell|\cdot|^2$. The smooth maximum equals $q=f$ on $\overline B_r$ and equals $P_d$ everywhere outside $B_R$. Throughout $B_{2R}$ its first argument is already as smooth as $f$, so $\G$ has the asserted regularity across both spheres. Finally, $P_d+\ell|\cdot|^2$ is convex, lies below $\G$ globally and equals it outside $B_R$. This gives the convex-envelope identity with $a=d+\ell$, $b=-dt^2$.
\end{proof}

The last step also answers the question about regularity of the extension raised after Lemma~2 of~\cite{Kri99}, provided we allow a smaller ball of agreement. Indeed, that lemma gives a quasiconvex $q$ of at most quadratic growth agreeing with the given function on some $\overline B_\delta$. For any $0<r<t<R<\delta$ the same regularized maximum $\mathsf M_\epsilon(q,P_d)$ retains the prescribed values on $\overline B_r$ and the regularity of the given function throughout matrix space. In Theorem~\ref{extqc} it is the quasiconvexity of $\F$ on the whole space which allows us to prescribe $r$ in advance.

\begin{remark}\label{remark-surgery}
When $|Du|\leq r$ a.e., the Euler--Lagrange equations for $\F$ and $\G$ at $u$ coincide. The same holds for the two variational integrals at $u$. However, to deduce global minimality for one integral from global minimality for the other we have to compare their values also at maps whose gradients may leave $\overline B_r$. If $\G\leq\F$ everywhere and $u$ minimizes the $\G$-integral, then for every admissible $v$,
\[
 \int_\Omega\F(Du)\dd=\int_\Omega\G(Du)\dd
 \leq\int_\Omega\G(Dv)\dd\leq\int_\Omega\F(Dv)\dd .
\]
Thus $u$ minimizes the $\F$-integral. If $\G\geq\F$, the reverse implication holds. These comparisons apply also in the presence of the same body force.
\end{remark}
\subsection{Surgery from above and below under quadratic growth}\label{sec:quadratic-surgery}
We turn to the question of when the modification can be made from one side. For the remainder of this section we assume natural quadratic growth,
\begin{equation}\label{natural-two-growth}
 \F\in\mathrm{C}^2(\M),\qquad
 |\F(A)|\leq L(1+|A|^2)\quad(A\in\M),\qquad L\geq1.
\end{equation}
It is worth pointing out that even strong quasiconvexity does not in general allow a modification from below which equals $a|X|^2+b$ for large $|X|$, with $a>0$. Indeed, on $\R^{2\times2}$ the integrand
\[
 \F(A)=|A|^2-K\det A,\qquad K>2,
\]
is strongly quasiconvex, and the integral is coercive on each Dirichlet class, since the integral of the determinant is unchanged by zero-trace variations. Yet $\F(tI)=(2-K)t^2\to-\infty$ as $t\to\infty$. Theorem~\ref{surgery-minorant} identifies the precise pointwise condition for surgery from below. We begin with the majorant, which only needs \eqref{natural-two-growth} and quasiconvexity.

We recall the following standard estimate for rank-one convex integrands. See Dacorogna~\cite[Theorem~2.31 and Proposition~2.32]{Dacorogna} and Rindler~\cite[Lemma~5.6]{Rindler18} for the underlying Lipschitz estimates.
\begin{lemma}[First derivatives under quadratic growth]\label{natural-first-derivative}
If $\F$ is rank-one convex and satisfies \eqref{natural-two-growth}, then
\begin{equation}\label{natural-derivative-bound}
 |\F'(A)|\leq C(n,N)L(1+|A|).
\end{equation}
\end{lemma}

\begin{proposition}[Surgery from above]\label{majorant-surgery}
Suppose that $\F$ is quasiconvex and satisfies \eqref{natural-two-growth}.
For every $R\geq1$ there is a quasiconvex $\mathrm{C}^2$ integrand $\G_R$ such that
\begin{align}
 &\G_R\geq\F,\qquad \G_R=\F\text{ on }\{|A|\leq R\},\label{majorant-agreement}\\
 &|\G_R(A)|\leq CL(1+|A|^2),\qquad
   |\G_R'(A)|\leq CL(1+|A|),\label{majorant-uniform-growth}\\
 &\G_R(A)=\G_R^{\mathrm c}(A)=a_R|A|^2+b_R
                  \quad (|A|\geq S_R),\label{majorant-tail}\\
 &a_R=3L,\qquad b_R=-6LR^2,\qquad S_R=2R.\notag
\end{align}
The majorants can be chosen to decrease pointwise to $\F$ as $R\to\infty$. They satisfy
\begin{align}
 0\leq \G_R(A)-\F(A)&\leq CL\bigl((|A|-R)_+\bigr)^2,
                                          \label{majorant-distance-excess}\\
 \|\G_R''\|_\infty&\leq \sup_{|A|\leq2R}|\F''(A)|+CL.
                                          \label{majorant-local-hessian}
\end{align}
Here $t_+=\max\{t,0\}$ and $C$ depends only on $n,N$ and the fixed smoothing kernel.
If $\F-\ell|\cdot|^2$ is quasiconvex for some $\ell>0$, then
$\G_R-\ell|\cdot|^2$ is quasiconvex for the same $\ell$. If $\F$ is of
class $\mathrm{C}^k$ or $\mathrm{C}^{k,\gamma}_{\loc}$, $k\geq2$,
$0<\gamma\leq1$, the same regularity is retained. This includes
$\mathrm{C}^\infty$ integrands.
\end{proposition}
\begin{proof}
Put $P_R(A)=3L|A|^2-6LR^2$, $\epsilon_R=LR^2/2$, and set
\[
 \G_R(A)=\mathsf M_{\epsilon_R}\bigl(\F(A),P_R(A)\bigr).
\]
The smooth maximum preserves quasiconvexity and lies above both arguments.
The growth bound and $R\geq1$ give
\[
 P_R+\epsilon_R\leq\F \quad\text{on }\{|A|^2\leq9R^2/8\},
 \qquad
 P_R-\epsilon_R\geq\F \quad\text{on }\{|A|\geq2R\}.
\]
Thus $\G_R=\F$ on the first ball and $\G_R=P_R$ outside the second.
Since $P_R$ is a convex minorant of $\G_R$, this also proves the
convex-envelope equality in \eqref{majorant-tail}. For every $|z|\leq1$,
\[
 P_R(A)+\epsilon_Rz=3L|A|^2-(6-z/2)LR^2
\]
decreases with $R$. Taking the maximum with $\F(A)$ and integrating in $z$
proves monotonicity. Exact agreement on the expanding balls gives the limit.

The construction gives $\F\leq\G_R\leq\max\{\F,3L|\cdot|^2\}$, hence the
quadratic growth bound. Its derivative is a convex combination of $\F'(A)$
and $6LA$, so Lemma~\ref{natural-first-derivative} gives
\eqref{majorant-uniform-growth}. To see \eqref{majorant-distance-excess},
it suffices to consider $|A|>\sqrt{9/8}\,R$. There
$1+|A|^2\leq C(|A|-R)^2$, and the result follows from the growth bounds.

For the Hessian estimate write
$\G_R=\F+\theta_{\epsilon_R}(P_R-\F)$, where
$\theta_\epsilon(t)=\mathsf M_\epsilon(0,t)$.
Then $0\leq\theta_\epsilon'\leq1$ and
$0\leq\theta_\epsilon''\leq C/\epsilon$.
Besides the convex combination of $\F''$ and $6LI$, the Hessian contains
only the term
\[
 \theta_{\epsilon_R}''(P_R-\F)
       (P_R'-\F')\otimes(P_R'-\F').
\]
This term is supported in $R<|A|<2R$, where $|P_R'-\F'|\leq CLR$.
Its norm is therefore at most $CL$, proving
\eqref{majorant-local-hessian}. The higher smoothness assertions follow by
composition with the smooth maximum.

Finally, quasiconvexity of $\F-\ell|\cdot|^2$ implies its convexity along
rank-one lines. For a unit rank-one matrix $E$, midpoint convexity on the
line $tE$ gives
$2\F(0)\leq\F(tE)+\F(-tE)-2\ell t^2\leq2L+2(L-\ell)t^2$.
Letting $t\to\infty$ yields $\ell\leq L$.
Since the regularized maximum commutes with addition of a common constant, we have
\[
 \G_R-\ell|\cdot|^2
   =\mathsf M_{\epsilon_R}(\F-\ell|\cdot|^2,P_R-\ell|\cdot|^2).
\]
The second argument is convex, so the right-hand side is quasiconvex.
\end{proof}

For a modification from below we must clearly assume a pointwise lower bound. We show that this necessary condition suffices, even if we prescribe the coefficient of the quadratic term at infinity.

\begin{theorem}[Surgery from below]\label{surgery-minorant}
Assume \eqref{natural-two-growth} and suppose that $\F-\ell|\cdot|^2$ is quasiconvex for some $\ell>0$. Fix $a>0$, $R>0$ and $0<\nu<\min\{\ell,a\}$. There exists a $\mathrm C^2$ minorant $\G$ such that $\G-\nu|\cdot|^2$ is quasiconvex, $\G=\F$ on $\overline B_R$, and
\[
 \G(X)=\G^{\mathrm c}(X)=a|X|^2+b\quad (|X|\geq S)
\]
for some $S>R$, $b\in\R$, if and only if
\begin{equation}\label{surgery-minorant-floor}
 \inf_{X\in\M}\bigl(\F(X)-a|X|^2\bigr)>-\infty .
\end{equation}
If $\F(X)\geq a|X|^2-C_0$ with $C_0\geq0$, one may take
\begin{equation}\label{minorant-linear-radius}
 S\leq C\bigl(1+R+\sqrt{C_0/L}\bigr),
\end{equation}
where $C$ depends only on $n,N,L,\ell,a,\nu$. The minorant inherits $\mathrm C^k$ or $\mathrm C^{k,\gamma}_{\loc}$ regularity from $\F$, as in Theorem~\ref{extqc}.
\end{theorem}
\begin{proof}
A minorant with the stated tail gives \eqref{surgery-minorant-floor} by continuity on $\overline B_S$. Conversely, choose $C_0\geq0$ with $\F(X)\geq a|X|^2-C_0$, fix $\nu<\mu<\min\{\ell,a\}$, and put $f(X)=\F(X)-\mu|X|^2$ and $q_0(X)=(a-\mu)|X|^2-C_0$. Our first aim is to construct a quasiconvex minorant of $f$ agreeing with $f$ on a neighbourhood of $\overline B_R$ and with $q_0$ outside a larger ball. Choose a smooth nonincreasing cutoff $0\leq\chi\leq1$ equal to one on $[0,1]$ and zero on $[2,\infty)$. For $T>0$ set
\[
 g_T(X)=q_0(X)+\chi(|X|/T)\bigl(f(X)-q_0(X)\bigr),
 \qquad q_T=g_T^{\qc}.
\]
Since $f\geq q_0$ and $q_0$ is convex, $q_0\leq q_T\leq g_T\leq f$. Both $g_T$ and $q_T$ increase with $T$, and $q_T=q_0$ on $\{|X|\geq2T\}$. We show that $q_T=f$ on $\overline B_{R+2}$ once $T$ is sufficiently large.

Fix $|A|\leq R+2$ and let $l_A(X)=f(A)+f'(A):(X-A)$. Put $s=R+3+\sqrt{C_0/L}$ and $d=(a-\mu)/2$. The growth bound gives $a\leq L$ and Lemma~\ref{natural-first-derivative} gives $|f'(A)|\leq C(n,N)Ls$. Completing the square in $q_0(A+P)-l_A(A+P)$ yields
\[
 g_T(A+P)-l_A(A+P)\geq d|P|^2-C_*s^2,
 \qquad C_*=C(n,N)\bigl(L+L^2/(a-\mu)\bigr).
\]
We allow the dimensional factor in $C_*$ to increase in the following estimates. On the unit cube $Q$ take a Lipschitz periodic perturbation $\phi\colon\R^n\to\R^N$. Put $\lambda_0=4s$ and $\lambda_j=2^j\lambda_0$, $0\leq j<k$. Apply Lemma~\ref{periodic-projection-truncation} to $x\mapsto Ax+\phi(x)$ with these $k$ levels. The resulting gradients have the form $A+D\psi_j$, with $\psi_j$ periodic. They agree with $A+D\phi$ off their exceptional sets $E_j$ and have norm at most $\sqrt N\lambda_j$. On $\{|A+D\phi|>\lambda_0/2\}$ one has $|A+D\phi|\leq 2|D\phi|$ since $|A|\leq\lambda_0/4$. Thus the dyadic bound in \eqref{truncation} gives a level for which
\[
 \lambda_j^2|E_j|\leq 32 k^{-1}\|D\phi\|_{\mathrm L^2(Q)}^2 .
\]
Write $\psi=\psi_j$ and $E=E_j$. Take $T=2\sqrt N\lambda_{k-1}$. Then $g_T=f$ throughout the range of $A+D\psi$. The integrands $g_T(A+D\phi)$ and $f(A+D\psi)$ now agree off $E$. On $E$, quadratic growth and $|f'(A)|\leq C(n,N)Ls$ bound $|f(A+D\psi)-l_A(A+D\psi)|$ by $C(n,N)L\lambda_j^2$. Comparing the two energies after subtraction of $l_A$, and using the strong quasiconvexity of $f$ at $A$ in its periodic test formulation, gives
\[
 \begin{split}
 \int_Q g_T(A+D\phi)\dd-f(A)
 &\geq (\ell-\mu)\int_{Q\setminus E}|D\phi|^2\dd
        +d\int_E|D\phi|^2\dd-C_*\lambda_j^2|E|\\
 &\geq \bigl(\min\{\ell-\mu,d\}-32C_*/k\bigr)\|D\phi\|_{\mathrm L^2(Q)}^2 .
 \end{split}
\]
The periodic perturbations have mean gradient zero, so both affine integrals equal $l_A(A)$. Choose the first integer $k>32C_*/\min\{\ell-\mu,d\}$. This choice is independent of $R$, $C_0$, $A$ and $\phi$. The cell formula for the continuous integrand $g_T$ now gives $q_T(A)\geq f(A)$. The opposite inequality follows from $q_T\leq f$. Since the envelopes increase with $T$, contact persists for all larger $T$.

We now use the freedom in the choice of $\mu$ to smooth the minorant without losing the pointwise order. Let $\rho_\delta$ be a symmetric smooth probability kernel supported in $B_\delta$. Set
\[
 c_\delta=\max\{0,\sup_X[(\rho_\delta*q_T)(X)-q_T(X)]\},
 \qquad \bar q_\delta=\rho_\delta*q_T-c_\delta.
\]
The function $q_T$ is locally Lipschitz by rank-one convexity, and for $|X|\geq2T+\delta$ the convolution adds a constant of order $\delta^2$. Hence $c_\delta\to0$ and $\bar q_\delta\to q_T$ uniformly on matrix space. Clearly $\bar q_\delta\leq q_T$, and $\bar q_\delta$ is quasiconvex by averaging the quasiconvexity inequalities for translates of $q_T$. For a smooth cutoff $0\leq\eta\leq1$, equal to one on $\overline B_R$ and supported in $B_{R+1}$, put
\[
 H_\delta=\bar q_\delta+\eta(f-\bar q_\delta),
 \qquad \G=H_\delta+\mu|\cdot|^2 .
\]
On the support of $\eta$ one has $q_T=f$, so $\bar q_\delta\leq H_\delta\leq q_T$ everywhere and $H_\delta=f$ on $\overline B_R$. Since $q_T=f$ on the larger ball $B_{R+2}$, the correction $\eta(f-\bar q_\delta)$ tends to zero in $\mathrm C^2$. Choose $\delta$ so that the norm of its Hessian is at most $2(\mu-\nu)$. The correction plus $(\mu-\nu)|\cdot|^2$ is then convex. Adding it to $\bar q_\delta$ proves quasiconvexity of $\G-\nu|\cdot|^2$.

Set $d_\delta=(a-\mu)\int|Y|^2\rho_\delta(Y)\,\mathrm dY-c_\delta$. Convolution of the convex lower bound $q_0$ gives $H_\delta\geq\bar q_\delta\geq q_0+d_\delta$ everywhere, with equality for $|X|>2T+\delta$. Thus $a|X|^2-C_0+d_\delta$ is a global convex minorant of $\G$ equal to $\G$ on its tail. This also proves the convex-envelope assertion. The formula for $H_\delta$ preserves the asserted higher smoothness. Since $d_\delta\to0$, we may also arrange $\G(X)\geq a|X|^2-C_0-1$. With $\delta<1$ we can take $S=2T+1\leq C(n,N)2^k s$. Choosing $\mu=(\nu+\min\{\ell,a\})/2$ proves \eqref{minorant-linear-radius}.
\end{proof}

In terms of $m_\infty=\liminf_{|X|\to\infty}\F(X)/|X|^2$, condition \eqref{surgery-minorant-floor} holds for every $0<a<m_\infty$ and fails for $a>m_\infty$. At a positive endpoint $a=m_\infty$, the lower bound in \eqref{surgery-minorant-floor} decides whether that coefficient is attained. For example, $\F(X)=a|X|^2+B:X$ with $B\ne0$ has $m_\infty=a$. Its nonconstant affine term rules out that endpoint even though every smaller positive coefficient is possible. The prescribed coefficient can also constrain the tail radius. For any unit rank-one matrix $E$, convexity of $t\mapsto\G(tE)$ gives $\F'(RE):E\leq2aS$ by comparing its slopes at $R$ and $S$.

There is also a version modulo a quadratic null Lagrangian, that is, a linear combination $P$ of the $2\times2$ minors of the gradient matrix. If $\F-P$ satisfies \eqref{surgery-minorant-floor}, apply Theorem~\ref{surgery-minorant} to $\F-P$ and restore $P$. The resulting minorant agrees with $\F$ on the prescribed ball and with $a|X|^2+b+P(X)$ on its tail. Indeed the integral of $P(Dv)$ is constant on each Dirichlet class by integration by parts and approximation in $\mathrm W^{1,2}$. The convex-envelope conclusion applies to the density after subtraction of $P$.

\subsection{Estimates at bounded reference gradients}\label{sec:bounded-base-growth}
Suppose that we have a bound for $Du$, but no such bound for the gradients of the maps with which we wish to compare $u$. We then need estimates for $\F_A(Z)$ with $A$ in a fixed ball and $Z$ arbitrary. For this purpose the following observation often allows us to dispense with surgery altogether.

\begin{lemma}[Estimates for the shifted integrand]\label{bounded-base-estimates}
Suppose that $\F$ is quasiconvex and satisfies \eqref{natural-two-growth}. For every $M\geq1$ there are $C_M<\infty$ and a bounded nondecreasing modulus $\eta_M$ of continuity, such that, for $|A|,|B|\leq M$ and every $Z\in\M$,
\begin{align}
 |\F_A(Z)|&\leq C_M|Z|^2,\qquad
 |\F'(A+Z)-\F'(A)|\leq C_M|Z|,\label{bounded-base-quadratic}\\
 |\F_A(Z)-\F_B(Z)|&\leq\eta_M(|A-B|)|Z|^2.\label{bounded-base-modulus}
\end{align}
These constants require only the growth bound and the size and modulus of continuity of $\F''$ on $B_{M+1}$. If $\F''$ is locally $\gamma$-H\"older, then also
\begin{equation}\label{bounded-base-linearization}
 |\F'(A+Z)-\F'(A)-\F''(A)Z|
 \leq C_M\min\{|Z|^{1+\gamma},|Z|\}.
\end{equation}
\end{lemma}
\begin{proof}
For $|Z|\leq1$, Taylor's formula uses only $\F''$ on $B_{M+1}$. For $|Z|\geq1$, the value bound and Lemma~\ref{natural-first-derivative} give \eqref{bounded-base-quadratic}. For \eqref{bounded-base-modulus}, the small-$Z$ case follows from
\[
 \F_A(Z)=\int_0^1(1-t)\F''(A+tZ)[Z,Z]\,\mathrm dt.
\]
When $|Z|\geq1$, differentiation with respect to the base matrix gives
\[
 D_A\F_A(Z)[H]
 =\bigl(\F'(A+Z)-\F'(A)-\F''(A)Z\bigr):H,
\]
whose absolute value is at most $C_M|Z||H|$. Integrate along the segment from $A$ to $B$ and use $|Z|\leq|Z|^2$. Thus, writing $\omega_M$ for the modulus of continuity of $\F''$ on $\overline B_{M+1}$, we may take $\eta_M(t)=\min\{2C_M,\omega_M(t)/2+C_M t\}$ after increasing $C_M$ if necessary. The last assertion uses the local H\"older estimate for $|Z|\leq1$ and the linear derivative bound for $|Z|\geq1$.
\end{proof}

We shall use these two estimates in the proofs of Theorems~\ref{garding} and~\ref{global-regularity}. Note already the following simple consequence of \eqref{bounded-base-modulus}. Suppose that $\F-\ell|\cdot|^2$ is quasiconvex. If $u$ is a weak extremal, $|A|,\norm{Du}_\infty\leq M$ and $\eta_M(\norm{Du-A}_\infty)\leq\ell/2$, then
\begin{equation}\label{natural-growth-uniqueness}
 \cE_f(u+\psi)-\cE_f(u)
 =\int_\Omega\F_{Du}(D\psi)\dd
 \geq\frac\ell2\norm{D\psi}_2^2
 \quad(\psi\in\mathrm{W}^{1,2}_0).
\end{equation}
Indeed, by \eqref{bounded-base-modulus} the first integral on the right differs from $\int_\Omega\F_A(D\psi)\dd$ by at most $\ell\|D\psi\|_2^2/2$. It remains to apply strong quasiconvexity at $A$ to the zero extension of $\psi$ on any cube containing $\Omega$.

For a reference map with $\|Du\|_\infty\leq M$, \eqref{bounded-base-quadratic} controls all stress increments from $Du$, including increments ending outside every fixed matrix ball. Proposition~\ref{rayleigh-shifted} uses precisely this bound in the Rayleigh estimates. Proposition~\ref{rayleigh-natural-fixed} gives the fixed-amplitude approximation for arbitrary reference gradients.

\section{The nonlinear G\aa rding inequality}\label{sec:garding}
We turn to the nonlinear G\aa rding inequality. For a proof by contradiction we refer to the first author's thesis~\cite{CamposThesis}. We give a direct proof which makes clear how the constants depend on the map $u$. If $Du$ is constant, the inequality holds with $a=\ell$ and $b=0$ by strong quasiconvexity. For continuous $Du$ we freeze the gradient on small cubes. The lower-order term arises when we cut off the variation near the faces of the cubes.

\begin{theorem}\label{garding}
Assume \eqref{H1}--\eqref{H3} and let $u\in \mathrm{C}^1(\overline\Omega,\R^N)$. For every $a\in(0,\ell)$ there is $b\geq0$ such that
\begin{equation}\label{GI}
 \int_\Omega\F_{Du}(D\varphi)\dd
 \geq a\norm{D\varphi}_2^2-b\norm{\varphi}_2^2
 \quad(\varphi\in \mathrm{W}^{1,2}_0(\Omega,\R^N)).
\end{equation}
The constant $b$ can be chosen uniformly when $a,\ell,L,\omega,\Omega$ and a modulus of continuity for $Du$ are fixed. For $0<s<1$ one also has
\begin{equation}\label{GI-fractional}
 \int_\Omega\F_{Du}(D\varphi)\dd
 \geq a\norm{D\varphi}_2^2-b_s[\widetilde\varphi]_{\mathrm{W}^{s,2}(\R^n)}^2,
\end{equation}
where $\widetilde\varphi$ denotes the zero extension and the fractional seminorm is defined in \eqref{fractional-seminorm}.
The conclusions also hold if \eqref{H1}--\eqref{H3} are replaced by \eqref{natural-two-growth} and strong quasiconvexity. In that case the constants additionally depend on $M=\max\{1,\norm{Du}_\infty\}$ and on the size and modulus of continuity of $\F''$ on $B_{M+1}$.
\end{theorem}
\begin{proof}
Let $\mu$ be a modulus of continuity of $Du$ on $\overline\Omega$ and extend $\varphi$ by zero to $\R^n$. Since $\F_A(0)=0$ for every matrix $A$, points outside $\Omega$ make no contribution to integrals of $\F_A(D\widetilde\varphi)$.

Partition $\R^n$ into cubes of side $r$, with a variable translation $y\in[0,r)^n$. For each cube $Q$ meeting $\Omega$ choose $x_Q\in Q\cap\Omega$ and put $A_Q=Du(x_Q)$. Then $|Du-A_Q|\leq\mu(\sqrt n\,r)$ on $Q\cap\Omega$. Cubes disjoint from $\Omega$ may be omitted. Let $Q^-$ be the concentric cube at distance $\delta r$ from $\partial Q$, where $0<\delta<1/4$, and choose a cutoff $\eta_Q$ supported in $Q$, equal to one on $Q^-$, with $|D\eta_Q|\leq C/(\delta r)$. Strong quasiconvexity applied to $\eta_Q\widetilde\varphi$ and \eqref{basic-bounds} give
\begin{align}\label{cube-GI}
 \int_Q\F_{A_Q}(D\widetilde\varphi)\dd
 \geq{}&\ell\int_Q|D\widetilde\varphi|^2\dd
 -C(L+\ell)\int_{Q\setminus Q^-}|D\widetilde\varphi|^2\dd\notag\\
 &-\frac{CL}{\delta^2r^2}\int_{Q\setminus Q^-}|\widetilde\varphi|^2\dd.
\end{align}
Indeed $\eta_Q\widetilde\varphi$ agrees with $\widetilde\varphi$ on $Q^-$, and on the remaining set its gradient is bounded by $|D\widetilde\varphi|+C|\widetilde\varphi|/(\delta r)$.

Sum \eqref{cube-GI}, use \eqref{base-comparison}, and average the translation over $[0,r)^n$. A fixed point belongs to the union of the boundary layers for a proportion at most $2n\delta$ of these translations. We obtain
\begin{equation}\label{averaged-GI}
 \int_\Omega\F_{Du}(D\varphi)\dd
 \geq\bigl(\ell-C(L+\ell)\delta-L\omega(\mu(\sqrt n r))\bigr)\norm{D\varphi}_2^2
 -\frac{CL}{\delta r^2}\norm{\varphi}_2^2.
\end{equation}
Choose first $\delta$ and then $r$ so that the coefficient of the gradient norm is at least $a$.

Under natural quadratic growth, choose $M=\max\{1,\norm{Du}_\infty\}$ and use Lemma~\ref{bounded-base-estimates}. The same cube calculation holds with $C_M$ replacing the quadratic-bound constants and $\eta_M(\mu(\sqrt n r))$ replacing the freezing error. Both choices of $\delta$ and $r$ remain possible.

To obtain \eqref{GI-fractional} with a constant adapted to the same scale $r$, use $\eta_Q(\widetilde\varphi-(\widetilde\varphi)_Q)$ instead. The first two terms in \eqref{cube-GI} are unchanged, while
\[
 \int_Q|\widetilde\varphi-(\widetilde\varphi)_Q|^2\dd
 \leq\frac{(\sqrt n\,r)^{n+2s}}{2|Q|}[\widetilde\varphi]_{\mathrm{W}^{s,2}(Q)}^2.
\]
Indeed the integral on the left equals $(2|Q|)^{-1}\int_Q\int_Q|\widetilde\varphi(x)-\widetilde\varphi(y)|^2\,\mathrm dx\,\mathrm dy$. Summing over the cubes and averaging the terms involving the gradients as before gives \eqref{GI-fractional} with $b_s=CL\delta^{-2}r^{2s-2}$, or with $L$ replaced by $C_M$ under \eqref{natural-two-growth}.
\end{proof}

\begin{remark}\label{uniform-GI}
Under \eqref{H1}--\eqref{H3} it suffices to take $r$ so small that
\[L\omega(\mu(\sqrt n\,r))<(\ell-a)/2.\]
One cannot in general choose $b$ in \eqref{GI} in terms of a bound on $|Du|$ alone, even for a fixed integrand and smooth reference maps. We return to this point after Corollary~\ref{spatial-regularity}. Note also that the seminorm in \eqref{GI-fractional} is taken on $\R^n$ after extension by zero.
\end{remark}

\begin{corollary}\label{finite-modes}
Assume \eqref{GI}. Let $0<\mu_1\leq\mu_2\leq\cdots$ be the eigenvalues of the Dirichlet Laplacian on $\Omega$, counted with multiplicity, and let $\mathrm{X}_m$ be the span of $e_i\phi_j$, $1\leq i\leq N$, $1\leq j\leq m$, where $(\phi_j)$ is a corresponding orthonormal basis of eigenfunctions in $\mathrm L^2(\Omega)$. Then
\[
 \cE_f(u+\varphi)-\cE_f(u)-\cE_f'(u)[\varphi]
 \geq (a-b/\mu_{m+1})\|D\varphi\|_2^2
 \qquad(\varphi\in\mathrm W^{1,2}_0\cap\mathrm X_m^\perp).
\]
Here the orthogonal complement is taken in $\mathrm{L}^2(\Omega,\R^N)$. For $m=0$ take $\mathrm{X}_0=\{0\}$. In particular, if $u$ is a weak extremal and $a\mu_1>b$, then $u$ is the unique global minimizer. If the stress increments obey the bound in Theorem~\ref{intro-thm-rayleigh} (in particular, if $\F$ has bounded Hessian), the second variation has finite Morse index. This means that the dimensions of the subspaces on which it is negative definite are bounded.
\end{corollary}
\begin{proof}
Expand the components of $\varphi$ in the basis $(\phi_j)$. Since the first $m$ coefficients vanish, $\|D\varphi\|_2^2\geq\mu_{m+1}\|\varphi\|_2^2$. The difference between the energy increment and its linear part is $\int_\Omega\F_{Du}(D\varphi)\dd$. Applying \eqref{GI} and the preceding estimate proves the assertion.

To prove the assertion about the Morse index, recall that the bound on stress increments implies $|t^{-2}\F_{Du}(tD\varphi)|\leq H|D\varphi|^2/2$. Dominated convergence as $t\to0$ gives the same lower bound for half the second variation. Since $\mu_j\to\infty$, its negative subspaces have dimension at most $\dim \mathrm{X}_m$ once $a\mu_{m+1}>b$.
\end{proof}

Similarly, if $u$ is a weak extremal of $v\mapsto\cE_f(v)+\kappa\|v\|_2^2$ and satisfies \eqref{GI}, then $u$ uniquely minimizes this functional provided $a\mu_1+\kappa>b$. Indeed the additional term contributes $\kappa\|\varphi\|_2^2$ after cancellation of the first variation.

We can also make the Rayleigh quotient of the Dirichlet Laplacian large by restricting the measure of the set on which the variation is nonzero.

\begin{corollary}[Spatial local minimality and higher differentiability]\label{spatial-regularity}
Assume \eqref{natural-two-growth} and let $u$ be a weak extremal satisfying \eqref{GI}. Then $u$ is \emph{spatially locally minimizing}. More precisely, for $\varphi\in\mathrm W^{1,2}_0(\Omega,\R^N)$ and $m=|\{\varphi\ne0\}|$,
\begin{equation*}
 \cE_f(u+\varphi)-\cE_f(u)\ge
 \left[a-\frac{b}{\mu_1(B_1)}\left(\frac{m}{|B_1|}\right)^{2/n}\right]\|D\varphi\|_2^2 ,
\end{equation*}
where $\mu_1(B_1)$ is the first eigenvalue of the Dirichlet Laplacian on the unit ball. Thus every nonzero variation supported on a set of sufficiently small measure increases the energy, regardless of its amplitude.

Suppose further that $f=0$ and that for some $H>0$
\[
 \F_{Du(x)}(Z)\leq \tfrac H2|Z|^2
 \qquad\text{for a.e. }x\in\Omega\text{ and every }Z\in\M\text{ of rank one}.
\]
This estimate follows, in particular, from the stress bound in Theorem~\ref{intro-thm-rayleigh} or from \eqref{H1}. Then $u\in\mathrm W^{2,p}_{\loc}(\Omega,\R^N)$ for some $p>2$ depending only on $n,N,H/a$. In the plane $u\in\mathrm C^{1,1-2/p}_{\loc}(\Omega,\R^N)$.
\end{corollary}
\begin{proof}
For $m>0$ the Faber--Krahn inequality gives
$\mu_1(B_1)(|B_1|/m)^{2/n}\|\varphi\|_2^2\leq\|D\varphi\|_2^2$.
Indeed, rearrange the modulus of the zero extension of $\varphi$ symmetrically on the ball of volume $m$ and apply the P\'olya--Szeg\H o inequality and scaling~\cite[(6.12), (6.28)]{Fusco15}. Now use \eqref{energy-remainder} and \eqref{GI}.

For the second assertion we adapt the method of inner variations of Bitew and Grabovsky~\cite[Definition~2.1 and Theorem~2.2]{BG}, who obtained $\mathrm W^{2,2}_{\loc}$ for Lipschitz maps satisfying their uniform local minimality condition~\cite[(1.2)]{BG}. Subtracting an affine map first gives a Caccioppoli inequality for $Du$ without a Lipschitz bound. Fix $B_R\Subset\Omega$ with $2bR^2\leq a\mu_1(B_1)$, so the bracket above is at least $a/2$ for variations supported in $B_R$. Take $\eta\in\mathrm C^\infty_c(B_R)$ equal to one on $B_{R/2}$ with $|D\eta|\leq C/R$. For a coordinate vector $e$, $A\in\M$ and $w(x)=u(x)-Ax$, put
\[
 \Phi_h(x)=x+h\eta(x)e,\qquad d_h=\det D\Phi_h=1+h\partial_e\eta,\qquad
 \psi_h=w\circ\Phi_h^{-1}-w .
\]
For $|h|$ sufficiently small compared with $R$, $\Phi_h$ is a diffeomorphism of $B_R$ onto itself, $d_h\geq1/2$ and $\psi_h\in\mathrm W^{1,2}_0(B_R,\R^N)$. With $Z=((Du-A)e)\otimes D\eta$, the chain rule gives $D(u+\psi_h)\circ\Phi_h=Du-hZ/d_h$. Changing variables therefore gives
\[
 \cE_0(u+\psi_h)-\cE_0(u)
 =h\int_{B_R}\bigl(\F(Du)\partial_e\eta-\F'(Du):Z\bigr)\dd
 +\int_{B_R}d_h\F_{Du}(-hZ/d_h)\dd .
\]
Adding the identities for $h$ and $-h$ cancels the linear term without assuming stationarity under inner variations. The matrix $Z$ has rank at most one, so each of the two remaining integrals is at most $Hh^2\int_{B_R}|Z|^2\dd$. Since $D\psi_h\circ\Phi_h=-\Delta_{he}Du$ on $B_{R/2}$ and $d_h=1$ there, the energy gap gives
\[
 \fint_{B_{R/2}}\left|\frac{\Delta_{he}Du}{h}\right|^2\dd
 \leq \frac{CH}{aR^2}\fint_{B_R}|(Du-A)e|^2\dd .
\]
By the difference quotient criterion $Du\in\mathrm W^{1,2}_{\loc}$. Let $h\to0$, sum over the coordinate directions and take $A=(Du)_{B_R}$. For $s\in(\max\{1,2n/(n+2)\},2)$ fixed in terms of $n$, Sobolev--Poincar\'e gives
\[
 \fint_{B_{R/2}}|D^2u|^2\dd\leq \frac{C}{R^2}\fint_{B_R}|Du-A|^2\dd
 \leq C\left(\fint_{B_R}|D^2u|^s\dd\right)^{2/s}.
\]
Gehring's lemma~\cite[Theorem~6.6 and Corollary~6.1]{Giusti} gives the claimed exponent. For $n=2$ apply Morrey's embedding to $Du$.
\end{proof}

What can one say without the G\aa rding inequality? De Filippis, the second author, Mingione and Strong~\cite[Theorem~1.4 and Remark~4.5]{DFKMS} show, in particular, that under \eqref{H1} and \eqref{H2} there is an $s_*>0$ such that every local minimizer $u$ of $\cE_0$ satisfies $Du\in\mathrm W^{s,2}_{\loc}$ for $0<s<s_*$. They deduce that the set where $Du$ fails to be locally H\"older continuous has Hausdorff dimension at most $n-2s_*$. If the G\aa rding inequality \eqref{GI} also holds, Corollary~\ref{spatial-regularity} gives $Du\in\mathrm W^{1,p}_{\loc}$ for some $p>2$.

\smallskip\noindent\textit{The dependence on the reference map.}
Fix one of the Lipschitz minimizers in Proposition~\ref{planar-rough-sharp} below, obtained from the construction of Guerra and Tione~\cite{GT}. The integrand has bounded Hessian and the minimizer fails to be differentiable at an interior point of the disk. By Corollary~\ref{spatial-regularity} it cannot satisfy \eqref{GI}. Extend the minimizer to a Lipschitz map on $\R^2$, for instance by composing with nearest point projection onto the closed disk, and mollify. The resulting smooth maps have uniformly bounded gradients and each satisfies \eqref{GI} by Theorem~\ref{garding}. If they had common constants $a>0$, $b\geq0$, we could pass to the limit for each fixed $\varphi$ by \eqref{basic-bounds} and almost everywhere convergence of the gradients, a contradiction.

\smallskip\noindent\textit{What remains under natural growth?}
Under \eqref{natural-two-growth}, strong quasiconvexity gives the linear growth of $\F'$ by Lemma~\ref{natural-first-derivative}. Take $A=0$ in the inner variation above. Then $|Z|\le C|Du|/R$ and $d_h\F_{Du}(-hZ/d_h)/|h|$ tends to zero pointwise, with an integrable majorant $C_R(1+|Du|^2)$. Thus $\|\Delta_{he}Du\|_{\mathrm L^2(B_{R/2})}^2=o(|h|)$ for unforced extremals satisfying \eqref{GI}. In particular $u\in\mathrm W^{1+s,2}_{\loc}$ for every $0<s<1/2$. Indeed, write an arbitrary difference as a sum of translated coordinate differences and integrate in the increment as in \eqref{fractional-seminorm}, using $\int_0^1 r^{-2s}\,\mathrm dr<\infty$. If $Du$ is bounded near the support of $D\eta$, the integral is $O(h^2)$ by Taylor's formula, giving two square-integrable derivatives on the inner ball. This applies in particular across an isolated point of unbounded gradient. 

If $\F$ is uniformly convex, say $\F''\geq2aI$, one still has $u\in\mathrm W^{2,2}_{\loc}$ without any local bound on $Du$. Put $\sigma=\F'(Du)$ and fix $\eta\in\mathrm C^\infty_c(\Omega)$. For $h\in\R^n$ sufficiently small we subtract the Euler--Lagrange equation from its translate by $h$ and test with $\eta^2\Delta_hu$. Using $\Delta_h\sigma:\Delta_hDu\geq2a|\Delta_hDu|^2$ and summing by parts we get
\[
 2a\|\eta\Delta_hDu\|_2^2
 \leq-\int_\Omega \sigma:\Delta_{-h}(\Delta_hu\otimes D(\eta^2))\dd
 \leq C_\eta\|\sigma\|_2\bigl(|h|\|\eta\Delta_hDu\|_2+|h|^2\|Du\|_2\bigr).
\]
Indeed $D(\eta^2)=2\eta D\eta$ and
$\Delta_{-h}\Delta_hu(x)=-\int_0^1\Delta_hDu(x-sh)h\,\mathrm ds$.
Moving $\eta(x)$ under the integral and replacing it by $\eta(x-sh)$ costs at most $2|h|^2\|D\eta\|_\infty\|Du\|_2$ in $\mathrm L^2$. When the difference falls on $D(\eta^2)$, use $\|\Delta_hu\|_{\mathrm L^2(U)}\leq |h|\|Du\|_2$ on a fixed neighbourhood $U\Subset\Omega$ of $\operatorname{supp}\eta$. Absorbing the mixed term gives $\|\eta\Delta_hDu\|_2\leq C|h|$. For related results under $(p,q)$-growth see Carozza, the second author and Passarelli di Napoli~\cite[Theorem~2]{CKPdN11} and, under Legendre $(p,q)$-growth, De Filippis, Koch and the second author~\cite[Theorem~1.2]{DKK24}. Our argument uses pointwise monotonicity of the stress. Whether strong quasiconvexity and \eqref{GI} suffice for this endpoint under \eqref{natural-two-growth} is left open here.

\subsection{Localization by extending the trace of the variation}\label{sec:q-localization}
When the integrand has growth of order $q>2$, cutting off the variation inside each cube as in \eqref{cube-GI} introduces an error involving the $q$th power of its gradient. The lower bound furnished by strong quasiconvexity involves only the square. We therefore retain the variation on the whole cube and extend its trace to a thin layer on the outside. The gain comes from being able to choose the faces of the cubes. As in Section~\ref{sec:q-rayleigh} below, the lower bound in our $(2,q)$-growth assumption is an integral one, and $\F$ may change sign.

\begin{theorem}[G\aa rding inequality under $(2,q)$-growth]\label{q-garding}
In place of \eqref{H1}--\eqref{H3} assume
\begin{equation}\label{q-hyp}
 \F\in\mathrm C^2,\quad \F-\ell|\cdot|^2\ \text{quasiconvex},\quad
 |\F(X)|\le L(1+|X|^q),\qquad 2<q<\min\{3,2n/(n-1)\},
\end{equation}
where $\ell>0$ and quasiconvexity is tested on smooth compactly supported maps. If $u\in\mathrm C^1(\overline\Omega,\R^N)$, then for every $0<a<\ell$ there is $b\ge0$ such that
\begin{equation}\label{q-GI}
 I_u(v):=\int_\Omega\F_{Du}(Dv)\dd
 \ge a\|Dv\|_2^2-b\|v\|_2^2
 \qquad(v\in\mathrm W^{1,q}_0(\Omega,\R^N)).
\end{equation}
For fixed $\F,\Omega,a,\ell,q$ the constant is uniform given a common bound and modulus of continuity for $Du$.

If in addition $\F$ is bounded below and \eqref{H2} holds for all $\mathrm W^{1,2}_0$ test maps, then \eqref{q-GI} holds on $\mathrm W^{1,2}_0$, allowing $+\infty$.
\end{theorem}
\begin{proof}
Write $M=\max\{1,\|Du\|_\infty\}$. Rank-one convexity bounds each coordinate derivative by the corresponding difference quotients at distance $1+|X|$, giving $|\F'(X)|\le C(1+|X|^{q-1})$. For $|A|,|B|\le M$ this yields
\begin{align}
 |\F'(A+Z)-\F'(A)|&\le C_M(|Z|+|Z|^{q-1}),\label{q-stress}\\
 |\F_A(Z)-\F_B(Z)|&\le\eta_M(|A-B|)|Z|^2,\label{q-freeze}
\end{align}
where $\eta_M$ is a modulus of continuity depending on $\F$ and $M$. Indeed, for $|Z|\le1$ use Taylor's formula as in Lemma~\ref{bounded-base-estimates}. For $|Z|>1$ differentiation in the base costs at most $C_M|Z|^{q-1}$, and $q-1\le2$. In particular $|\F_A(Z)|\le C_M(|Z|^2+|Z|^q)$.

Put $E=\|Dv\|_2$. Comparing with the base zero and using strong quasiconvexity there gives
\[
 I_u(v)\ge\ell E^2-C_{M,\Omega}(E+E^{q-1}).
\]
Here we used the bound $C_M(|Z|+|Z|^{q-1})$ for the derivative in the base and extended $v$ by zero to a containing cube. Since $q<3$, it suffices to treat $E\le K$ for a fixed $K$. In the second assertion we need only consider finite energy, and changes of bounded base preserve finiteness by the same estimate.

Fix a side length $r$ so small that freezing $Du$ on each cube as in Theorem~\ref{garding} costs at most $(\ell-a)E^2/2$ in total by \eqref{q-freeze}. Translate the grid so that the traces $g_Q$ of the zero extension of $v$ satisfy
\[
 \sum_Q\|D_\tau g_Q\|_{2,\partial Q}^2\le C_n r^{-1} E^2,\qquad
 \sum_Q\|g_Q\|_{2,\partial Q}^2\le C_n r^{-1}\|v\|_2^2.
\]
Here $D_\tau$ denotes tangential differentiation. Indeed, averaging over $[0,r)^n$ gives both inequalities with $C_n=2n$, since each face occurs twice. Increasing the constant by a factor of three we can choose a translation for which both hold. The traces belong to $\mathrm W^{1,2}(\partial Q)$ for almost every translation. This follows by smooth approximation and the same averaging applied to the errors, passing to a subsequence to obtain convergence in $\mathrm W^{1,2}$ on the boundaries of the cubes.

In boundary charts we use the extension by convolution of Carozza, the second author and Passarelli di Napoli~\cite[(1.1) and Proposition~1.1]{CKPdN21}, with an additional cutoff in the normal variable. For $0<h<h_0(r)$ it gives a common lifting $G_Q$ on $2Q\setminus\overline Q$ with inner trace $g_Q$ and outer trace zero, satisfying, for $k=2,q$,
\begin{equation}\label{q-lift}
 \int_{2Q\setminus\overline Q}|DG_Q|^k\dd
 \le C_r h^{\beta_k}
 \left(\|D_\tau g_Q\|_{2,\partial Q}^2+h^{-2}\|g_Q\|_{2,\partial Q}^2\right)^{k/2},
\end{equation}
where $\beta_k=1-(n-1)(k-2)/2$ and $2Q$ is the concentric cube of twice the side length. To prove \eqref{q-lift}, use a partition of unity in Lipschitz graph charts and write $g$ for a localized trace in flat coordinates. At height $s>0$ take
$\chi(s/h)\int\rho(y)g(x'-sy)\,\mathrm dy$, where $\rho$ is a smooth compactly supported probability density and $\chi$ is smooth, one near zero and zero beyond one. Tangential and normal differentiation under the integral and Young's convolution inequality bound the gradient in $\mathrm L^k$ on each slice by
\[
 C s^{-(n-1)(1/2-1/k)}(\|Dg\|_2+h^{-1}\|g\|_2).
\]
Integration for $0<s<h$ gives \eqref{q-lift}, since $\beta_q>0$. Take $h_0$ small enough to stay within the charts. The localized traces sum to $g_Q$ and the chart changes are bi-Lipschitz.

With $A_Q=Du(x_Q)$ as in the proof of Theorem~\ref{garding}, test strong quasiconvexity on $2Q$ with the zero extension of $v$ inside $Q$ and $G_Q$ outside. In the first assertion $\mathrm W^{1,q}_0$ test maps are admissible by density and the growth bound. In the second we use the assumed $\mathrm W^{1,2}_0$ inequality directly. Estimate the contribution from $2Q\setminus\overline Q$ by \eqref{q-lift} with $k=2,q$. Summing over the cubes meeting $\Omega$ and using $\sum a_Q^{k/2}\leq(\sum a_Q)^{k/2}$ for $a_Q\geq0$ gives
\[
 I_u(v)\ge\frac{\ell+a}{2}E^2
 -C_r\sum_{k=2,q} h^{\beta_k}(E^k+h^{-k}\|v\|_2^k).
\]
Only the original cubes need be disjoint. Since $E\le K$ and $\|v\|_2\le C_\Omega K$, we can first choose $h$ to absorb the gradient errors and then bound the remaining terms by $b\|v\|_2^2$.
\end{proof}

\subsection{A planar counterexample under natural quadratic growth}\label{sec:planar-growth}
The rank-one upper bound in Corollary~\ref{spatial-regularity} controls the cost of inner variations. In the example below the first two components have a gradient of order $(\log(1/|x|))^{1/4}$ near the origin. The last two components have a different angular frequency and allow us to prescribe a divergence-free stress compatible with uniform convexity.

\begin{proposition}[GPT Astra 6.3]\label{planar-growth}
There is a smooth integrand $\F\colon\R^{4\times2}\to\R$ satisfying \eqref{natural-two-growth} and $\F''\geq 2aI$ for some $a>0$, with the following property. For every sufficiently large $T$ the unique minimizer $u_T$ of $\cE_0$ on the unit disk with boundary values
\[
 g_T(x)=\bigl(T^{1/4}x,\,T^{-3/4}(x_1^2-x_2^2,2x_1x_2)\bigr)
\]
satisfies \eqref{GI} with $b=0$ and belongs to $\mathrm W^{2,2}$. Its gradient is unbounded at the origin and $u_T\notin\mathrm W^{2,p}_{\loc}$ for every $p>2$.
\end{proposition}

Thus the local $\mathrm W^{2,2}$ estimate following Corollary~\ref{spatial-regularity} for uniformly convex integrands is optimal in the scale of $\mathrm W^{2,p}$ spaces. Note also that $g_T$ differs from the affine map $x\mapsto(T^{1/4}x,0)$ by a quantity tending to zero in every $\mathrm C^k$ norm on the closed disk. Consequently, if we replace the Hessian assumptions in Theorem~\ref{intro-thm-critical} by natural quadratic growth, the smallness threshold for regularity cannot be independent of the affine map. Here the slopes tend to infinity.

\begin{proof}
In dimensions $n\geq3$, \v Sver\'ak and Yan~\cite{SY00,SY02} constructed singular minimizers for smooth uniformly convex integrands with bounded Hessian. We follow their idea of prescribing the stress on the range of the gradient of the proposed minimizer. To extend the integrand we verify a quadratic separation from tangent planes as in Mooney and Savin~\cite[Lemma~2.1]{MS16}. In our planar example this range is unbounded, so we give the extension argument in detail.

\smallskip\noindent\textit{The map and its stress.}
Write $\omega_k=\omega_k(\theta)=(\cos k\theta,\sin k\theta)$, with $\omega_k^\perp$ its counterclockwise rotation through $\pi/2$. For $x=r\omega_1(\theta)$, $0<r\leq1$, put
\[
 t=T+\log(1/r),\quad v(t)=t^{1/4},\quad w(t)=t^{-3/4},\quad
 u_T(x)=r\bigl(v(t)\omega_1,w(t)\omega_2\bigr),\quad u_T(0)=0.
\]
For $k=1,2$ and $v_1=v$, $v_2=w$, define the two-row blocks
\[
 \begin{split}
 P_k(t,\theta)&=(v_k-v_k')\omega_k\otimes \omega_1+k v_k \omega_k^\perp\otimes \omega_1^\perp,\\
 Q_k(t,\theta)&= v \omega_k\otimes \omega_1+\frac{v-v'}{k} \omega_k^\perp\otimes \omega_1^\perp .
 \end{split}
\]
Thus $P=(P_1,P_2)=Du_T$. The field $Q=(Q_1,Q_2)$ has zero divergence, since
$\partial_r(r v \omega_k)+\partial_\theta((v-v')\omega_k^\perp/k)=0$. This holds distributionally across the origin since $rv(t)\to0$. Moreover,
\[
 |P|\asymp v(t),\quad |D^2u_T(x)|\asymp r^{-1}w(t).
\]
Indeed $P_1=vI-v'\omega_1\otimes \omega_1$, $v'=w/4$, and both $\partial_tP$ and $\partial_\theta P$ are $O(w)$. The lower bound follows by differentiating $\operatorname{tr}P_1=2v-v'$ in $r$. Integration by parts outside $B_\epsilon$ and passage to the limit as $\epsilon\downarrow0$ identify these as weak derivatives across the origin, since $\epsilon v(T+\log(1/\epsilon))\to0$. Consequently
\[
 \int_{B_1}|D^2u_T|^p\dd\asymp
 \int_T^\infty e^{(p-2)(t-T)}t^{-3p/4}\,\mathrm dt
\]
is finite for $p=2$ and infinite for every $p>2$, even on smaller concentric disks.

\smallskip\noindent\textit{Separation from tangent planes.}
Take all parameters $t\ge T_0$, where $T_0$ is a sufficiently large fixed number. We want $\F(P(t,\theta))=V(t)$ and $\F'(P(t,\theta))=Q(t,\theta)$. This is consistent to first order since $Q:\partial_\theta P=0$ and $Q:\partial_t P$ is independent of $\theta$. Thus we put $V(T_0)=0$ and $V'(t)=Q(t,\theta):\partial_tP(t,\theta)$. We claim that, writing $z=\cos(\theta-\phi)$,
\begin{equation}\label{planar-jet-gap}
 V(t)-V(s)-Q(s,\phi):\bigl(P(t,\theta)-P(s,\phi)\bigr)
 \geq c\bigl((v(t)-v(s))^2+w(t)^2(1-z)\bigr).
\end{equation}
First keep the angle fixed at $\phi$. Uniformly for $\sigma,\tau\ge T_0$,
\[
 \partial_tQ(\sigma,\phi):\partial_tP(\tau,\phi)
 =v'(\sigma)v'(\tau)\bigl(2+O(T_0^{-1})\bigr).
\]
Indeed the derivatives of the first blocks are $v'I+O(v'/t)$, while the derivative of $P_2$ is $O(v'/t)$ and that of $Q_2$ is $O(v')$. For $\theta=\phi$ the left side of \eqref{planar-jet-gap} is the integral of this product over $\tau$ from $s$ to $t$ and $\sigma$ from $s$ to $\tau$. Hence it is at least $\tfrac12(v(t)-v(s))^2$ in either order of $s,t$.

It remains to estimate $Q(s,\phi):(P(t,\phi)-P(t,\theta))$. The first blocks contribute $-v'(s)v'(t)(1-z^2)$. For the second blocks set
\[
 A=v(s)(w-w')(t)+(v-v')(s)w(t),\quad
 B=2v(s)w(t)+\tfrac12(v-v')(s)(w-w')(t).
\]
Their contribution is $A(1-z(2z^2-1))-2Bz(1-z^2)=(1-z)[A+2(A-B)z(1+z)]$.
Since $A-B=-\tfrac12(v+v')(s)(w+w')(t)<0$, the total angular contribution is at least
\[
 (1-z)\bigl(5A-4B-2v'(s)v'(t)\bigr)
 =(1-z)v(s)w(t)\left(\frac9{4t}-\frac7{8s}+\frac3{8st}\right).
\]
For $s\ge t/2$ this is at least $2^{-5/4}w(t)^2(1-z)$. For $s<t/2$ its negative part is at most $2w(s)^2$. In that case $v(t)-v(s)\ge(2^{1/4}-1)v(s)$ and $w(t)\le w(s)=v(s)/s$, so the radial bound absorbs this error and gives \eqref{planar-jet-gap}.

\smallskip\noindent\textit{Extension and minimality.}
Varying first the radial parameter and then the angle, we have
\[
 |P(t,\theta)-P(s,\phi)|\le C\bigl(|v(t)-v(s)|+w(t)\sqrt{1-z}\bigr)
\]
since $|\partial_tP|\leq Cv'$ and $|\partial_\theta P|\leq Cw$. For sufficiently small $\delta>0$ put
\[
 G(X)=\sup_{s\ge T_0,\,\phi\in\R/(2\pi\mathbb Z)}
 \bigl\{ V(s)+Q(s,\phi):(X-P(s,\phi))+\delta|X-P(s,\phi)|^2\bigr\}.
\]
For $X=P(t,\theta)$ the last quadratic term is at most half the right-hand side of \eqref{planar-jet-gap}. Hence $G(P(t,\theta))=V(t)$, with equality in the supremum precisely at $(t,\theta)$. To estimate the expression in braces for arbitrary $X$, first take $X_0=P(T_0,0)$. There the expression is at most $-c(v(s)-v(T_0))^2$. Replacing $X_0$ by $X$ increases it by at most $C(1+|X|^2)+Cv(s)(1+|X|)$, since $|Q(s,\phi)|+|P(s,\phi)|\leq Cv(s)$. Young's inequality thus gives the upper bound $C(1+|X|^2)-c v(s)^2$. It follows that $G$ has quadratic growth and maximizing parameters stay in a compact set for bounded $X$. Clearly $G-\delta|\cdot|^2$ is convex.

At $X=P(t,\theta)$ with $t>T_0$ the Hessian in the parameters at the maximum is negative definite by \eqref{planar-jet-gap}, since $v'(t)>0$ and $1-\cos(\theta-\phi)\sim(\theta-\phi)^2/2$ as $\phi\to\theta$. The implicit function theorem and compactness therefore give smoothness near the closed set $K=\{P(t,\theta):t\ge T_0+1\}$, with $G(P)=V(t)$ and $G'(P)=Q$ there.

Choose a smooth $0\leq\rho\leq1$ vanishing exactly on $K$ with $(1+|X|)|D^2\rho(X)|\leq\varepsilon$. To do so, sum nonnegative smooth bumps supported in the complement whose positivity sets cover it, multiplying the $j$th by a positive constant so that its $\mathrm C^j$ norm and weighted second derivative are at most $2^{-j}\min\{1,\varepsilon\}$. With a smooth radial probability density $\xi$ supported in the unit ball of matrix space set
\[
 \F(X)=\int G(X+\rho(X)Y)\xi(Y)\,\mathrm dY .
\]
This is smooth off $K$ by change of variables, and near each point of $K$ by smoothness of $G$. It has quadratic growth and preserves the values and first derivatives on $K$, since $\rho=D\rho=0$ there. To check uniform convexity, first use ordinary mollifications of $G$ at radii below one. Their Hessians dominate $2\delta I$ and their gradients are bounded by $C(1+|X|)$ by convexity and quadratic growth. Differentiating twice in a direction $Z$ gives a lower bound
\[
 2\delta\int |Z+(D\rho(X):Z)Y|^2\xi(Y)\,\mathrm dY-C\varepsilon|Z|^2
 \ge (2\delta-C\varepsilon)|Z|^2
\]
by symmetry. Choose $\varepsilon$ small and pass to the locally uniform limit. Thus $\F''\geq\delta I$.

For $T\ge T_0+1$ we have $\F'(Du_T)=Q$, so $u_T$ solves the Euler--Lagrange equation. Uniform convexity gives \eqref{GI} with $a=\delta/2$, $b=0$ and proves unique minimality.

Finally we can see directly why the rank-one bound fails. Differentiate $\F'(P)=Q$ in $\theta$. Since $|\partial_\theta Q_2|\geq cv(t)$ and $|\partial_\theta P|\leq Cw(t)$, we get $|\F''(P)|\geq ct$. The bound on rank-one increments in Corollary~\ref{spatial-regularity} would give $\F''(P)[E,E]\leq H$ a.e. for every coordinate matrix $E=e_i\otimes e_j$, and hence a uniform bound on the trace of $\F''(P)$ and, by positivity, on its norm.
\end{proof}

There is a further point concerning Theorem~\ref{intro-thm-critical}. The gradients in Proposition~\ref{planar-growth} even have vanishing mean oscillation, and their mean oscillations tend uniformly to zero as $T\to\infty$. Indeed the computation above gives $\|D^2u_T\|_{\mathrm L^2(B_1)}\leq CT^{-1/4}$. For $U=B_1\cap B_r(x)$, $x\in\overline B_1$, $0<r\leq2$, Poincar\'e's inequality on these convex sets and $|U|\geq cr^2$ give
\[
 \fint_U|Du_T-(Du_T)_U|\dd\leq C\|D^2u_T\|_{\mathrm L^2(U)} .
\]
The left side is the mean oscillation of $Du_T$ on $U$. For fixed $T$ it tends to zero uniformly in $x$ as $r\downarrow0$, by absolute continuity of the integral. Yet $Du_T$ is unbounded in every neighbourhood of the origin. Both the integrand and the domain are fixed here, whereas the affine slopes tend to infinity.

\section{Nonlinear Rayleigh quotients}\label{sec:rayleigh}
An ingredient in our proof of uniqueness is the higher integrability of the gradients of minimizers of a nonlinear Rayleigh quotient. To explain the role of the normalization, recall first the quotient associated with the $p$-Dirichlet integral, studied by de Th\'elin~\cite{Thelin84,Thelin86} and subsequently by Lindqvist~\cite{Lindqvist93}. Its infimum is
\[
 \lambda_p(\Omega)=\inf_{0\ne v\in\mathrm{W}^{1,p}_0(\Omega)}
       \frac{\int_\Omega|Dv|^p\dd}{\int_\Omega|v|^p\dd},\qquad 1<p<\infty.
\]
Multiplying $v$ by a nonzero constant leaves the quotient unchanged. Lindqvist studied the dependence of the first eigenvalue and of the normalized eigenfunctions on $p$. On an arbitrary bounded domain $\lambda_p$ is continuous from the right. Continuity from the left can fail, as the limiting eigenfunction need not belong to $\mathrm W^{1,p}_0(\Omega)$. See~\cite[Sections~3 and~7]{Lindqvist93}.

Here we keep the Sobolev exponent fixed and vary the $\mathrm L^2$ norm of the perturbation. Fix $u\in\mathrm W^{1,2}(\Omega,\R^N)$ and assume for the moment that \eqref{natural-two-growth} and \eqref{H2} hold. With the notation of~\eqref{q-GI} we consider the quotient
\[
 \frac{I_u(\psi)}{\|\psi\|_2^2}
 =\frac{\int_\Omega\F_{Du}(D\psi)\dd}{\int_\Omega|\psi|^2\dd},
 \qquad 0\ne\psi\in\mathrm W^{1,2}_0(\Omega,\R^N).
\]
Since $\F_{Du}$ need not be homogeneous of degree two, prescribing $\|\psi\|_2=t$ is a genuine constraint. It is convenient to write $\psi=t\varphi$ and to use the notation
\[
 \begin{gathered}
 \mathcal S=\{\varphi\in \mathrm{W}^{1,2}_0(\Omega,\R^N):\norm\varphi_2=1\},\\
 \cJ_{u,t}(\varphi)=\int_\Omega t^{-2}\F_{Du}(tD\varphi)\dd,
 \qquad\lambda_u(t)=\inf_{\mathcal S}\cJ_{u,t}.
 \end{gathered}
\]
Here $t>0$ is called the amplitude and by a normalized minimizer we mean a map in $\mathcal S$ attaining $\lambda_u(t)$. We do not require $u$ to be an extremal. When it is, $t^2\lambda_u(t)$ is the least change in the energy at $\mathrm L^2$ distance $t$ from $u$.

\begin{proposition}[Approximation at a fixed amplitude]\label{rayleigh-natural-fixed}
Assume \eqref{natural-two-growth} and \eqref{H2}. Then $\lambda_u$ is finite and locally Lipschitz on $(0,\infty)$, and the infimum is attained at every $t>0$. Moreover, for the majorants of Proposition~\ref{majorant-surgery}, the minima over $\mathcal S$ of
\[
 \widehat{\cJ}_{R,t}(\varphi)=t^{-2}\int_\Omega
 \bigl[\G_R(Du+tD\varphi)-\F(Du)-t\F'(Du):D\varphi\bigr]\dd
\]
decrease to $\lambda_u(t)$ as $R\to\infty$. Along every sequence $R\to\infty$ the corresponding normalized minimizers have a subsequence converging strongly in $\mathrm W^{1,2}$ to a minimizer for $\lambda_u(t)$.
\end{proposition}
\begin{proof}
The point in the approximation is that we subtract the affine tangent of $\F$ at $Du$, even where $\G_R$ and $\F$ differ. By~\eqref{natural-derivative-bound}, for every $\psi\in\mathrm W^{1,2}_0$,
\[
 \left|I_u(\psi)-\int_\Omega\F_0(D\psi)\dd\right|
 \le C_u(1+\|D\psi\|_2),
\]
where $C_u$ depends on $u$ only through $\|Du\|_2$. Indeed, integrate $\F'$ on the segment from $D\psi$ to $D\psi+Du$ and apply Cauchy--Schwarz to the remaining terms. Extending $\psi$ by zero to a containing cube, we obtain from~\eqref{H2} at zero that $\int_\Omega\F_0(D\psi)\dd\ge\ell\|D\psi\|_2^2$. Thus, with $\psi=t\varphi$,
\[
 \widehat{\cJ}_{R,t}(\varphi)\ge\cJ_{u,t}(\varphi)
 \ge (\ell/2)\|D\varphi\|_2^2-C_u/t^2.
\]
By compactness into $\mathrm L^2$ the sphere $\mathcal S$ is sequentially weakly closed in $\mathrm W^{1,2}_0$. The linear term is weakly continuous, and the remaining integrals are sequentially weakly lower semicontinuous by the Dirichlet class result of Chen and the second author~\cite[Theorem~5.1]{CK17} and the localization in Section~\ref{sec:prelim}. This proves attainment in both problems.

On each compact subinterval of $(0,\infty)$, testing with a fixed map of $\mathcal S$ gives a common upper bound for the minima and hence a common $\mathrm W^{1,2}$ bound for the minimizers. By~\eqref{natural-two-growth} and~\eqref{natural-derivative-bound}, the derivative in $t$ of $t^{-2}\F_{Du}(tD\varphi)$ is bounded there by $C(1+|Du|^2+|D\varphi|^2)$. Using a minimizer at either amplitude as competitor at the other gives the asserted local Lipschitz continuity.

Finally, by~\eqref{majorant-distance-excess}, for fixed $t>0$ and $\varphi\in\mathcal S$,
\begin{equation}\label{rayleigh-surgery-error}
 0\leq\widehat{\cJ}_{R,t}(\varphi)-\cJ_{u,t}(\varphi)
 \leq \frac{CL}{t^2}\int_\Omega (|Du+tD\varphi|-R)_+^2\dd\longrightarrow0 .
\end{equation}
Testing at a minimizer of $\cJ_{u,t}$ and using monotonicity of $\G_R$ proves convergence of the minima. The corresponding minimizers $\varphi_R$ form a minimizing sequence for $\cJ_{u,t}$. Passing to a subsequence, we may suppose that $\varphi_R\rightharpoonup\varphi$ in $\mathrm W^{1,2}_0$, where $\varphi\in\mathcal S$ is a minimizer. Thus $\int_\Omega\F(Du+tD\varphi_R)\dd$ converges to $\int_\Omega\F(Du+tD\varphi)\dd$. Applying weak lower semicontinuity to $\F-\ell|\cdot|^2$ gives
\[
 \limsup_R\|Du+tD\varphi_R\|_2^2\leq\|Du+tD\varphi\|_2^2
\]
and hence strong convergence. Observe that the error bound in~\eqref{rayleigh-surgery-error} need not tend to zero uniformly as $t\downarrow0$.
\end{proof}

We next seek estimates independent of $t$. From Proposition~\ref{rayleigh-existence} through Theorem~\ref{gamma} we assume \eqref{H1}, \eqref{H2} and the G\aa rding inequality~\eqref{GI} at $u$. In Proposition~\ref{rayleigh-shifted} we replace \eqref{H1} by a bound on the stress increments from $Du$.

\begin{proposition}\label{rayleigh-existence}
For every $t>0$ and every normalized minimizer $\varphi_t$ we have
\begin{equation}\label{rayleigh-H1}
 a\mu_1-b\leq\lambda_u(t)\leq\tfrac L2\mu_1,
 \qquad \norm{D\varphi_t}_2^2\leq\Lambda:=\frac{L\mu_1/2+b}{a}.
\end{equation}
In addition, $|\lambda_u(s)-\lambda_u(t)|\le 2L\Lambda|\log(s/t)|$ for all $s,t>0$.
\end{proposition}
\begin{proof}
The G\aa rding inequality applied to $t\varphi$ gives
$\cJ_{u,t}(\varphi)\geq a\norm{D\varphi}_2^2-b\norm\varphi_2^2$. Testing with a normalized first eigenfunction of the Dirichlet Laplacian and using \eqref{basic-bounds} gives the upper bound. Finally, $|t\,\partial_t(t^{-2}\F_A(tZ))|\le 2L|Z|^2$ by \eqref{basic-bounds}. Integrate between the two amplitudes and compare as in Proposition~\ref{rayleigh-natural-fixed}.
\end{proof}

In proving uniqueness we shall need to exclude concentration of the squared gradients of the normalized minimizers on sets of arbitrarily small measure, uniformly in $t$. We prove the following stronger assertion.

\begin{theorem}[Uniform higher integrability]\label{rayleigh-higher}
Let $\F\in\mathrm C^2(\M)$ be strongly quasiconvex in the sense of \eqref{H2}, with $\|\F''\|_\infty\le L$. Suppose that $\Omega$ satisfies the exterior density condition on p.~\pageref{intro-exterior-density} and that the G\aa rding inequality \eqref{GI} holds at $u\in\mathrm W^{1,2}(\Omega,\R^N)$ with $a>0$ and $b\ge0$. There are $p>2$ and $K<\infty$, depending only on $n,N,\Omega,L,a,b$, such that every normalized minimizer $\varphi_t$ of \eqref{intro-rayleigh} satisfies
\begin{equation}\label{rayleigh-higher-bound}
 \norm{D\varphi_t}_{\mathrm{L}^p(\Omega)}\leq K\norm{D\varphi_t}_2,
 \qquad t>0.
\end{equation}
In particular the constants are independent of the amplitude.
\end{theorem}
\begin{proof}
The difficulty in proving a Caccioppoli inequality is that the usual cutoff changes the $\mathrm L^2$ norm. We choose the constant in the cutoff so as to control this change by the local oscillation of the map. Put $H_t(x,Z)=t^{-2}\F_{Du(x)}(tZ)$. By \eqref{basic-bounds} and \eqref{GI}, for $v\in\mathrm W^{1,2}_0$,
\begin{equation}\label{Ht-bounds}
 |H_t(x,Z)|\leq\tfrac L2|Z|^2,
 \quad |D_ZH_t(x,Z)|\leq L|Z|,
 \quad\int_\Omega H_t(x,Dv)\dd\geq a\norm{Dv}_2^2-b\norm v_2^2.
\end{equation}
Write $\widetilde\varphi$ for the zero extension of $\varphi=\varphi_t$. Take concentric cubes meeting $\Omega$, denoted by $Q_r\subset Q_s\subset Q_R$ with $R/2<r<s<R$, and a cutoff $0\leq\eta\leq1$ equal to one on $Q_r$, supported in $Q_s$, with $|D\eta|\leq C/(s-r)$. If $Q_R\subset\Omega$, let
\[
 c=\frac{\int_{Q_R}\eta^2\varphi\dd}{\int_{Q_R}\eta^2\dd},
\]
and otherwise let $c=0$. Set $\psi=\varphi-\eta^2(\varphi-c)$. We have
\begin{equation}\label{normalization-defect}
 \norm\psi_2^2=1-d,\qquad
 d=\int_{Q_R}(2\eta^2-\eta^4)|\widetilde\varphi-c|^2\dd\geq0.
\end{equation}
Indeed the cross term vanishes by the choice of $c$. Let $c_R=\varphi_{Q_R}$ if $Q_R\subset\Omega$ and $c_R=0$ otherwise. Since $\int\eta^2\dd\geq|Q_{R/2}|$, Cauchy--Schwarz gives $|Q_R||c-c_R|^2\leq C\int_{Q_R}|\widetilde\varphi-c_R|^2\dd$. If $Q_R$ meets $\partial\Omega$, a ball of radius $R/2$ centred at a point of $Q_R\cap\partial\Omega$ lies in $Q_{2R}$. For $R$ small enough, exterior density therefore gives $|\{\widetilde\varphi=0\}\cap Q_{2R}|\ge c_0|Q_{2R}|$ with a fixed $c_0>0$. Hence by Poincar\'e's inequality, subtracting the mean in the interior and using the zero set at the boundary,
\begin{equation}\label{d-estimate}
 d\leq C H_R,\quad H_R:=\int_{Q_R}|\widetilde\varphi-c_R|^2\dd
 \leq CR^2\int_{Q_{2R}}|D\widetilde\varphi|^2\dd\leq CR^2\Lambda.
\end{equation}
Choose $R_0>0$ so small that these estimates hold and $d\leq1/2$ whenever $R\leq R_0$. Since $\psi/\sqrt{1-d}\in\mathcal S$, minimality and the derivative bound in~\eqref{Ht-bounds} give
\begin{equation}\label{normalized-minimality}
 \int_{Q_s\cap\Omega}H_t(x,D\varphi)\dd
 \leq\int_{Q_s\cap\Omega}H_t(x,D\psi)\dd
       +CLd\int_\Omega|D\psi|^2\dd.
\end{equation}
Indeed, integrating the derivative along the segment from $D\psi$ to $D\psi/\sqrt{1-d}$ costs at most $CLd|D\psi|^2$, also outside $Q_s$.

Apply the last inequality in \eqref{Ht-bounds} to $\eta^2(\varphi-c)$, which has zero trace. On $Q_r$ its gradient is $D\varphi$ and $D\psi=0$. On $(Q_s\setminus Q_r)\cap\Omega$ use the first inequality in \eqref{Ht-bounds}. In addition,
\[
 \norm{D\psi}_2^2\leq2\Lambda+\frac{C}{(s-r)^2}H_R.
\]
Combining these estimates with \eqref{normalized-minimality} gives
\begin{align*}
 a\int_{Q_r\cap\Omega}|D\varphi|^2\dd
 \leq{}& C\int_{(Q_s\setminus Q_r)\cap\Omega}|D\varphi|^2\dd\\
 &+C\bigl((s-r)^{-2}+b+\Lambda\bigr)H_R
       +\frac{C}{(s-r)^2}H_R^2.
\end{align*}
By \eqref{d-estimate}, $H_R\leq C\Lambda R^2$. Adding a suitable multiple of $\int_{Q_r\cap\Omega}|D\varphi|^2\dd$ to both sides and dividing produces a factor strictly less than one multiplying the integral over $Q_s\cap\Omega$. This is Widman's hole filling trick~\cite{Widman71}, as used by Giusti~\cite[proof of Theorem~6.5]{Giusti}. Giusti's iteration lemma~\cite[Lemma~6.1, p.~191]{Giusti} then gives, after decreasing $R_0$ if necessary,
\begin{equation}\label{rayleigh-caccioppoli}
 \int_{Q_{R/2}\cap\Omega}|D\varphi|^2\dd\leq\frac C{R^2}H_R
 \qquad(0<R\leq R_0).
\end{equation}
Applying the Sobolev--Poincar\'e inequality on $Q_R$ in the interior and on $Q_{2R}$ at the boundary, we obtain the reverse H\"older inequality
\[
 \fint_{Q_{R/2}}|D\widetilde\varphi|^2\dd
 \leq C\left(\fint_{Q_{2R}}|D\widetilde\varphi|^{q_0}\dd\right)^{2/q_0}
\]
for any fixed $\max\{1,2n/(n+2)\}<q_0<2$. The inequality is trivial if $Q_{R/2}$ misses $\Omega$. Gehring's lemma in the dilated-cube form of Giusti~\cite[Theorem~6.6 and Corollary~6.1]{Giusti}, followed by a finite covering at a scale comparable to $R_0$, proves~\eqref{rayleigh-higher-bound}.
\end{proof}

Let us comment on the use of trace-preserving operators in this argument. On an interior annulus $U=B_s\setminus\overline B_r$, consider the map $v$ obtained by cutting $\varphi$ off to a constant on the inner sphere. The operator $\widetilde E_U$ of Gmeineder and the second author~\cite[Lemma~4.1]{GK24} preserves the two traces, fixes affine maps and satisfies $\|D\widetilde E_U v\|_{\mathrm L^2(U)}\leq C\|Dv\|_{\mathrm L^2(U)}$. It is a modification of the operator of Fonseca and Mal\'y~\cite{FM05} for higher order Sobolev spaces, extended in~\cite[Section~4]{GK24} to $p=1$ and to maps of bounded variation. Carozza, the second author and Passarelli di Napoli~\cite[Proposition~1.1 and Lemma~2.1]{CKPdN21} select inner and outer spheres so as to improve the integrability of the gradient of the map joining the two traces. In problems with $(p,q)$-growth this allows one, for suitable $p<q$, to estimate the $q$-energy of the joining map in terms of the $p$-energy controlled by coercivity.

For the present quotient one must also estimate the shifted integrand at the original gradient $Du(x)$ and account for the normalization. Even under natural quadratic growth the direct upper bound for $H_t(x,Z)$ contains the term $Ct^{-2}(1+|Du|^2)$. The trace estimates alone give no control of this term as $t\downarrow0$. Proposition~\ref{rayleigh-infinite-limit} shows that the Rayleigh values themselves can tend to infinity. For bounded $Du$ we return to this issue in Section~\ref{sec:q-rayleigh}.

\begin{remark}[The multiplier and the amplitude derivative]\label{multiplier}
By varying $\varphi_t$ along $(\varphi_t+s\eta)/\|\varphi_t+s\eta\|_2$, $\eta\in\mathrm W^{1,2}_0$, we find
\[
 \int_\Omega t^{-1}\bigl(\F'(Du+tD\varphi_t)-\F'(Du)\bigr):D\eta\dd
 =\kappa_t\int_\Omega\varphi_t\cdot\eta\dd,
\]
where the Lagrange multiplier is
$\kappa_t=\int_\Omega t^{-1}(\F'(Du+tD\varphi_t)-\F'(Du)):D\varphi_t\dd$.
At every differentiability point of $\lambda_u$, each normalized minimizer at amplitude $t$ has the same multiplier, given by
\[
 \kappa_t=2\lambda_u(t)+t\lambda'_u(t).
\]
Indeed, $s\mapsto\cJ_{u,s}(\varphi_t)$ bounds $\lambda_u(s)$ from above and agrees with it at $s=t$. Their derivatives therefore agree there. Differentiating the integral is justified by \eqref{Ht-bounds}. The formula holds for almost every $t>0$ by local Lipschitz continuity. For a quadratic shifted integrand the Rayleigh value is independent of amplitude, so $\kappa_t=2\lambda_u(t)$ for every $t$.
\end{remark}

\subsection{The zero-amplitude limit}
Define
\[
 \cJ_{u,0}(\varphi)=\frac12\int_\Omega\F''(Du)[D\varphi,D\varphi]\dd,
 \qquad\lambda_u(0)=\min_{\mathcal S}\cJ_{u,0}.
\]
Applying \eqref{GI} to $t\varphi$ and letting $t\downarrow0$ gives $\cJ_{u,0}(\varphi)\geq a\|D\varphi\|_2^2-b\|\varphi\|_2^2$. Consequently $\cJ_{u,0}+b\|\cdot\|_2^2$ is a continuous nonnegative quadratic form on $\mathrm W^{1,2}_0$, hence convex and weakly lower semicontinuous. Compactness into $\mathrm L^2$ gives attainment. For later use put
\[
 B_u(v,w)=\tfrac12\int_\Omega\F''(Du)[Dv,Dw]\dd,\qquad
 (v,w)_2=\int_\Omega v\cdot w\dd .
\]
An eigenfunction of $B_u$ with eigenvalue $\nu$ is a nonzero $e\in\mathrm W^{1,2}_0$ satisfying $B_u(e,w)=\nu(e,w)_2$ for all $w\in\mathrm W^{1,2}_0$. Thus $\lambda_u(0)$ is the first eigenvalue of \emph{half} the second variation.

We shall prove $\Gamma$-convergence in the strong $\mathrm L^2$ topology. This means that for every $t_j\downarrow0$ the lower limit of the energies along any sequence converging to $v$ in $\mathrm L^2$ is at least the limiting energy at $v$, and that equality holds with a limit along some such sequence, called a \emph{recovery sequence}. Equicoercivity means that at each fixed level the union of the sublevel sets is relatively compact in $\mathrm L^2$.

\begin{theorem}\label{gamma}
Restrict $\cJ_{u,t}$ to $\mathcal S$ and extend this restriction by $+\infty$ elsewhere in $\mathrm L^2(\Omega,\R^N)$, also for $t=0$. The resulting functionals are equicoercive and $\Gamma(\mathrm L^2)$-converge as $t\downarrow0$ to the one at $t=0$. Consequently
\begin{equation}\label{rayleigh-limit}
 \lambda_u(t)\longrightarrow\lambda_u(0).
\end{equation}
If $t_j\downarrow0$, $\varphi_j\in\mathcal S$ and $\cJ_{u,t_j}(\varphi_j)-\lambda_u(t_j)\to0$, a subsequence converges strongly in $\mathrm W^{1,2}$ to a normalized first eigenfunction of $B_u$.
\end{theorem}
\begin{proof}
Equicoercivity follows from~\eqref{GI}. Suppose $t_j\downarrow0$, $\varphi_j\in\mathcal S$, $\varphi_j\to\varphi$ in $\mathrm L^2$, and the energies are bounded above. Then $\varphi_j\rightharpoonup\varphi$ in $\mathrm W^{1,2}_0$ and $\varphi\in\mathcal S$. Put $w_j=\varphi_j-\varphi$. As the gradients $Dw_j$ may concentrate, we keep their nonlinear energy and expand only in the fixed direction $\varphi$. For the original, unconstrained functionals we claim that
\begin{equation}\label{splitting}
 \cJ_{u,t_j}(\varphi_j)=\cJ_{u,t_j}(w_j)+\cJ_{u,0}(\varphi)+o(1).
\end{equation}
Indeed, $\cJ_{u,t_j}(\varphi_j)-\cJ_{u,t_j}(w_j)$ equals
\[
 \int_\Omega\int_0^1\int_0^1
 \F''\bigl(Du+\tau t_j(Dw_j+\theta D\varphi)\bigr)
 [Dw_j+\theta D\varphi,D\varphi]\,\mathrm d\tau\,\mathrm d\theta\dd.
\]
Since $t_jDw_j\to0$ in $\mathrm{L}^2$, the coefficient applied to the fixed field $D\varphi$ converges strongly in $\mathrm{L}^2$ to $\F''(Du)D\varphi$, by boundedness of $\F''$ and convergence in measure. The term paired with $Dw_j$ tends to zero, and the other term tends to $\cJ_{u,0}(\varphi)$. This proves \eqref{splitting}.

The G\aa rding inequality bounds $\cJ_{u,t_j}(w_j)$ from below by
$a\norm{Dw_j}_2^2-b\norm{w_j}_2^2$. This proves the liminf inequality, including the stronger defect bound
\[
 \liminf_j\cJ_{u,t_j}(\varphi_j)
 \geq\cJ_{u,0}(\varphi)+a\liminf_j\norm{D\varphi_j-D\varphi}_2^2.
\]
Conversely each fixed $\varphi\in\mathcal S$ is its own recovery sequence by~\eqref{taylor} and dominated convergence. Testing with a minimizer at zero gives $\limsup_{t\downarrow0}\lambda_u(t)\le\lambda_u(0)$. For a sequence as in the statement, extract a subsequence by compactness. The splitting~\eqref{splitting} and \eqref{GI} now give $\cJ_{u,0}(\varphi)=\lambda_u(0)$ and $\|Dw_j\|_2\to0$, as required.
\end{proof}

\begin{proposition}[A stress bound at the reference gradient]\label{rayleigh-shifted}
Suppose that $\F$ is strongly quasiconvex, satisfies \eqref{natural-two-growth}, and that \eqref{GI} holds at $u\in\mathrm W^{1,2}(\Omega,\R^N)$. Define
\begin{equation}\label{rayleigh-shifted-slope}
 H_u=\mathop{\mathrm{ess\,sup}}_{x\in\Omega}\ 
 \sup_{Z\ne0}\frac{|\F'(Du(x)+Z)-\F'(Du(x))|}{|Z|}.
\end{equation}
If $H_u<\infty$, the conclusions of Proposition~\ref{rayleigh-existence} and Theorem~\ref{gamma} hold with $H_u$ in place of $L$, as does Theorem~\ref{rayleigh-higher} under exterior density. Together with Proposition~\ref{rayleigh-natural-fixed} this proves Theorem~\ref{intro-thm-rayleigh}. The condition $H_u<\infty$ holds whenever $Du$ is essentially bounded, by Lemma~\ref{bounded-base-estimates}.
\end{proposition}
\begin{proof}
Write $H_t(x,Z)=t^{-2}\F_{Du(x)}(tZ)$. Integrating the stress bound gives $|H_t(x,Z)|\leq H_u|Z|^2/2$ and $|D_ZH_t(x,Z)|\leq H_u|Z|$. Letting $Z$ tend to zero in the stress-increment bound gives $|\F''(Du)|\leq H_u$ almost everywhere. These are precisely the upper bounds used for the estimates in Proposition~\ref{rayleigh-existence} and Theorem~\ref{rayleigh-higher}. In particular the normalization of a local competitor in \eqref{normalized-minimality} costs at most the same quantity with $H_u$ replacing $L$.

We justify the splitting at zero amplitude since it involves Hessians away from $Du$ in the proof of Theorem~\ref{gamma}. Suppose $t_j\downarrow0$, $\varphi_j\rightharpoonup\varphi$ in $\mathrm W^{1,2}_0$, and put $w_j=\varphi_j-\varphi$. For $s\in(0,1)$ set $Y_j=Dw_j+sD\varphi$. On $\Omega\times(0,1)$ define
\[
 R_j=D_ZH_{t_j}(x,Y_j)-\F''(Du)Y_j .
\]
Then $|R_j|\leq2H_u|Y_j|$ and $\|Y_j\|_2$ is bounded. Since $t_jY_j\to0$ in measure, differentiability of $\F'$ at $Du(x)$ gives $|R_j|/|Y_j|\to0$ in measure, with the ratio set to zero when $Y_j=0$. Indeed, every subsequence admits a further subsequence on which $t_jY_j\to0$ almost everywhere. Boundedness of $Y_j$ in $\mathrm L^2$ now gives $R_j\to0$ in measure and hence $R_j\rightharpoonup0$ in $\mathrm L^2$. Integrating $D_ZH_{t_j}(x,Y_j):D\varphi$ in $x,s$ proves \eqref{splitting}, since $Dw_j\rightharpoonup0$. The G\aa rding inequality gives the defect bound of Theorem~\ref{gamma}, and the quadratic bound for $H_t$ gives recovery on each fixed map by dominated convergence.
\end{proof}

The next example shows how an unbounded reference gradient can affect the limit. It concerns a general reference map, which is not assumed to be an extremal.

\begin{proposition}[An infinite zero-amplitude limit]\label{rayleigh-infinite-limit}
Let $Q=(0,1)^n$, $n\ge2$ and $N\ge1$. There exist a smooth uniformly convex integrand $\F\colon\M\to\R$ of natural quadratic growth and a map $u\in\mathrm W^{1,2}(Q,\R^N)$ satisfying~\eqref{GI} with $a=1$, $b=0$, for which
\[
 \int_Q\F''(Du)[D\varphi,D\varphi]\dd=+\infty
 \quad(0\ne\varphi\in\mathrm W^{1,2}_0(Q,\R^N)),\qquad
 \lim_{t\downarrow0}\lambda_u(t)=+\infty .
\]
\end{proposition}
\begin{proof}
List the open subintervals of $(0,1)$ with rational endpoints as $I_k$, $k\geq1$, repeating each infinitely often. Inductively choose disjoint compact nowhere dense sets $E_k\subset I_k$ with $0<|E_k|\leq2^{-k}/k^2$. At each step the complement of the finitely many earlier sets contains an open subinterval of $I_k$, in which one may place a rescaled positive-measure Cantor set. Put
\[
 w(s)=\sum_{k\geq1}|E_k|^{-1}\mathbf1_{E_k}(s),\qquad
 u(x)=e_1\int_0^{x_1}\sum_{k\geq1} k\mathbf1_{E_k}(s)\,\mathrm ds .
\]
Here $\mathbf1_E$ denotes the indicator of $E$. The integral of $w$ over each open subinterval is infinite, whereas $u\in\mathrm W^{1,2}(Q,\R^N)$ since $\sum k^2|E_k|<\infty$. On $S_k=E_k\times Q'$, $Q'=(0,1)^{n-1}$, we have $Du=P_k:=k e_1\otimes e_1$ almost everywhere.

Choose $0\leq\rho\in\mathrm C_c^\infty((-1,1))$ with $\rho(0)=1$. Set $\varepsilon_k=2^{-k-2}|E_k|$ and define $h(0)=h'(0)=0$ and
\[
 h''(s)=\sum_{k\geq1}|E_k|^{-1}\rho\bigl((s-k)/\varepsilon_k\bigr).
\]
The sum is locally finite and $\int_\R h''<\infty$, so $h$ is smooth, convex and globally Lipschitz. The integrand
\[
 \F(X)=|X|^2+\sum_{\alpha=1}^N\bigl[h(X_{11}+X_{\alpha2})+h(X_{11}-X_{\alpha2})\bigr]
\]
has natural quadratic growth. Convexity of $\F-|\cdot|^2$ gives~\eqref{GI} pointwise. Since $\tfrac12\F''(P_k)[Z,Z]\ge |E_k|^{-1}|Ze_2|^2$, finiteness of the second variation implies $\int_Q w(x_1)|\partial_2\varphi|^2\dd<\infty$. Using the zero boundary values on the faces $x_2=0,1$ and Poincar\'e's inequality along the second coordinate gives
\[
 \int_0^1 w(s)\|\varphi(s,\cdot)\|_{\mathrm L^2(Q')}^2\,\mathrm ds<\infty .
\]
But $s\mapsto\varphi(s,\cdot)$ has a continuous $\mathrm L^2(Q')$-valued representative since its weak derivative is square integrable. If its norm were positive at a single point it would be bounded below by a positive constant on an interval, contradicting the choice of $w$. Thus $\varphi=0$.

Finally suppose that $\lambda_u(t_j)$ stays bounded along $t_j\downarrow0$. The G\aa rding inequality bounds the gradients of normalized minimizers, so a subsequence converges weakly in $\mathrm W^{1,2}_0$ and strongly in $\mathrm L^2$ to some $\varphi\in\mathcal S$. On each $S_k$, the convex densities $H_{j,k}(Z)=t_j^{-2}\F_{P_k}(t_jZ)$ and their derivatives converge locally uniformly to $Q_k(Z)=\tfrac12\F''(P_k)[Z,Z]$ and $Q_k'(Z)$, respectively. Test the tangent inequality for $H_{j,k}$ at any bounded measurable field $Y$ on $S_k$. Weak convergence gives
\[
 \liminf_j\int_{S_k}H_{j,k}(D\varphi_{t_j})\dd
 \geq \int_{S_k}\bigl[Q_k(Y)+Q_k'(Y):(D\varphi-Y)\bigr]\dd.
\]
Taking $Y=D\varphi\,\mathbf1_{\{|D\varphi|\leq m\}}$ and sending $m\to\infty$ gives the lower bound $\int_{S_k}Q_k(D\varphi)\dd$. Nonnegativity of the shifted integrands permits summation over arbitrarily many sets $S_k$. The resulting sum is infinite for every normalized $\varphi$, by the preceding Poincar\'e argument. This contradicts boundedness of the Rayleigh values.
\end{proof}

\begin{remark}[Dependence of the higher integrability constants]\label{rayleigh-nonuniform-p}
The quadratic growth and G\aa rding constants alone do not control the ratio in \eqref{rayleigh-higher-bound}. This can already be seen for scalar maps on $Q=(0,1)^2$. Choose a smooth convex $h\colon\R\to\R$ with bounded derivative, $h''(0)=0$ and $h''(j)=2j^4$ for integers $j\geq4$. For example, take nonnegative smooth bumps of these heights, centred at $j$, with disjoint supports and summable integrals, and integrate twice. Set $\F(X)=|X|^2+h(X_1)$. Fix $\delta=1/j$ and let $u_j(x)=\int_0^{x_1}j\mathbf1_{(\delta,1-\delta)}(s)\,\mathrm ds$. Each $u_j$ is Lipschitz, and the same integrand gives the G\aa rding inequality at all $u_j$ with $a=1$, $b=0$.

The second variation divided by two is
\[
 Q_j(\varphi)=\int_Q\bigl((1+j^4\mathbf1_{(\delta,1-\delta)}(x_1))
 |\partial_1\varphi|^2+|\partial_2\varphi|^2\bigr)\dd .
\]
Test with $\sin(\pi x_2)$ times the piecewise linear function of $x_1$ equal to one on $[\delta,1-\delta]$ and zero at the endpoints $0,1$. Its $\mathrm L^2$ norm is bounded below. Every normalized minimizer $\varphi_j$ of $Q_j$ therefore has energy at most $C/\delta$, whence
\[
 \|D\varphi_j\|_2\leq C\delta^{-1/2},\qquad
 \|\partial_1\varphi_j\|_{\mathrm L^2((\delta,1-\delta)\times(0,1))}
       \leq C\delta^{3/2}.
\]
 The zero trace on $x_1=0,1$ and the one-dimensional Poincar\'e inequality bound the squared $\mathrm L^2$ norm on the two end strips by $C\delta^2 Q_j(\varphi_j)\leq C\delta$. Some interior slice therefore has $\mathrm L^2(0,1)$ norm bounded below independently of $j$. The second gradient estimate bounds the $\mathrm L^2(0,1)$ oscillation between any two interior slices, including the endpoints, by $C\delta^{3/2}$. In particular $\|\varphi_j(\delta,\cdot)\|_2\geq c>0$ for large $j$. Integrating from $x_1=0$ and using H\"older's inequality gives, for every $p>2$,
\[
 c\leq \delta^{1-1/p}\|\partial_1\varphi_j\|_{\mathrm L^p((0,\delta)\times(0,1))},
 \qquad \frac{\|D\varphi_j\|_p}{\|D\varphi_j\|_2}
 \geq c'\delta^{1/p-1/2}\longrightarrow\infty .
\]
For each fixed $j$, Proposition~\ref{rayleigh-shifted} gives strong $\mathrm W^{1,2}$ convergence along a subsequence of positive-amplitude minimizers to a normalized minimizer of $Q_j$. A common estimate with some $p>2$ and $K<\infty$ would pass to these limits by weak $\mathrm L^p$ compactness, contradicting the display. This example keeps the integrand fixed while the reference gradient bound grows.

Even a common bound for the reference gradients does not give constants depending only on the quadratic growth and G\aa rding constants if the integrand varies. In the same example replace $j\mathbf1_{(\delta,1-\delta)}$ by $\mathbf1_{(\delta,1-\delta)}$ and $h$ by $h_j$ with $h_j(0)=h'_j(0)=0$ and $h_j''$ a nonnegative smooth bump of height $2j^4$ centred at $1$ with support of width at most $j^{-4}$. The $h_j'$ are uniformly bounded, all the quadratic growth and G\aa rding bounds are common, and the second variations are the identical forms $Q_j$ above.
\end{remark}

\begin{corollary}[A rate for the spectral limit]\label{spectral-rate}
Assume \eqref{H1}, \eqref{H2}, \eqref{GI} and exterior density. If $|\F''(X)-\F''(Y)|\leq H|X-Y|^\gamma$ for some $0<\gamma\leq1$, then, with $p>2$ as in Theorem~\ref{rayleigh-higher},
\[
 |\lambda_u(t)-\lambda_u(0)|\leq Ct^\eta,
 \qquad 0<t\leq1,\qquad\eta=\min\{\gamma,p-2\}.
\]
The constant depends on the data of Theorem~\ref{rayleigh-higher} and on $H,\gamma$.
\end{corollary}
\begin{proof}
Taylor's formula and boundedness of the Hessian imply
\[
 \left|t^{-2}\F_A(tZ)-\tfrac12\F''(A)[Z,Z]\right|
 \leq C\min\{t^\gamma|Z|^{2+\gamma},|Z|^2\}
 \leq Ct^\eta|Z|^{2+\eta}.
\]
Theorem~\ref{rayleigh-higher} bounds this error uniformly on the normalized minimizers. By Theorem~\ref{gamma}, at least one minimizer of the limiting functional is also a weak $\mathrm{W}^{1,p}$ limit of these minimizers and inherits their bound. Comparing with that limiting minimizer gives the upper estimate. Using $\cJ_{u,0}(\varphi_t)\geq\lambda_u(0)$ gives the lower estimate.
\end{proof}

\begin{corollary}[Local sufficiency]\label{local-sufficiency}
Under the hypotheses of Proposition~\ref{rayleigh-shifted} with $H_u<\infty$, if $u$ is an extremal of $\cE_f$ and $\lambda_u(0)>0$, then for every $0<c<\lambda_u(0)$ there is $\varepsilon>0$ such that
\[
 \cE_f(u+\psi)-\cE_f(u)\geq \max\left\{c\norm\psi_2^2,\frac{ac}{b+c}\|D\psi\|_2^2\right\}
 \qquad(\psi\in\mathrm W^{1,2}_0,\ \|\psi\|_2<\varepsilon).
\]
\end{corollary}
\begin{proof}
For $\psi\ne0$, put $t=\norm\psi_2$ and $\varphi=\psi/t$ in \eqref{energy-remainder}, and use \eqref{rayleigh-limit}. This gives $I_u(\psi)\ge c\|\psi\|_2^2$ for small $t$. By~\eqref{GI}, $a\|D\psi\|_2^2\le I_u(\psi)+b\|\psi\|_2^2\le(1+b/c)I_u(\psi)$.
\end{proof}
\begin{remark}
We have taken $c<\lambda_u(0)$ since convergence of the Rayleigh values alone does not justify the endpoint. If $\F$ is strongly quasiconvex and $\mathrm C^2$, $u\in\mathrm C^1(\overline\Omega)$ is an extremal and $\lambda_u(0)>0$, the same local conclusion holds without growth assumptions for comparisons with a prescribed bound on $\norm{D\psi}_\infty$. Indeed apply Theorem~\ref{extqc} on a ball containing both gradients, then Theorem~\ref{garding} and Corollary~\ref{local-sufficiency} to the modified integrand.

\phantomsection\label{rayleigh-gap-equivalence}We return to the hypotheses of Proposition~\ref{rayleigh-shifted} with $H_u<\infty$, and suppose that $u$ is a weak extremal. Then $u$ is the unique global minimizer and $\lambda_u(0)>0$ if and only if, for some $\kappa>0$,
\[
 \cE_f(u+\psi)-\cE_f(u)\ge\kappa\|D\psi\|_2^2
 \qquad(\psi\in\mathrm W^{1,2}_0).
\]
Indeed, uniqueness and attainment give $\lambda_u(t)>0$ for every $t>0$. For large $t$, the comparison with $\F_0$ in the proof of Proposition~\ref{rayleigh-natural-fixed} gives
\[
 \lambda_u(t)\ge\ell\|D\varphi_t\|_2^2-C_u(t^{-2}+t^{-1}\|D\varphi_t\|_2).
\]
Consequently $\liminf_{t\to\infty}\lambda_u(t)\ge\ell\mu_1$ by~\eqref{rayleigh-H1}. Since $\lambda_u(0)>0$, continuity now gives $c=\inf_{t>0}\lambda_u(t)>0$. The preceding proof applies at every amplitude. Conversely, the displayed energy gap implies uniqueness and $\lambda_u(t)\ge\kappa\mu_1$ for every $t>0$. Let $t\downarrow0$ to conclude.
\end{remark}

\subsection{Rayleigh values under \texorpdfstring{$(2,q)$}{(2,q)}-growth}\label{sec:q-rayleigh}
Throughout this subsection we replace \eqref{H1}--\eqref{H3} by \eqref{q-hyp}. In particular $2<q<\min\{3,2n/(n-1)\}$. By \emph{$(2,q)$-growth} we understand $\mathrm L^2$-mean coercivity together with an absolute growth bound of order $q$. Thus for $g\in\mathrm W^{1,q}_{\loc}(\R^n,\R^N)$ we require
\[
 \int_\Omega \F(Dv)\dd\ge c\|Dv\|_2^2-C_g
 \quad(v\in\mathrm W^{1,q}_g),\qquad
 |\F(Z)|\le L(1+|Z|^q)\quad(Z\in\M),
\]
where $c>0$ and $\mathrm W^{1,q}_g=g|_\Omega+\mathrm W^{1,q}_0(\Omega,\R^N)$. This allows a much wider class of integrands than the frequently imposed pointwise bounds
\[
 C^{-1}(|Z|^2-1)\le\F(Z)\le C(1+|Z|^q).
\]
Indeed, under the absolute growth bound, Chen and the second author~\cite{CK17} characterize mean coercivity by quasiconvexity of $\F-\ell|\cdot|^2$ at \emph{one} matrix for some $\ell>0$. See also Gmeineder and the second author~\cite[Proposition~6.1]{GK24}. To freeze $Du$ at different points in Theorem~\ref{q-garding} we require this condition at \emph{every} matrix with the same $\ell$. Even with this requirement the same authors~\cite[Example~6.3]{GK24} give smooth integrands on $\R^{n\times n}$ satisfying~\eqref{q-hyp} for which
\[
 \liminf_{|Z|\to\infty}\frac{\F(Z)}{|Z|^q}<0.
\]

Theorem~\ref{q-garding} provides the lower bound. For the upper estimates there is a difficulty even when $Du$ is bounded. Indeed the stress estimate in Theorem~\ref{intro-thm-rayleigh} already implies quadratic growth by integration from any one admissible base matrix. In its absence we shall correct the $\mathrm L^2$ norm by adding a smooth map. The same idea of separating off a smooth part of the variation will allow us to identify the limit.

We distinguish two choices of the variation space $V$.
\begin{itemize}
\item For possibly signed integrands take $V=\mathrm W^{1,q}_0(\Omega,\R^N)$.
\item If $\F$ is bounded below and \eqref{H2} holds for all $\mathrm W^{1,2}_0$ test maps on cubes, we may also take $V=\mathrm W^{1,2}_0(\Omega,\R^N)$. We call the latter testing condition strong $\mathrm W^{1,2}$-quasiconvexity. The integral may take the value $+\infty$.
\end{itemize}
At positive amplitudes write
\[
 \lambda_{u,V}(t)=\inf_{\varphi\in\mathcal S\cap V}\cJ_{u,t}(\varphi).
\]
We do not identify the two infima a priori. The limiting quadratic problem always uses the entire sphere $\mathcal S$ in $\mathrm W^{1,2}_0$.

\begin{theorem}\label{q-rayleigh}
Assume~\eqref{q-hyp}, let $u\in\mathrm W^{1,2}(\Omega,\R^N)$ have bounded gradient and suppose~\eqref{q-GI} holds on $V$, as is the case when $u\in\mathrm C^1(\overline\Omega,\R^N)$. Then $\lambda_{u,V}$ is finite and locally Lipschitz on $(0,\infty)$. For $V=\mathrm W^{1,2}_0$ the infimum is attained at every positive amplitude. For either choice of $V$ the restrictions of $\cJ_{u,t}$ to $\mathcal S\cap V$, extended by $+\infty$ elsewhere, have the same $\Gamma(\mathrm L^2)$-limit as in Theorem~\ref{gamma}. In particular
\[
 \lim_{t\downarrow0}\lambda_{u,V}(t)=\lambda_u(0).
\]
If $t_j\downarrow0$ and $\cJ_{u,t_j}(\varphi_j)\le\lambda_{u,V}(t_j)+o(1)$ with $\varphi_j\in\mathcal S\cap V$, a subsequence converges strongly in $\mathrm W^{1,2}$ to a normalized first eigenfunction of $B_u$. If $u$ is a weak extremal and $\lambda_u(0)>0$, the conclusion of Corollary~\ref{local-sufficiency} holds for variations in $V$.
\end{theorem}
\begin{proof}
Testing with a fixed normalized smooth compactly supported map and using~\eqref{q-GI} shows that the Rayleigh values are bounded for $0<t\le T$, for each $T<\infty$. This gives a common $\mathrm W^{1,2}$ bound for all normalized competitors with energy at most one above the infimum. If $V=\mathrm W^{1,2}_0$, add a constant to $\F$ to make it nonnegative. It is $\mathrm W^{1,2}$-quasiconvex and $q<2n/(n-1)$, so Schmidt's lower semicontinuity theorem~\cite[Theorem~4.4]{Schmidt08} applies (see also the second author~\cite{Kri15}). Apply this result to $u+t\varphi_j$ along a minimizing sequence at fixed $t$. The linear term in $I_u$ is weakly continuous, and compactness in $\mathrm L^2$ preserves the constraint.

For local Lipschitz continuity consider $t^2\lambda_{u,V}(t)$, the infimum of $I_u(v)$ over $v\in V$ with $\|v\|_2=t$. On a compact subinterval of $(0,\infty)$ the maps with $I_u(v)$ at most one above this infimum form a relatively compact set in $\mathrm L^2$ bounded away from zero. By density and a finite covering, for each such $v$ we can choose $\eta$ from a fixed finite set of smooth compactly supported maps with $(v,\eta)_2\ge c>0$. The equation
\[
 2d(v,\eta)_2+d^2\|\eta\|_2^2=s^2-t^2
\]
then has a root with $|d|\le C|s-t|$ whenever $|s-t|$ is sufficiently small, uniformly in $v$. Thus $\|v+d\eta\|_2=s$ and, by~\eqref{q-stress},
\[
 |I_u(v+d\eta)-I_u(v)|\le C|d|(1+\|Dv\|_2^{q-1}),
\]
since $q-1\le2$. In particular the perturbed energy is finite. Taking infima and interchanging $s,t$ proves the assertion. If a minimizer belongs to $\mathrm W^{1,q}_0$, the multiplier calculation of Remark~\ref{multiplier} holds on this test space by~\eqref{q-stress}.

Testing~\eqref{q-GI} first with $t\eta$, $\eta\in\mathrm C^\infty_c$, letting $t\downarrow0$ and using density gives the quadratic G\aa rding inequality for $B_u$ on $\mathrm W^{1,2}_0$. Here $\F''(Du)$ is bounded since $Du$ is bounded. Let $t_j\downarrow0$, $\varphi_j\in V$, $\varphi_j\rightharpoonup\varphi$ in $\mathrm W^{1,2}_0$ and $\cJ_{u,t_j}(\varphi_j)<\infty$. For each fixed $\eta\in\mathrm C^\infty_c(\Omega,\R^N)$ we have
\begin{equation}\label{q-split}
 \cJ_{u,t_j}(\varphi_j)-\cJ_{u,t_j}(\varphi_j-\eta)
 \longrightarrow 2B_u(\varphi,\eta)-B_u(\eta,\eta).
\end{equation}
Indeed, for $Y_j=D\varphi_j-(1-s)D\eta$, $0<s<1$, the stress error
\[
 \frac{\F'(Du+t_jY_j)-\F'(Du)}{t_j}-\F''(Du)Y_j
\]
tends to zero in measure on $\Omega\times(0,1)$ by uniform continuity of $\F''$ on bounded sets and boundedness of $Y_j$ in $\mathrm L^2$. Its norm is at most $C(|Y_j|+t_j^{q-2}|Y_j|^{q-1})$. The integral of the first term over any measurable set $E$ is at most $C|E|^{1/2}$ and the second term tends to zero in $\mathrm L^1$. Thus the error tends to zero in $\mathrm L^1$, which suffices for pairing with $D\eta$. Integration in $s$ proves \eqref{q-split}.

Apply~\eqref{q-GI} to $t_j(\varphi_j-\eta)$ and use~\eqref{q-split}. As $\|D(\varphi_j-\eta)\|_2^2=\|D(\varphi_j-\varphi)\|_2^2+\|D(\varphi-\eta)\|_2^2+o(1)$ and $\varphi_j\to\varphi$ in $\mathrm L^2$, letting $\eta\to\varphi$ in $\mathrm W^{1,2}_0$ gives
\begin{equation}\label{q-defect}
 \liminf_j\cJ_{u,t_j}(\varphi_j)
 \ge \cJ_{u,0}(\varphi)+a\liminf_j\|D\varphi_j-D\varphi\|_2^2.
\end{equation}
Observe that the $\varphi_j$ need not be normalized here. Moreover, the proof applies with $u_j$ in place of $u$ on the left of~\eqref{q-defect} provided $Du_j\to Du$ in measure, $\sup_j\|Du_j\|_\infty<\infty$ and the G\aa rding constants are common. Indeed the stress error estimates are uniform and $\F''(Du_j)D\eta\to\F''(Du)D\eta$ in $\mathrm L^2$. Normalized smooth approximations of $\varphi\in\mathcal S$, followed by a diagonal choice as $t\downarrow0$, give a recovery sequence. Compactness and~\eqref{q-defect} yield convergence of minima and strong convergence along a subsequence as in Theorem~\ref{gamma}. Corollary~\ref{local-sufficiency} now applies with the same proof on $V$.
\end{proof}

\begin{remark}[Attainment and the variation space]\label{q-capacity}
For $V=\mathrm W^{1,q}_0$ the lower semicontinuous envelope in $\mathrm L^2$ of the constrained functional attains the same infimum. Indeed, the envelope at a map is the infimum of lower limits along sequences converging to it in $\mathrm L^2$, and a minimizing sequence is relatively compact in that space by~\eqref{q-GI}. For comparison, the second author~\cite{Kri15} gives an integral representation of the weak $\mathrm W^{1,2}$ relaxation of the unconstrained integral for nonnegative integrands in this exponent range.

Actual attainment in $\mathrm W^{1,q}_0$ can fail even for $q$ arbitrarily close to two. Take $\Omega=B_1(0)\setminus\{0\}\subset\R^2$, $u=0$ and
\[
 \F(X)=|X|^2+|X_{2\cdot}|^q,\qquad X\in\R^{2\times2},
\]
where $X_{2\cdot}$ is the second row. For either space the value at every $t>0$ is the first eigenvalue of the Dirichlet Laplacian on the disk. Indeed the first eigenfunction in the first component can be approximated in $\mathrm W^{1,2}$ by maps vanishing near zero. Multiply by the radial cutoff equal to zero up to $\epsilon^2$, one beyond $\epsilon$ and affine in $\log|x|$ in between, whose Dirichlet integral is $2\pi/|\log\epsilon|$. Conversely, equality in the Poincar\'e bound forces the second component to vanish and the first to be a first eigenfunction on the disk. This function is nonzero at the origin, whereas the zero extension of every $\mathrm W^{1,q}_0(\Omega)$ map vanishes there by Morrey's embedding. Thus only $\mathrm W^{1,2}_0$ gives attainment in this example.
\end{remark}

Can one estimate the rate of convergence without the higher integrability of the nonlinear minimizers used in Corollary~\ref{spectral-rate}? For this it suffices to have higher integrability for the gradients of finitely many eigenfunctions of $B_u$. We include the details since the argument also quantifies the possible concentration of the gradients of almost minimizers.

\begin{proposition}[A rate from the linear eigenfunctions]\label{q-rate}
Assume the hypotheses of Theorem~\ref{q-rayleigh}, exterior density and $\F''\in\mathrm C^{0,\gamma}_{\loc}$, $0<\gamma\le1$. For some $p>2$ and $\sigma=\min\{\gamma,p-2\}$,
\[
 |\lambda_{u,V}(t)-\lambda_u(0)|\le Ct^\sigma,\qquad 0<t\le1.
\]
Moreover, if $\epsilon\ge0$, $\varphi\in\mathcal S\cap V$ and $\cJ_{u,t}(\varphi)\le\lambda_{u,V}(t)+\epsilon$, then for $R\ge1$ and $0<t\le1$,
\begin{equation}\label{q-tail}
 \int_{\{|D\varphi|>R\}} |D\varphi|^2\dd
 \le C\bigl(R^{2-p}+t^\sigma+\epsilon\bigr).
\end{equation}
\end{proposition}
\begin{proof}
Put $\lambda_0=\lambda_u(0)$. The form $B_u+(b+1)(\cdot,\cdot)_2$ is coercive. Its solution operator, taking $f\in\mathrm L^2$ to the weak solution with right-hand side $(f,\cdot)_2$, is compact, self-adjoint and positive on $\mathrm L^2$ by compact embedding and symmetry. The spectral theorem thus gives an orthonormal basis of eigenfunctions of $B_u$ with eigenvalues tending to infinity. Denote by $P$ the orthogonal projection in $\mathrm L^2$ onto the sum of the eigenspaces up to a sufficiently large eigenvalue. For $Pw=0$ we can arrange
\[
 (2b+|\lambda_0|+1)\|w\|_2^2\le (a/4)\|Dw\|_2^2
\]
since $B_u(w,w)\le C\|Dw\|_2^2$ and the first omitted eigenvalue tends to infinity.

Each retained eigenfunction $e$, of eigenvalue $\nu$, satisfies the reverse H\"older estimate in the proof of Theorem~\ref{rayleigh-higher}. Indeed use a cutoff $\chi$ on $Q_R$ equal to one on $Q_{R/2}$ with $|D\chi|\le C/R$, and let $c$ be the $\chi^2$-weighted mean in the interior and zero at the boundary. With $z=e-c$,
\[
 B_u(\chi z,\chi z)=\nu\|\chi z\|_2^2+
 \tfrac12\int_\Omega\F''(Du)[z\otimes D\chi,z\otimes D\chi]\dd .
\]
This follows by expanding the left-hand side and testing the eigenvalue equation with $\chi^2z$. The quadratic G\aa rding inequality gives~\eqref{rayleigh-caccioppoli} for $e$ at small radii. The same Sobolev--Poincar\'e and Gehring argument yields a common $p>2$, which we may decrease to be at most three.

For $\varphi\in\mathcal S\cap V$ of finite energy put $y=P\varphi$, $w=\varphi-y$. By finite dimensionality $\|Dy\|_p\le C$. Since we may have $p<q$, subtracting $y$ from $\varphi$ need not give an admissible variation. We therefore truncate $y$. For $K\ge1$ there is a Lipschitz map $g$ vanishing on the boundary with
\begin{equation}\label{q-mode-truncation}
 \|Dg\|_\infty\le CK,\qquad \|Dg\|_p\le C,\qquad
 \|D(y-g)\|_2^2\le CK^{2-p}.
\end{equation}
Extend $y$ by zero and retain its Lebesgue values at points in $\Omega$ where $\sup_{r>0}\fint_{B_r(x)}|Dy|\dd\le K$. The omitted set has measure at most $CK^{-p}$ by the Hardy--Littlewood maximal inequality~\cite[Chapter~I]{Stein}. Telescoping the averages on dyadic balls by Poincar\'e's inequality gives $|y(x)-y_{B_r(x)}|\le CKr$ at each retained point. Comparing overlapping balls gives a $CK$-Lipschitz bound there. At twice the distance to the boundary, exterior density and Poincar\'e's inequality with a zero set of positive relative measure give $|y(x)|\le CK\dist(x,\partial\Omega)$, with the constant enlarged for large distances. Hence we can prescribe zero on the whole complement and extend componentwise with the same scalar Lipschitz bound. Indeed, for values $v$ given on a set $E$ with Lipschitz constant $L_0$, take $\inf_{z\in E}(v(z)+L_0|x-z|)$. Since $Dg=Dy$ almost everywhere on the retained set, H\"older's inequality on the omitted set gives~\eqref{q-mode-truncation}. Cutting off near the boundary and smoothing shows that $g\in\mathrm W^{1,q}_0$.

Choose $K=\delta/t$ for a fixed small $\delta>0$ and $0<t\le\delta$. Write $H_t(x,Z)=t^{-2}\F_{Du(x)}(tZ)$. When $t|G|\le1$,
\begin{equation}\label{q-mode-error}
 |(D_ZH_t(x,Y)-\F''(Du)Y):G|
 \le C(t|G|)^\gamma(|Y|^2+|G|^2).
\end{equation}
For $t|Y|\le1$ the left side is at most $Ct^\gamma|Y|^{1+\gamma}|G|$. Factor out $(t|G|)^\gamma$ and use $|Y|^{1+\gamma}|G|^{1-\gamma}\le |Y|^2+|G|^2$. For $t|Y|>1$, \eqref{q-stress} and $q\le3$ give $Ct|G||Y|^2$, which suffices since $t|G|\le1$.

Integrate \eqref{q-mode-error} along $Y=D\varphi-(1-s)Dg$, $G=Dg$, $0<s<1$. Split $Y=Dw+D(y-g)+sDg$. For the first two terms use $t\|Dg\|_\infty\le C\delta$ and \eqref{q-mode-truncation}. For the last use $\int_\Omega(t|Dg|)^\gamma|Dg|^2\dd\le t^\sigma\|Dg\|_{2+\sigma}^{2+\sigma}\le Ct^\sigma$, since $2+\sigma\le p$. We obtain
\[
 \cJ_{u,t}(\varphi)\ge \cJ_{u,t}(\varphi-g)
 +B_u(\varphi,\varphi)-B_u(\varphi-g,\varphi-g)
 -C\delta^\gamma\|Dw\|_2^2-C_\delta t^\sigma.
\]
Set $z=y-g$. By \eqref{q-GI}, the first term is at least
$(3a/4)\|Dw\|_2^2-2b\|w\|_2^2-C\|Dz\|_2^2$.
Since $B_u(y,w)=0$, the difference of the two quadratic terms is at least
$B_u(y,y)-(a/4)\|Dw\|_2^2-C\|Dz\|_2^2$.
Using $B_u(y,y)\ge\lambda_0(1-\|w\|_2^2)$ and the choice of $P$, then fixing $\delta$ small, gives
\[
 \cJ_{u,t}(\varphi)\ge\lambda_0+(a/8)\|Dw\|_2^2-C_\delta t^\sigma .
\]
For the upper bound truncate a normalized first eigenfunction $y$ in the same way. By~\eqref{q-mode-truncation} and Poincar\'e's inequality, $\|g\|_2\ge1/2$ for small $t$, and $v=g/\|g\|_2$ satisfies $\|D(v-y)\|_2\le C_\delta t^{(p-2)/2}$. The eigenvalue equation and $\|v\|_2=\|y\|_2$ give
\[
 B_u(v,v)-\lambda_0=B_u(v-y,v-y)-\lambda_0\|v-y\|_2^2
 \le C_\delta t^{p-2}.
\]
Taylor's formula gives $|\cJ_{u,t}(v)-B_u(v,v)|\le Ct^\sigma$ since $t\|Dv\|_\infty\le1$ and $\|Dv\|_p\le C$ for small $t$. Combining the two bounds gives $\|Dw\|_2^2\le C(t^\sigma+\epsilon)$ for the stated competitors. On $\{|D\varphi|>R\}$ either $|Dy|>|D\varphi|/2$ or $|Dw|\ge |D\varphi|/2$, so the bound on $\|Dy\|_p$ gives \eqref{q-tail}. For amplitudes bounded away from zero use local boundedness and \eqref{q-GI}.
\end{proof}

At $R=1/t$ the right-hand side of \eqref{q-tail} is at most $C(t^\sigma+\epsilon)$. For fixed $t>0$, however, the term $t^\sigma$ persists as $R\to\infty$. This explains the distinction between \eqref{q-tail} and the uniform higher integrability in Theorem~\ref{rayleigh-higher}.

For smooth data one can go further and prove attainment even in $\mathrm W^{1,q}_0$ at small positive amplitudes. The point here is to exclude competitors of lower energy outside the family furnished by the implicit function theorem. We allow the first eigenvalue to have arbitrary multiplicity.

\begin{proposition}[Attainment at small amplitudes]\label{q-branch}
Assume \eqref{q-hyp} and suppose $\partial\Omega$, $u$ on $\overline\Omega$ and $\F$ are smooth. For either admissible choice of $V$ above, the minimum is attained for all sufficiently small $t>0$. All normalized minimizers are uniformly bounded in $\mathrm C^{2,\alpha}(\overline\Omega)$ for any one fixed $0<\alpha<1$, after reducing the amplitude if necessary. If $E$ is the lowest eigenspace of the form $B_u$ associated with $\cJ_{u,0}$ relative to the $\mathrm L^2$ inner product, then
\begin{equation}\label{q-slope}
 \lambda_{u,V}(t)=\lambda_u(0)+
 \frac{t}{6}\min_{e\in E\cap\mathcal S}
 \int_\Omega\F'''(Du)[De,De,De]\dd+O(t^2)\qquad(t\downarrow0).
\end{equation}
\end{proposition}
\begin{proof}
Put $\lambda_0=\lambda_u(0)$. The spectral argument in Proposition~\ref{q-rate} shows that $E$ is finite dimensional and that $B_u(w,w)\ge(\lambda_0+\delta)\|w\|_2^2$ on $E^\perp$ for some $\delta>0$. Orthogonality refers to $\mathrm L^2$. The eigenfunctions are smooth by boundary regularity for the linear Dirichlet system with smooth coefficients~\cite{ADN64}. Indeed the Legendre--Hadamard bound follows by taking second variations at constant gradients in \eqref{H2} with smooth test maps. Write $P$ for the orthogonal projection onto $E$.

For each $e\in E\cap\mathcal S$ we first construct a stationary map on the part of the sphere where $Pv$ is a positive multiple of $e$. We seek a map $v$, a scalar $\lambda$ and $z\in E\cap e^\perp$ satisfying
\[
 -\diver\left(\frac{\F'(Du+tDv)-\F'(Du)}{2t}\right)
   =\lambda v+z,\qquad v|_{\partial\Omega}=0,\qquad
 \|v\|_2^2=1,\quad Pv\in\R e .
\]
By integrating the Hessian along the segment from $Du$ to $Du+tDv$ we extend the flux smoothly across $t=0$. There it is $\F''(Du)Dv/2$ and the solution in question is $(e,\lambda_0,0)$. The implicit function theorem gives a smooth family $(v_{t,e},\lambda_{t,e},z_{t,e})$ near these solutions, uniformly for $e$ on the compact unit sphere of $E$. To see this, use zero-boundary $\mathrm C^{2,\alpha}$ maps and $\mathrm C^{0,\alpha}$ right-hand sides, and express the finite-dimensional constraints in a local orthonormal basis of $E\cap e^\perp$ depending smoothly on $e$. The linearized constraints prescribe the entire $E$ component of the increment of $v$. On $E^\perp$ the form $B_u-\lambda_0(\cdot,\cdot)_2$ is coercive by the gap and the G\aa rding inequality. Lax--Milgram and the Dirichlet Schauder estimate give the bounded inverse there, and projection onto $E$ determines the increments of $\lambda,z$. Local uniqueness identifies the families on overlaps, and $Pv_{t,e}$ is a positive multiple of $e$ for small $t$.

We claim that the minimum over this family is the global minimum and that every minimizer belongs to the family. Otherwise there are $t_j\downarrow0$ and normalized competitors $\varphi_j$ outside the family with energy no greater than its minimum. That minimum tends to $\lambda_0$, so Theorem~\ref{q-rayleigh} gives strong convergence along a subsequence to an element of $E\cap\mathcal S$. Put $e_j=P\varphi_j/\|P\varphi_j\|_2$, $v_j=v_{t_j,e_j}$, $d_j=\|\varphi_j-v_j\|_2>0$ and $w_j=(\varphi_j-v_j)/d_j$. Then $d_j\to0$ and
\[
 \|Pw_j\|_2\le
 \frac{\|(1-P)\varphi_j\|_2+\|(1-P)v_j\|_2}
      {\|P\varphi_j\|_2+\|Pv_j\|_2}\longrightarrow0
\]
by subtracting squared norms. The equation for $v_j$ and $2(v_j,\varphi_j-v_j)_2=-d_j^2$ give exactly
\[
 0\ge \frac{\cJ_{u,t_j}(\varphi_j)-\cJ_{u,t_j}(v_j)}{d_j^2}
 =\cJ_{u+t_jv_j,t_jd_j}(w_j)-\lambda_{t_j,e_j}.
\]
The term involving $z_{t_j,e_j}$ vanishes by the choice of $e_j$. The bases $u+t_jv_j$ have common G\aa rding constants by Theorem~\ref{q-garding}. Thus $w_j$ is bounded in $\mathrm W^{1,2}_0$ and has, along a subsequence, a weak limit in $\mathcal S\cap E^\perp$. By \eqref{q-defect} its quadratic energy is at most $\lambda_0$, a contradiction.

Finally $v_{t,e}=e+O(t)$ in $\mathrm C^{2,\alpha}$ uniformly in $e$. By the eigenvalue equation and normalization,
\[
 B_u(v_{t,e},v_{t,e})-\lambda_0
 = B_u(v_{t,e}-e,v_{t,e}-e)-\lambda_0\|v_{t,e}-e\|_2^2=O(t^2).
\]
Taylor expansion of the shifted integrand thus gives the cubic term in~\eqref{q-slope} with a uniform $O(t^2)$ error. Taking the minimum in $e$ proves the formula. Its linear coefficient is nonpositive by the symmetry $e\mapsto-e$.
\end{proof}

\section{Quantitative uniqueness criteria}\label{sec:uniqueness}
If $Du=A$ is constant, then $\lambda_u(t)\geq\ell\mu_1$ for every $t>0$. How small must $\|Du-A\|_2$ be to ensure, say, half this lower bound? In answering this question the point is to make the comparison with $A$ only along minimizers of the Rayleigh quotient. For these we have the higher integrability of Theorem~\ref{rayleigh-higher}, uniformly in $t$.

Recall that for $A\in\M$ we put
\[
 d_A(B)=\sup_{Z\ne0}\frac{(\F_A(Z)-\F_B(Z))_+}{|Z|^2},
 \qquad B\in\M .
\]
Here $r_+=\max\{r,0\}$. Thus $d_A(B)$ is the least nonnegative constant for which $\F_B(Z)\geq\F_A(Z)-d_A(B)|Z|^2$ for all $Z$. It is finite by \eqref{bounded-base-quadratic} and lower semicontinuous in $B$ as a pointwise supremum of continuous functions.

\begin{theorem}\label{small-gradient}
Suppose that $\F$ satisfies \eqref{natural-two-growth} and \eqref{H2}. Let $u\in\mathrm W^{1,2}(\Omega,\R^N)$ satisfy \eqref{GI} with $H_u<\infty$ as in \eqref{rayleigh-shifted-slope}. Assume that \eqref{rayleigh-higher-bound} holds with $p>2$ and $K<\infty$, as it does under the exterior density condition by Proposition~\ref{rayleigh-shifted}. Put $q=p/(p-2)$ and fix $A\in\M$. If
\begin{equation}\label{smallness-explicit}
 K^2\|d_A(Du)\|_{\mathrm L^q(\Omega)}\leq\ell/2 ,
\end{equation}
then, with $\kappa=\ell\mu_1/2$, we have $\lambda_u(t)\geq\kappa$ for all $t>0$. For every $\psi\in\mathrm W^{1,2}_0(\Omega,\R^N)$,
\begin{equation}\label{positive-rayleigh}
 \int_\Omega\F_{Du}(D\psi)\dd
 \geq \max\left\{\kappa\|\psi\|_2^2,
                    \frac{a\kappa}{b+\kappa}\|D\psi\|_2^2\right\}.
\end{equation}
If $u$ is a weak extremal, it is the unique global minimizer in its Dirichlet class.
\end{theorem}
\begin{proof}
Let $\varphi_t$ attain the minimum in \eqref{intro-rayleigh}. Applying \eqref{H2} at $A$ to the zero extension of $t\varphi_t$ and using H\"older's inequality, we obtain
\[
 \lambda_u(t)\geq \ell\|D\varphi_t\|_2^2
       -\|d_A(Du)\|_q\|D\varphi_t\|_p^2
 \geq \tfrac\ell2\|D\varphi_t\|_2^2\geq\kappa .
\]
The second inequality uses \eqref{rayleigh-higher-bound}. Taking $t=\|\psi\|_2$ for $\psi\ne0$ gives the first lower bound in \eqref{positive-rayleigh}. If $J$ denotes the integral on its left, \eqref{GI} now gives $a\|D\psi\|_2^2\leq J+b\|\psi\|_2^2\leq(1+b/\kappa)J$. The uniqueness assertion follows from \eqref{energy-remainder}. Under exterior density Proposition~\ref{rayleigh-shifted} supplies the higher integrability, proving Theorem~\ref{intro-thm-uniqueness}.
\end{proof}

To express \eqref{smallness-explicit} in terms of $\|Du-A\|_2$, put $M=|A|+1$ and take $C_M,\eta_M$ as in Lemma~\ref{bounded-base-estimates}. On $\{|Du-A|\leq s\}$, $0<s\leq1$, we have $d_A(Du)\leq\eta_M(s)$. On the remaining set we use $|\F_A(Z)|\leq C_M|Z|^2$ and $|\F_{Du}(Z)|\leq (H_u/2)|Z|^2$, the latter by integrating the stress estimate. Hence by Chebyshev's inequality
\begin{equation}\label{modulus-L2}
 \|d_A(Du)\|_q\leq |\Omega|^{1/q}\eta_M(s)
               +(C_M+H_u/2)\bigl(\|Du-A\|_2/s\bigr)^{2/q}.
\end{equation}
Choose $s$ so small that $K^2|\Omega|^{1/q}\eta_M(s)\leq\ell/4$. Then
\[
 \|Du-A\|_2\leq s\left(\frac{\ell}{4(C_M+H_u/2)K^2}\right)^{q/2}
\]
suffices for \eqref{positive-rayleigh}. For fixed $p,K,\ell$ and an upper bound on $H_u$ the threshold is uniform on bounded sets of matrices $A$ provided the bounds in Lemma~\ref{bounded-base-estimates} are uniform there.

Under the original Hessian bound \eqref{H1}, one has $H_u\leq L$ and $d_A(B)\leq L$ for every $B$. Thus the second coefficient in \eqref{modulus-L2} can be taken equal to $L$. One may also replace $\eta_M(s)$ in \eqref{modulus-L2} by $\max\{\rho_A(s)/2,2Ls\}$, where $\rho_A$ is the modulus of continuity of $\F''$ on $\overline B_2(A)$. Indeed $|Z|\leq1$ is covered by \eqref{taylor}, and for $|Z|>1$ one has $|D_B\F_B(Z)|=|\F'(B+Z)-\F'(B)-\F''(B)Z|\leq2L|Z|$. Integration from $A$ to $B$ gives the asserted bound. Under \eqref{H3} one can use \eqref{base-comparison} directly to obtain $d_A(B)\leq L\omega(|B-A|)$ simultaneously for all $A,B$. In particular the condition $LK^2\|\omega(|Du-A|)\|_q\leq\ell/2$ implies the same gap.

\begin{remark}[Dependence of the threshold on the integrand]\label{uniqueness-threshold-dependence}
One cannot deduce \eqref{positive-rayleigh} from a smallness condition on $\|Du-A\|_2$ depending only on $n,N,\Omega,L,\ell,a,b$, even for $A=0$, smooth extremals and zero boundary values. To see this, work on the unit disk in $\R^2$, with $N=2$. Choose a smooth convex $h\colon\R\to\R$ with $h'=0$ on $(-\infty,1]$ and $h'=1$ on $[2,\infty)$. For $m>0$ the integrand $P(X)=|X|^2+m h(\det X)$ is strongly quasiconvex with $\ell=1$, since $h(\det X)$ is polyconvex. Take $w\in\mathrm C_c^\infty(\Omega)$ equal to $2x_1x_2$ on a disk and set $u=(\partial_2 w,\partial_1 w)$. Choose $\psi\in\mathrm C_c^\infty(\Omega,\R^2)$ equal to $(x_1,-x_2)$ near $\operatorname{supp}w$. There $\operatorname{cof}(Du):D\psi=\partial_2u_2-\partial_1u_1=0$ and $\det D\psi=-1$. Outside $\operatorname{supp}w$ one has $Du=0$ and $h'(0)=0$. Consequently
\[
 \int_\Omega P''(Du)[D\psi,D\psi]\dd
 =2\int_\Omega|D\psi|^2\dd-2m\int_\Omega h'(\det Du)\dd .
\]
The second integral on the right is positive because $Du=2I$ on the inner disk. Fix $m$ large enough to make this second variation negative. Theorem~\ref{extqc} gives a smooth strongly quasiconvex $\G$ with bounded Hessian agreeing with $P$ on a ball containing the range of $Du$ in its interior. With $f=\operatorname{div}\G'(Du)$, the map $u$ is an extremal, and Theorem~\ref{garding} gives constants $a,b$ for \eqref{GI}.

For $\epsilon>0$ let $\G_\epsilon(X)=\epsilon^2\G(X/\epsilon)$, $u_\epsilon=\epsilon u$ and $f_\epsilon=\epsilon f$. The Hessian bound and strong quasiconvexity constant are unchanged. Applying \eqref{GI} for $\G,u$ to the variation $\varphi/\epsilon$ gives the same $a,b$ for $\G_\epsilon,u_\epsilon$. The maps $u_\epsilon$ solve their Euler--Lagrange equations, and $\|Du_\epsilon\|_2+\|f_\epsilon\|_2\to0$. Their second variation in the fixed direction $\psi$ remains negative, so none of them minimizes its energy. What is lost in the rescaling is the common modulus of continuity of the Hessians near zero.
\end{remark}

For a minimizer we can replace the smallness condition on $Du-A$ by one on the data. In fact, for the estimate we need only compare $u$ with a single extension of its boundary values.

\begin{lemma}[Energy estimate]\label{energy-bound}
Assume \eqref{natural-two-growth} and \eqref{H2}. Fix $A\in\M$ and take $C_M$ from Lemma~\ref{bounded-base-estimates} with $M=1+|A|$. If $u\in\mathrm W^{1,2}_g$ and $\cE_f(u)\leq\cE_f(g)$, then
\begin{equation}\label{data-energy}
 \norm{Du-A}_2^2\leq C(C_M,\ell)
 \left(\norm{Dg-A}_2^2+\mu_1^{-1}\norm f_2^2\right).
\end{equation}
Under \eqref{H1} the constant depends only on $L,\ell$.
\end{lemma}
\begin{proof}
Put $w=u-g$ and $B=Dg-A$. The bound $|\F_A'(Z)|\leq C_M|Z|$ from \eqref{bounded-base-quadratic} controls the cost of adding $B$ to $Dw$. Strong quasiconvexity and energy comparison then give
\begin{align*}
 \ell\norm{Dw}_2^2
 &\leq\int_\Omega\F_A(Dw)\dd\\
 &\leq\int_\Omega\F_A(Du-A)\dd
       +C_M\int_\Omega(|Dw|+|B|)|B|\dd\\
 &\leq C C_M\bigl(\norm B_2^2+\norm{Dw}_2\norm B_2\bigr)
       -\int_\Omega f\cdot w\dd .
\end{align*}
The affine term $\F'(A):Dw$ integrates to zero. Poincar\'e's and Young's inequalities absorb half the left side. Finally use $Du-A=Dw+B$.
\end{proof}

\begin{corollary}[Small Dirichlet data]\label{small-data}
Suppose that $\F$ satisfies \eqref{natural-two-growth} and \eqref{H2}. Fix $A\in\M$ and let $u\in\mathrm W^{1,2}_g$ be a global minimizer of $\cE_f$ satisfying \eqref{GI}, with prescribed $a,b$ and an upper bound for $H_u$ in \eqref{rayleigh-shifted-slope}. Put
\[
 e_A(g)=\inf\{\|DG-A\|_2:G\in\mathrm W^{1,2}_g(\Omega,\R^N)\}.
\]
If $e_A(g)+\mu_1^{-1/2}\|f\|_2$ is sufficiently small, $u$ is the unique global minimizer and satisfies \eqref{positive-rayleigh}. Under the exterior density condition a sufficient threshold is the one following \eqref{modulus-L2} divided by the square root of the constant in \eqref{data-energy}. Under \eqref{H1} and \eqref{H3} one can choose the threshold independently of $A$.
\end{corollary}
\begin{proof}
The minimizer satisfies \eqref{EL} by the linear growth of $\F'$. Apply Lemma~\ref{energy-bound} to each $G\in\mathrm W^{1,2}_g$ and take the infimum. Under exterior density the result now follows from Theorem~\ref{small-gradient}. On an arbitrary bounded domain use Proposition~\ref{q-unique} below with $c=0$ and $d=\ell\mu_1/2$, and conclude as in the proof of Theorem~\ref{small-gradient}.
\end{proof}
The infimum defining $e_A(g)$ is attained by the unique weakly harmonic map $G$ in the Dirichlet class. Indeed $\int_\Omega DG:D\psi\dd=0$ for every $\psi\in\mathrm W^{1,2}_0$, and the same is true with $DG-A$ in place of $DG$. On a bounded Lipschitz domain the trace theorem and the existence of a bounded right inverse give
\[
 e_A(g)\asymp [g-Ax]_{\mathrm W^{1/2,2}(\partial\Omega)}.
\]
Here the seminorm is given by \eqref{fractional-seminorm} with surface measure and exponent $n$ in the denominator. To obtain the lower bound subtract the mean of $G-Ax$ over $\Omega$ before taking its trace. For the upper bound subtract the boundary mean of $g-Ax$ before extending it and then restore that constant. In either case Poincar\'e's inequality controls the full norm by the corresponding seminorm.

\subsection{Uniqueness on arbitrary bounded domains}
There is a second way of comparing with an affine map. It gives no explicit threshold, but dispenses with the exterior density condition and applies also under $(2,q)$-growth. We separate variations according as their gradients are small or large in $\mathrm L^2$.

\begin{proposition}\label{q-unique}
Fix $A\in\M$, $M<\infty$, $a>0$ and $b\geq0$. Let $u\in\mathrm W^{1,2}(\Omega,\R^N)$. Assume either
\begin{itemize}
\item[(i)] \eqref{natural-two-growth}, \eqref{H2}, $H_u\leq M$ and \eqref{GI}, with $V=\mathrm W^{1,2}_0(\Omega,\R^N)$, or
\item[(ii)] \eqref{q-hyp}, $\|Du\|_\infty\leq M$ and \eqref{q-GI} on either of the admissible spaces $V$ of Section~\ref{sec:q-rayleigh}.
\end{itemize}
For $0\leq c<a$ and $d\geq0$ with $c+d/\mu_1<\ell$ there exists $\varepsilon>0$, independent of $u$, such that
\[
 \|Du-A\|_2<\varepsilon\quad\Longrightarrow\quad
 I_u(v):=\int_\Omega\F_{Du}(Dv)\dd\ge c\|Dv\|_2^2+d\|v\|_2^2\qquad(v\in V).
\]
In case~(i), under \eqref{H1} and \eqref{H3}, $\varepsilon$ can be chosen independently of $A$. Under the same smallness condition $\lambda_{u,V}(t)\geq c\mu_1+d$ for all $t>0$. In particular, if $c+d>0$ and $u$ is an extremal then it is the unique minimizer on $u+V$.
\end{proposition}
\begin{proof}
Suppose to the contrary that $\|Du_j-A\|_2\to0$ and
\[
 I_{u_j}(v_j)<c r_j^2+d\|v_j\|_2^2,\qquad r_j=\|Dv_j\|_2>0,
\]
with the stated bounds. Suppose first that the $r_j$ are bounded away from zero. In case~(i), writing $Y=Du_j-A$, we have
\[
 \F_{Du_j}(Z)=\F_A(Y+Z)-\F_A(Y)-\F'_A(Y):Z.
\]
By \eqref{bounded-base-quadratic} the difference from $\F_A(Z)$ is bounded in absolute value by $C_A(|Y|+|Z|)|Y|$. In case~(ii), differentiation in the base as in \eqref{q-freeze} gives the bound $C_{A,M}|Y|(|Z|+|Z|^{q-1})$. In either case, by strong quasiconvexity at $A$,
\[
 \ell r_j^2-I_{u_j}(v_j)\le o(r_j^2).
\]
Indeed in case~(i) the error is bounded by $C_A\|Y\|_2(\|Y\|_2+r_j)$. In case~(ii) the extra integral is bounded by $C\|Y\|_{2/(3-q)}r_j^{q-1}$, and $\|Y\|_{2/(3-q)}\to0$ by interpolation. This contradicts $c+d/\mu_1<\ell$.

It remains to consider a subsequence with $r_j\to0$. Put $w_j=v_j/r_j$ and pass to $w_j\rightharpoonup w$ in $\mathrm W^{1,2}_0$ and $w_j\to w$ in $\mathrm L^2$. The splitting \eqref{q-split} applies with $t_j=r_j$, $\varphi_j=w_j$ and limiting tensor $\F''(A)$. Indeed, for fixed $\eta\in\mathrm C^\infty_c(\Omega,\R^N)$ and $Y_j=Dw_j-(1-s)D\eta$,
\[
 r_j^{-1}\bigl(\F'(Du_j+r_jY_j)-\F'(Du_j)\bigr)-\F''(A)Y_j\to0
 \quad\text{in measure on }\Omega\times(0,1).
\]
This follows from $Du_j\to A$ and $r_jY_j\to0$ in measure and boundedness of $Y_j$ in $\mathrm L^2$. The convergence holds in $\mathrm L^1$ by the bound $C|Y_j|$ in case~(i) and the estimate following \eqref{q-split} in case~(ii). Thus \eqref{q-defect}, which does not require normalization, gives
\[
 c+d\|w\|_2^2\geq\tfrac12\int_\Omega\F''(A)[Dw,Dw]\dd+a(1-\|Dw\|_2^2)
 \geq\ell\|Dw\|_2^2+a(1-\|Dw\|_2^2).
\]
Since $\|Dw\|_2\leq1$ this contradicts $c<\min\{a,\ell-d/\mu_1\}$.

Under \eqref{H1} and \eqref{H3} the argument in case~(i) allows $A=A_j$ to vary. The first estimate holds with $C_A$ replaced by a multiple of $L$. In the second, pass to a limit of the bounded tensors $\F''(A_j)$. By \eqref{H3} the convergence in measure holds with this limit, which still satisfies \eqref{linear-coercivity}.
\end{proof}

\subsection{Comparison with Lipschitz maps}
Can we dispense with growth assumptions in Proposition~\ref{q-unique} when $Du$ is bounded and we compare only with Lipschitz maps? We take as variations
\[
 V_\infty=\{v\in\mathrm W^{1,2}_0(\Omega,\R^N):Dv\in\mathrm L^\infty\}.
\]
Their zero extensions have bounded weak gradients and hence Lipschitz representatives on $\R^n$. The question is whether the threshold can be chosen independently of $\|Dv\|_\infty$.

\begin{proposition}\label{lipschitz-radii}
Let $\F\in\mathrm C^2(\M)$ and let $\F-\ell|\cdot|^2$ be quasiconvex, $\ell>0$. Fix $A\in\M$, $M<\infty$, $a>0$, $b\geq0$, $0\leq c<a$ and $d\geq0$ with $c+d/\mu_1<\ell$. Suppose $u\in\mathrm W^{1,2}(\Omega,\R^N)$, $\|Du\|_\infty\leq M$ and
\[
 I_u(v)\geq a\|Dv\|_2^2-b\|v\|_2^2\qquad(v\in V_\infty).
\]
For $R\geq1$ put
\[
 e=\|Du-A\|_2,\qquad
 L_R=1+\max_{|X|\leq M+|A|+R+1}\frac{|\F'(X)|}{1+|X|^2}.
\]
There is $\varepsilon>0$, independent of $R$ and $u$, such that
\begin{equation}\label{increasing-balls}
 I_u(v)\geq c\|Dv\|_2^2+d\|v\|_2^2
 \qquad(v\in V_\infty,\ \|Dv\|_\infty\leq R)
\end{equation}
provided $e R L_R^2<\varepsilon$. On a bounded Lipschitz domain it suffices that $e L_R<\varepsilon$.
\end{proposition}
\begin{proof}
Suppose the conclusion fails and put $r=\|Dv\|_2>0$. Since $\ell-c-d/\mu_1>0$, we have
\[
 (\ell-c-d/\mu_1)r^2<\ell r^2-I_u(v)
 \leq\int_\Omega\bigl(\F_A(Dv)-\F_{Du}(Dv)\bigr)\dd.
\]
For $|B|\leq M$ and $|Z|\leq R$, differentiation in the base matrix bounds
$|\F_A(Z)-\F_B(Z)|$ by $C L_R |B-A|(|Z|+|Z|^2)$. Indeed for $|Z|\leq1$ we use only a local Hessian bound. Consequently $r\leq C R L_R e$.

On a Lipschitz domain we can estimate $r$ without using $R$ at all. Extend $u-Ax-(u-Ax)_\Omega$ to a map $U$ supported in a cube $Q$ containing $\overline\Omega$, with
$\|DU\|_{2,Q}\leq Ce$ and $\|DU\|_{\infty,Q}\leq C(M+|A|)$. Reflection in Lipschitz graph charts and a partition of unity give both bounds by Poincar\'e's inequality (cf.~Section~\ref{sec:space-conventions}). Test strong quasiconvexity at $A$ with $U+v$, extending $v$ by zero. Since $A+DU=Du$ on $\Omega$, we obtain
\[
 \ell\|DU+Dv\|_{2,Q}^2
 \leq I_u(v)+\int_Q\F_A(DU)\dd+\int_\Omega\F'_A(DU):Dv\dd
 \leq I_u(v)+C(e^2+er).
\]
Here only bounded arguments enter $\F_A$ and $\F'_A$ in the two integrals. Expanding the square gives $r\leq Ce$.

Thus a sequence contradicting either assertion would satisfy $e_j\to0$ and $r_j L_{R_j}\to0$. Put $w_j=v_j/r_j$ and take $w_j\rightharpoonup w$ as in Proposition~\ref{q-unique}. For fixed $\eta\in\mathrm C^\infty_c(\Omega,\R^N)$ set $Y_j=Dw_j-(1-s)D\eta$, $0<s<1$. Since $r_j\|D\eta\|_\infty\leq1$ eventually,
\[
 r_j^{-1}|\F'_{Du_j}(r_jY_j)|
 \leq C|Y_j|+C r_j L_{R_j}|Y_j|^2 .
\]
Use the local Hessian bound where $r_j|Y_j|\leq1$ and the definition of $L_{R_j}$ elsewhere. The last term tends to zero in $\mathrm L^1$. Since $Du_j\to A$ and $r_jY_j\to0$ in measure, the proof of \eqref{q-split} applies with limiting tensor $\F''(A)$. Applying the assumed G\aa rding inequality to $v_j-r_j\eta$ and then letting $\eta\to w$ gives exactly the contradiction in Proposition~\ref{q-unique}.
\end{proof}

Thus for fixed $R$ we need no growth bound. At an extremal, $c+d>0$ gives uniqueness in the indicated class. On a Lipschitz domain one threshold suffices for \emph{all} $v\in V_\infty$ if $|\F'(X)|\leq C(1+|X|^2)$. This includes cubic growth by rank-one convexity and difference quotients at distance $1+|X|$. Density then gives the gap on $\mathrm W^{1,3}_0$. Here the G\aa rding inequality is assumed. The restriction on $q$ in Theorem~\ref{q-garding} enters in proving it.

\begin{remark}[Comparison without an upper growth bound]\label{semiconvex-comparison}
On any bounded domain, under the assumptions of Proposition~\ref{lipschitz-radii}, one threshold for $e$ suffices for all $v\in V_\infty$ if $H(X)=\F(X)+K|X|^2$ is convex for some $K\geq0$. Let $e_j\to0$ and suppose \eqref{increasing-balls} fails for $v_j$. Write $B=Du_j$, $Z=Dv_j$ and $r_j=\|Z\|_2$. For $0<\delta<1$ put $\tau=1-\delta$. By convexity,
\[
 H_A(\tau Z)\leq\tau H_B(Z)+C|B-A||Z|+C_\delta|B-A|^2.
\]
To see this, write $A+\tau Z=\tau(B+Z)+\delta(A+\tau(A-B)/\delta)$ and subtract the tangent plane at $A$. Strong quasiconvexity of $\F$ at $A$ now gives
\[
 (\ell+K)\tau^2 r_j^2
 \leq\tau\bigl(I_{u_j}(v_j)+Kr_j^2\bigr)+Ce_jr_j+C_\delta e_j^2.
\]
Choosing $\tau$ close enough to one shows that $r_j\to0$.

For the splitting we apply the G\aa rding inequality to $\tau v_j-r_j\eta$, with $w_j,w,\eta$ as in the preceding proof. On $E_j=\{|Z|>1\}$ we have
\[
 H_B(\tau Z-r_jD\eta)
 \leq \tau H_B(Z)+\delta H_B(-r_jD\eta/\delta)
 \leq H_B(Z)+C_{\delta,\eta} r_j^2 .
\]
As $|E_j|\leq r_j^2$, subtracting the quadratic term and using Cauchy--Schwarz gives
\[
 \int_{E_j}\bigl(\F_B(\tau Z-r_jD\eta)-\F_B(Z)\bigr)\dd
 \leq C\delta r_j^2+o(r_j^2)
\]
for fixed $\delta,\eta$. On the complement, replacing $\tau Z-r_jD\eta$ by $Z-r_jD\eta$ costs at most $C_\eta\delta r_j^2$ in the integral by the local Hessian bound. There the expansion in \eqref{q-split} applies directly, since $\mathbf 1_{\Omega\setminus E_j}Dw_j\rightharpoonup Dw$ in $\mathrm L^2$. Thus, writing $Q(P)=\tfrac12\F''(A)[P,P]$, we have
\[
 \begin{split}
 \liminf_j r_j^{-2}I_{u_j}(v_j)
 &\geq\int_\Omega\bigl(Q(Dw)-Q(Dw-D\eta)\bigr)\dd\\
 &\quad +a\liminf_j\|\tau Dw_j-D\eta\|_2^2-b\|\tau w-\eta\|_2^2-C_\eta\delta .
 \end{split}
\]
First let $\delta\downarrow0$, then $\eta\to w$ in $\mathrm W^{1,2}_0$. This gives the same contradiction as before.
\end{remark}

In both arguments one may first subtract an affine combination $P$ of minors from $\F$. Indeed $\int_\Omega P(Du+tDv)\dd$ is constant in $t$ for $v\in V_\infty$. The rows of $P'(Du+tDv)$ are bounded and divergence free by the identity for minors~\cite{Dacorogna}. Testing with $v$ by density gives the assertion. Hence $\int_\Omega P_{Du}(Dv)\dd=0$.

For a general strongly quasiconvex integrand, surgery on increasing balls as in Theorem~\ref{extqc} preserves $\ell$. It need not give a common stress bound. Likewise the projection in Lemma~\ref{periodic-projection-truncation} controls the measure of the exceptional set $E$ at level $\lambda$ through $\lambda^2|E|$. The cost of the projected map on $E$ can involve $|E|\sup_{|X|\leq C\lambda}|\F(X)|$. Mean coercivity alone gives no upper estimate for this cost. Thus this argument leaves open whether one threshold for $e$ in \eqref{increasing-balls} suffices for all $R$. Compare also Corollary~\ref{bounded-comparison} and the discussion following it.

\section{Regularity estimates and a global \texorpdfstring{$\varepsilon$}{epsilon}-regularity result}\label{sec:regularity}
For sufficiently regular boundary data we can construct a solution of the Euler--Lagrange equation close to an affine map and then appeal to \eqref{natural-growth-uniqueness}. We give this argument in Theorem~\ref{global-regularity}. For rougher data, even in the harmonic case, one cannot expect the gradient to stay close to a fixed matrix throughout $\Omega$. We start by deriving the estimates which allow us in Sections~\ref{sec:global-iteration} and~\ref{sec:holder-smallness} to change the matrix from ball to ball.

\subsection{Harmonic comparison and Caccioppoli estimates}
Throughout this subsection assume \eqref{H1}--\eqref{H3}. Fix $A\in\M$, let $U$ be a bounded domain and suppose that $u\in\mathrm W^{1,2}(U,\R^N)$ is an unforced extremal in $U$. For $G\in \mathrm{W}^{1,2}(U,\R^N)$ put $w=u-G$ and let $h\in w+\mathrm{W}^{1,2}_0(U,\R^N)$ solve
\[
 \int_U\F''(A)[Dh,D\eta]\dd=0\quad(\eta\in \mathrm{W}^{1,2}_0(U,\R^N)).
\]
We call $h$ the $\F''(A)$-harmonic replacement of $w$ in $U$. Existence and uniqueness follow from \eqref{linear-coercivity} and the Lax--Milgram theorem. For $p>2$ put
\[
 E=\fint_U|Dw|^2\dd,\quad \mathcal D=\fint_U|DG-A|^2\dd,
 \qquad\omega_p(t)=\omega(\sqrt t)^{(p-2)/p}.
\]
\begin{lemma}\label{harmonic-comparison}
If $Dw\in \mathrm{L}^p(U)$, then
\begin{equation}\label{harmonic-estimate}
 \fint_U|D(w-h)|^2\dd
 \leq C\bigl(\omega_p(E)+\omega_p(\mathcal D)\bigr)
       \left(\fint_U|Dw|^p\dd\right)^{2/p}+C\mathcal D,
\end{equation}
where $C$ depends only on $L/\ell$.
\end{lemma}
\begin{proof}
Put $z=w-h$. Testing both equations with $z$ and using $Du=DG+Dw$ gives
\begin{align*}
 \int_U\F''(A)[Dz,Dz]\dd
 ={}&\int_U\int_0^1
 \bigl(\F''(A)-\F''(DG+\theta Dw)\bigr)[Dw,Dz]\,\mathrm d\theta\dd\\
 &-\int_U\bigl(\F'(DG)-\F'(A)\bigr):Dz\dd.
\end{align*}
By concavity and $0\leq\omega\leq1$, for $Y=Dw$ or $Y=DG-A$ we have
\[
 \left(\fint_U\omega(|Y|)^{2p/(p-2)}\dd\right)^{(p-2)/p}
 \leq\omega_p\left(\fint_U|Y|^2\dd\right).
\]
Use \eqref{H3}, $\omega(|DG-A|+|Dw|)\leq\omega(|DG-A|)+\omega(|Dw|)$ and H\"older's inequality in the first integral. The second is bounded by $L\|DG-A\|_{\mathrm L^2(U)}\|Dz\|_{\mathrm L^2(U)}$. The assertion now follows from \eqref{linear-coercivity}.
\end{proof}

For the next result we need only \eqref{H1} and \eqref{H2}. Write $U_r=\Omega\cap B_r(x_0)$ for $0<r\leq R$ and $x_0\in\overline\Omega$. In the interior, when $B_R(x_0)\Subset\Omega$, the choice of $G\in\mathrm W^{1,2}(U_R,\R^N)$ is arbitrary. At the boundary we assume that $\Omega$ is locally of class $\mathrm C^1$, that $R$ is small enough to work in a boundary chart and that $G$ has the trace of $u$ on $B_R(x_0)\cap\partial\Omega$. We call the latter the physical part of the boundary, to distinguish it from the spherical part.

\begin{lemma}\label{caccioppoli}
Let $u$ minimize $\int_{U_R}\F(Dv)\dd$ against variations in $\mathrm W^{1,2}_0(U_R,\R^N)$. With $G$ as above and $w=u-G$ we have
\begin{equation}\label{caccioppoli-estimate}
 \fint_{\Omega\cap B_{R/2}}|Dw|^2\dd
 \leq\frac C{R^2}\fint_{\Omega\cap B_R}|w|^2\dd
       +C\fint_{\Omega\cap B_R}|DG-A|^2\dd.
\end{equation}
For an interior ball one may subtract any constant from $w$ in the first term on the right. Moreover there is $p_*>2$ such that for $2<p<p_*$
\begin{equation}\label{reverse-holder}
 \left(\fint_{\Omega\cap B_{R/2}}|Dw|^p\dd\right)^{2/p}
 \leq C\fint_{\Omega\cap B_R}|Dw|^2\dd
 +C\left(\fint_{\Omega\cap B_R}|DG-A|^p\dd\right)^{2/p}.
\end{equation}
The right side may be infinite. The constants $C,p_*$ depend only on $n,N,L/\ell$ and, at the boundary, the local geometry, with $C$ depending also on $p$ in \eqref{reverse-holder}.
\end{lemma}
\begin{proof}
For $R/2<r<s<R$ take a cutoff $0\leq\eta\leq1$ supported in $B_s$, equal to one on $B_r$, with $|D\eta|\leq 2/(s-r)$. Then $\eta w\in\mathrm W^{1,2}_0(U_s,\R^N)$. Write $Y=DG-A$. Strong quasiconvexity at $A$ gives
\[
 \ell\int_{U_r}|Dw|^2\dd\leq\int_{U_s}\F_A(D(\eta w))\dd .
\]
By minimality the integral of $\F_A(Dw+Y)-\F_A(D((1-\eta)w)+Y)$ over $U_s$ is nonpositive. Subtract it on the right. On $U_r$ the resulting integrand is
$\F_A(Dw)-\F_A(Dw+Y)+\F_A(Y)\leq L(|Dw|+2|Y|)|Y|$.
On $U_s\setminus U_r$ use \eqref{basic-bounds} on each term separately. Young's inequality now gives
\[
 \int_{U_r}|Dw|^2\dd\leq
 C\int_{U_s\setminus U_r}|Dw|^2\dd+
 \frac C{(s-r)^2}\int_{U_R}|w|^2\dd+C\int_{U_R}|Y|^2\dd.
\]
Adding $C\int_{U_r}|Dw|^2\dd$ on both sides and dividing by $1+C$ gives the factor $C/(1+C)<1$ in front of $\int_{U_s}|Dw|^2\dd$. This is Widman's hole filling trick~\cite{Widman71}. Giusti's iteration lemma~\cite[Lemma~6.1]{Giusti} proves \eqref{caccioppoli-estimate}, since $|U_{R/2}|\geq c|B_R|$.

For completeness, extend $|Dw|,|Y|$ by zero across the physical boundary and denote the extensions by $P,Q$, respectively. For any ball $B_{4t}(y)\subset B_R(x_0)$ with $y\in\overline\Omega$ and $\max\{1,2n/(n+2)\}<s_0<2$ we have
\[
 \fint_{B_t(y)}P^2\dd\leq C\left(\fint_{B_{4t}(y)}P^{s_0}\dd\right)^{2/s_0}
 +C\fint_{B_{4t}(y)}Q^2\dd.
\]
Indeed if $B_{2t}(y)\subset\Omega$, subtract the mean of $w$ there and apply \eqref{caccioppoli-estimate} and Sobolev--Poincar\'e. Otherwise use \eqref{caccioppoli-estimate} at radius $4t$ with no subtraction. By Lemma~\ref{exterior-density} the zero extension of $w$ vanishes on a fixed proportion of this ball, so that \eqref{boundary-zero-extension-Poincare} and its Sobolev version apply. Balls centred outside $\overline\Omega$ which meet $\Omega$ are covered by recentering at a point of intersection and doubling the radius, with a fixed larger dilation on the right. The inhomogeneous form of Gehring's lemma~\cite[Theorem~6.6 and Corollary~6.1]{Giusti} now gives \eqref{reverse-holder}. See also the proof of Theorem~6.8 there.
\end{proof}

\subsection{Two geometric lemmas}
We record the elementary geometric observation used above and a second one concerning the choice of affine map in the boundary estimates.
\begin{lemma}\label{exterior-density}
Suppose $\Omega$ is bounded and satisfies the exterior density condition on p.~\pageref{intro-exterior-density}. For $0<\sigma<1$ there is $c>0$ such that
\[
 |B_R(x)\setminus\Omega|\geq c|B_R|
\]
whenever $x\in\overline\Omega$, $0<R\leq2\diam\Omega$, and $B_{\sigma R}(x)\setminus\Omega\ne\varnothing$.
\end{lemma}
\begin{proof}
Choose $y\in\partial\Omega$ with $|x-y|<\sigma R$. Then
$B_{(1-\sigma)R}(y)\subset B_R(x)$. Apply exterior density at $y$ with radius $\min\{(1-\sigma)R,r_*/2\}$, whose ratio to $R$ is bounded below by a positive constant. The same proof is local whenever the exterior density bound is available in a boundary chart.
\end{proof}

\begin{lemma}\label{projection}
Let $E\subset\R^n$ be measurable with $0<|E|<\infty$, $U\in \mathrm{L}^2(E,\M)$ and $v\in \mathrm{L}^2(E,\R^n)$ with $(|v|^2)_E>0$. Then
\[
 \inf_{\xi\in\R^N}\fint_E|U-\xi\otimes v|^2\dd
 =\fint_E|U-U_E|^2\dd+|U_E|^2-\frac{|(Uv)_E|^2}{(|v|^2)_E},
\]
with minimizer $\xi=(Uv)_E/(|v|^2)_E$. If
$|U_Ev_E|\leq\delta|U_E||v_E|$, $0<\delta<1$, and
$Q=|v_E|^2/(|v|^2)_E$, then
\begin{equation}\label{projection-bound}
 \inf_\xi\fint_E|U-\xi\otimes v|^2\dd
 \geq\frac{Q-\delta^2}{1-\delta^2}\fint_E|U-U_E|^2\dd
       +(1-Q)|U_E|^2.
\end{equation}
In particular, for $Q\geq\delta$ the coefficient of the variance is at least $\delta/(1+\delta)$.
\end{lemma}
\begin{proof}
Expand the square. For the inequality use the identity
$ (Uv)_E=((U-U_E)(v-v_E))_E+U_Ev_E$,
Cauchy--Schwarz, and $|a+b|^2\leq(1+\varepsilon)|a|^2+(1+1/\varepsilon)|b|^2$, with $\varepsilon=\delta^2/(1-\delta^2)$.
\end{proof}

\smallskip\noindent\textit{Use of the geometric lemmas.}
Under the boundary assumptions of Lemma~\ref{caccioppoli}, suppose that $B_{\sigma R}(x_0)$ meets the complement of $\Omega$. Let $z\in\mathrm W^{1,2}(U_R,\R^N)$ have zero trace on the physical part of the boundary. Its extension $\widetilde z$ by zero belongs to $\mathrm{W}^{1,2}(B_R,\R^N)$. Lemma~\ref{exterior-density} supplies a zero set of relative measure at least $c>0$. Cauchy--Schwarz on the complementary set gives
$|(\widetilde z)_{B_R}|^2\leq(1-c)\fint_{B_R}|\widetilde z|^2\dd$, and hence
\begin{equation}\label{boundary-zero-extension-Poincare}
 \fint_{B_R}|\widetilde z|^2\dd
 \leq c^{-1}\fint_{B_R}|\widetilde z-(\widetilde z)_{B_R}|^2\dd
 \leq C R^2\fint_{B_R}|D\widetilde z|^2\dd.
\end{equation}
The same argument with Sobolev--Poincar\'e replaces the last average by $(\fint_{B_R}|D\widetilde z|^{s_0}\dd)^{2/s_0}$ for the exponents used in Lemma~\ref{caccioppoli}.

Next fix $x_0\in\partial\Omega$ and a local $\mathrm C^1$ defining function $\Phi$, so that $\Omega=\{\Phi>0\}$ locally and $\Phi=0$, $D\Phi\ne0$ on the boundary. Given $G$ as in Lemma~\ref{caccioppoli}, we can replace it by $G+\xi\Phi$, $\xi\in\R^N$, without changing the boundary values on the physical part. The least mean square error in approximating $Dw=D(u-G)$ in this manner is the \emph{boundary excess}
\begin{equation}\label{curved-boundary-excess}
 \begin{split}
 \mathcal E_\partial(x_0,r)
 &=\inf_{\xi\in\R^N}\fint_{U_r}|Dw-\xi\otimes D\Phi|^2\dd,\\
 \xi_r&=\frac{(Dw\,D\Phi)_{U_r}}{(|D\Phi|^2)_{U_r}}.
 \end{split}
\end{equation}
Here $\xi_r$ denotes the minimizing vector given by Lemma~\ref{projection}. In particular $w-\xi_r\Phi$ is admissible in both estimates of Lemma~\ref{caccioppoli} with $G$ replaced by $G+\xi_r\Phi$. In the flat case $U_r=B_r^+(x_0):=B_r(x_0)\cap\{x_n>0\}$, with $(x_0)_n=0$, take $\Phi(x)=x_n$. We obtain
\begin{equation}\label{flat-boundary-projection}
 \mathcal E_\partial(x_0,r)
 =\fint_{B_r^+(x_0)}|Dw-(Dw)_{B_r^+(x_0)}|^2\dd
   +|(Dw)_{B_r^+(x_0)}(I-e_n\otimes e_n)|^2.
\end{equation}
Thus the boundary excess controls the variance of $Dw$ and also the tangential part of its mean. For a curved boundary we use
\begin{equation}\label{curved-interior-transfer}
 \fint_{U_r}|Dw-(Dw)_{U_r}|^2\dd
 \leq 2\mathcal E_\partial(x_0,r)
 +2|\xi_r|^2\fint_{U_r}|D\Phi-(D\Phi)_{U_r}|^2\dd
\end{equation}
by splitting $Dw=(Dw-\xi_r\otimes D\Phi)+\xi_r\otimes D\Phi$ and taking variances. If $\Phi\in\mathrm C^{1,\gamma}$, $0<\gamma\leq1$, the last term is at most $C|\xi_r|^2r^{2\gamma}$. This is the error we shall have to estimate in passing from boundary to interior balls. The lower bound \eqref{projection-bound} requires the additional angle condition, which need not hold for $Dw$.

\subsection{Interpolation and a perturbative construction}
For the global $\varepsilon$-regularity result of this subsection we shall use only interpolation and the linear Schauder estimates. The latter allow us to iterate in a small H\"older ball. The point is that we can prove contraction in the Dirichlet norm, where continuity of $\F''$ suffices.

\begin{theorem}[Global $\varepsilon$-regularity and uniqueness near affine data]\label{global-regularity}
Assume \eqref{H1}--\eqref{H3}, let $\Omega$ be bounded of class $\mathrm{C}^{1,\alpha}$, $0<\alpha<1$, and fix $A\in\M$, $M<\infty$ and $0<\beta<\alpha$. There is $\varepsilon>0$ such that, if $g\in \mathrm{C}^{1,\alpha}(\overline\Omega,\R^N)$ satisfies
\begin{equation}\label{global-data}
 \norm{Dg-A}_{\mathrm{C}^{0,\alpha}(\overline\Omega)}\leq M,
 \qquad e:=\norm{Dg-A}_{\mathrm{L}^2(\Omega)}<\varepsilon,
\end{equation}
then $\int_\Omega\F(Dv)\dd$ has a unique minimizer in $\mathrm{W}^{1,2}_g$, and this minimizer belongs to $\mathrm{C}^{1,\beta}(\overline\Omega,\R^N)$. More precisely, for $M>0$,
\begin{equation}\label{uniform-small-gradient}
 \norm{Du-A}_{\mathrm{C}^{0,\beta}(\overline\Omega)}
 \leq C M^{1-\vartheta}e^\vartheta,
 \qquad \vartheta=\frac{2(\alpha-\beta)}{n+2\alpha}.
\end{equation}
If $M=0$, the minimizer is the prescribed affine map. For sufficiently small $\varepsilon$,
\begin{equation}\label{strong-energy-gap}
 \int_\Omega\bigl(\F(Du+D\psi)-\F(Du)\bigr)\dd
 \geq\tfrac\ell2\norm{D\psi}_2^2
 \quad(\psi\in \mathrm{W}^{1,2}_0).
\end{equation}
The constants and threshold depend only on $n,N,\ell,L,\omega,M,\alpha,\beta$ and $\Omega$. The same conclusions hold if we replace \eqref{H1} and \eqref{H3} by \eqref{natural-two-growth}, retaining \eqref{H2}. In this case the bounds also depend on $|A|$ and the size and modulus of continuity of $\F''$ on $\overline B_{|A|+2}$.
\end{theorem}
\begin{proof}
Put $c=(g-Ax)_\Omega$. By Poincar\'e's inequality and interpolation as in H\"ormander~\cite[Appendix~A, Lemma~A.4 and Theorem~A.5]{Hormander},
\begin{equation}\label{data-interpolation}
 \norm{g-Ax-c}_{\mathrm{C}^{1,\beta}(\overline\Omega)}
 \leq C\norm{Dg-A}_{\mathrm{C}^{0,\beta}(\overline\Omega)}
 \leq C M^{1-\vartheta}e^\vartheta.
\end{equation}
Indeed, for $P=Dg-A$ we have $|P(x)|\leq C r^{-n/2}e+Mr^\alpha$ by averaging over $B_r(x)\cap\Omega$. Take $r=(e/M)^{2/(n+2\alpha)}$ when $e>0$, reducing the data threshold if necessary, and use $[P]_{\mathrm C^{0,\beta}}\leq (2\|P\|_\infty)^{1-\beta/\alpha}M^{\beta/\alpha}$. If $e=0$ the assertion follows directly from strong quasiconvexity.

Write $\mathbb A=\F''(A)$ and
\[
 R(P)=\F'(A+P)-\F'(A)-\mathbb A P.
\]
Let $h$ be the $\mathbb A$-harmonic replacement of $g-Ax-c$ on $\Omega$. For $Q\in\mathrm L^2(\Omega,\M)$ let $TQ\in\mathrm W^{1,2}_0(\Omega,\R^N)$ solve
\[
 \int_\Omega\mathbb A[D(TQ),D\zeta]\dd=-\int_\Omega Q:D\zeta\dd
 \qquad(\zeta\in\mathrm W^{1,2}_0).
\]
By \eqref{linear-coercivity} we have $2\ell\|D(TQ)\|_2\leq\|Q\|_2$. For H\"older continuous data we also have
\begin{equation}\label{linear-Schauder-operators}
 \norm h_{\mathrm{C}^{1,\beta}}\leq C\norm{g-Ax-c}_{\mathrm{C}^{1,\beta}},
 \qquad
 \norm{TQ}_{\mathrm{C}^{1,\beta}}\leq C\norm Q_{\mathrm{C}^{0,\beta}}.
\end{equation}
These are the Schauder estimates for systems in divergence form. See Giaquinta and Martinazzi~\cite[Section~5.4, in particular Section~5.4.5]{GiaquintaMartinazzi}. Flattening the boundary preserves the divergence form and gives H\"older coefficients. The energy estimate controls the lower order norm.

For any $P\in \mathrm{C}^{0,\beta}$ with $\norm P_\infty\leq\rho$, the identities $R(0)=0$ and $DR(P)=\F''(A+P)-\F''(A)$ imply
\begin{equation}\label{nonlinear-small-remainder}
 \norm{R(P)}_{\mathrm{C}^{0,\beta}}\leq 2L\omega(\rho)\norm P_{\mathrm{C}^{0,\beta}}.
\end{equation}
Put $\delta=\norm h_{\mathrm{C}^{1,\beta}}$ and consider
\[
 K_\delta=\{v\in \mathrm{C}^{1,\beta}(\overline\Omega,\R^N):
               v|_{\partial\Omega}=0,\ \norm v_{\mathrm{C}^{1,\beta}}\leq\delta\}.
\]
With the distance $\|D(v_1-v_2)\|_2$ this is a complete metric space, since it is compact in $\mathrm C^1$ by the Arzel\`a--Ascoli theorem. By \eqref{linear-Schauder-operators} and \eqref{nonlinear-small-remainder}, the map
\[
 S(v)=T\bigl(R(Dh+Dv)\bigr)
\]
takes $K_\delta$ into itself as soon as $4CL\omega(2\delta)\leq1$. On the other hand, the energy estimate for $T$ gives
\[
 2\ell\|D(S(v_1)-S(v_2))\|_2\leq 2L\omega(2\delta)\|D(v_1-v_2)\|_2.
\]
For $\delta$ sufficiently small we therefore have a unique fixed point $v$ in $K_\delta$. By construction $u=Ax+c+h+v$ has trace $g$ and solves the Euler--Lagrange equation. Since $\norm{Du-A}_{\mathrm{C}^{0,\beta}}\leq2\delta$, \eqref{uniform-small-gradient} follows.

Finally decrease the data threshold so that $L\omega(\norm{Du-A}_\infty)\leq\ell/2$. Strong quasiconvexity at $A$ and \eqref{base-comparison} give
\[
 \int_\Omega\F_{Du}(D\psi)\dd
 \geq\bigl(\ell-L\omega(\norm{Du-A}_\infty)\bigr)
                \norm{D\psi}_2^2.
\]
Now \eqref{EL} gives \eqref{strong-energy-gap} and uniqueness.

Under \eqref{natural-two-growth} use $\sup_{|P|\leq\rho}|\F''(A+P)-\F''(A)|$ in place of $2L\omega(\rho)$ in the construction. In the final comparison take $M_0=1+|A|$ and decrease the threshold until $\|Du-A\|_\infty\leq1$ and $\eta_{M_0}(\|Du-A\|_\infty)\leq\ell/2$. Now \eqref{natural-growth-uniqueness} gives the same gap against all Sobolev competitors.
\end{proof}

\smallskip\noindent\textit{A body force for smooth boundary data.}\phantomsection\label{forced-smooth-data}
Under the hypotheses of Theorem~\ref{global-regularity}, let $f\in\mathrm L^q(\Omega,\R^N)$, $n<q\leq\infty$, and take $0<\beta<\alpha$ with $\beta\leq1-n/q$. With $M,e,\vartheta$ as in that theorem, put
\[
 s=M^{1-\vartheta}e^\vartheta+\|f\|_{\mathrm L^q(\Omega)}.
\]
If $s$ is sufficiently small, $\cE_f$ in \eqref{energy-intro} has a unique minimizer $u\in\mathrm W^{1,2}_g$, and
\[
 \|Du-A\|_{\mathrm C^{0,\beta}(\overline\Omega)}\leq Cs,
 \qquad \cE_f(u+\psi)-\cE_f(u)\geq\tfrac\ell2\|D\psi\|_2^2
 \quad(\psi\in\mathrm W^{1,2}_0).
\]
This includes the natural quadratic growth alternative of Theorem~\ref{global-regularity}.

Indeed, extend $f$ by zero and let $Q=D\Delta^{-1}f$ be the gradient of its componentwise Newtonian potential on $\R^n$, with the sign chosen so that $\operatorname{div}Q=f$. For finite $q>n$, the Calder\'on--Zygmund estimate for the Newtonian potential~\cite[Chapter~II]{Stein} gives $\|DQ\|_q\leq C_q\|f\|_q$. Subtraction of the constant mean of $Q$ on a fixed ball containing $\overline\Omega$ and Morrey's inequality give $\|Q\|_{\mathrm C^{0,\beta}(\overline\Omega)}\leq C\|f\|_q$, including $\beta=1-n/q$. For $q=\infty$ use a finite exponent $q_0>n/(1-\beta)$. With $h,T,R$ as above, replace $h$ in the contraction argument by $h_f=h-TQ$. Then $\|h_f\|_{\mathrm C^{1,\beta}}\leq Cs$ and $\int_\Omega\mathbb A[Dh_f,D\zeta]\dd=-\int_\Omega f\cdot\zeta\dd$. The same map $v\mapsto T(R(Dh_f+Dv))$ gives an extremal $u=Ax+c+h_f+v$ of $\cE_f$. Its Euler--Lagrange equation cancels the term linear in $\psi$ in the energy difference, leaving $\int_\Omega\F_{Du}(D\psi)\dd$. The final comparison in Theorem~\ref{global-regularity}, using \eqref{bounded-base-modulus} under natural quadratic growth, gives the stated gap.

\begin{remark}[Relation to the implicit function theorem]\label{IFT-interpretation}
With one further derivative on $\F$ we can use the implicit function theorem in Banach spaces. Indeed if $\F\in\mathrm C^3$, then $(h,v)\mapsto v-T(R(Dh+Dv))$ is continuously differentiable for $h,v\in\mathrm C^{1,\beta}$ near zero, with $v$ of zero trace. To see this, note that $P\mapsto\F''(A+P)$ is continuous on $\mathrm C^{0,\beta}$. In the line integral for $\F''(A+P(x))-\F''(A+P(y))$ the factors $\F'''$ converge uniformly when $P_j\to P$ in this space, as do the quotients $(P_j(x)-P_j(y))/|x-y|^\beta$ for $x\ne y$. Integration along segments now gives the assertion for $R$. The derivative in $v$ at $(0,0)$ is the identity. There is no loss of derivatives of the unknown, so the more general implicit function theorem of H\"ormander~\cite[Theorem~2.2.2]{Hormander} is unnecessary here.

The distinction between local uniqueness of the solution so obtained and its uniqueness as a minimizer is important. For a class of polyconvex problems in nonlinear elastostatics Zhang~\cite{Zhang91} identifies the solution given by the implicit function theorem with the unique minimizer for small data. He also discusses uniformly strictly quasiconvex integrands, affine boundary values and small loads. See also Valent~\cite[Chapters~II--IV]{Valent} for the local theory of the Dirichlet problem in finite elasticity. In Theorem~\ref{global-regularity} the passage to global minimality rests on the comparison at $A$ in the last step of the proof. The contraction argument allows us to retain the $\mathrm C^2$ hypothesis.
\end{remark}

\subsection{Comparison under an a priori gradient bound}
For $M>0$ and a prescribed trace $g$, put
\[
 \mathcal K_M(g)=\{v\in\mathrm W^{1,\infty}(\Omega,\R^N):
       v-g|_\Omega\in\mathrm W^{1,2}_0(\Omega,\R^N),\ \|Dv\|_\infty\leq M\}.
\]
On this class both the energy and the stress are well defined for every $\mathrm C^2$ integrand. On a Lipschitz domain the maps in $\mathcal K_M(g)$ have Lipschitz representatives. For general $\Omega$ only the indicated Sobolev bound is intended. An extremal is still required to satisfy \eqref{EL} for every test map in $\mathrm W^{1,2}_0$.

\begin{corollary}\label{bounded-comparison}
Suppose $\F\in\mathrm C^2(\M)$ and $\F-\ell|\cdot|^2$ is quasiconvex for some $\ell>0$, with quasiconvexity tested on smooth compactly supported maps. No growth condition is imposed. Fix $M>0$.
\begin{itemize}
\item Let $u\in\mathcal K_M(g)\cap\mathrm C^1(\overline\Omega,\R^N)$, with a prescribed modulus of continuity of $Du$. For every $0<a<\ell$ there is $b\geq0$ such that \eqref{GI} holds for $\varphi=v-u$, $v\in\mathcal K_M(g)$. If $u$ is an extremal and $\|Du-A\|_2$ is sufficiently small for some matrix $A$, then
\begin{equation}\label{bounded-gap}
 \cE_f(v)-\cE_f(u)\geq c\|Dv-Du\|_2^2
             \qquad(v\in\mathcal K_M(g))
\end{equation}
with $c=\ell/2$. The constants and threshold may depend on $\F,M,\Omega$, the prescribed modulus and $a$, and are independent of $A$.
\item Let $|A|<M$ and assume the domain and data hypotheses of Theorem~\ref{global-regularity}, with the bound in \eqref{global-data} denoted by $M_0$. Allow a load $f\in\mathrm L^q$, $q>n$, with $\beta\leq 1-n/q$. If $M_0^{1-\vartheta}e^\vartheta+\|f\|_q$ is sufficiently small, there is an extremal $u\in\mathcal K_M(g)$ satisfying \eqref{bounded-gap} with $c=\ell/2$. It belongs to $\mathrm C^{1,\beta}(\overline\Omega,\R^N)$ and satisfies the estimate on p.~\pageref{forced-smooth-data} with $M_0$ in place of $M$. The threshold may also depend on $M-|A|$.
\end{itemize}
\end{corollary}
\begin{proof}
Choose $\G$ by Theorem~\ref{extqc} with $r=M+1$ and $R=M+2$. Then $\G$ satisfies \eqref{H1}--\eqref{H3} with the same $\ell$. On $\mathcal K_M(g)$ the energies and first variations coincide. In particular
\[
 \G_{Du}(Dv-Du)=\F_{Du}(Dv-Du)\quad\text{a.e.}
\]
In the first case Theorem~\ref{garding} gives the G\aa rding inequality for $\G$. To obtain the gap, observe that the given modulus and smallness of $\|Du-A\|_2$ imply uniform smallness of $Du-A$. Indeed for fixed $r>0$ one has $\inf_{x\in\overline\Omega}|\Omega\cap B_r(x)|>0$ by compactness. Average over these sets, choosing $r$ first by the modulus. The comparison with $\G_A$ in the proof of Theorem~\ref{global-regularity} now gives \eqref{bounded-gap}.

In the second case first solve the modified problem by Theorem~\ref{global-regularity} and its extension to body forces. Reduce the threshold so that the resulting bound for $\|Du-A\|_\infty$ is less than $M-|A|$. The extremal belongs to $\mathcal K_M(g)$, so the equation and the energy comparison on this class transfer to $\F$.
\end{proof}

\begin{remark}[Comparison with one extension]\label{growth-free-uniqueness}
Corollary~\ref{bounded-comparison} gives the G\aa rding inequality from a modulus of continuity of $Du$. If the inequality is given on a slightly larger class, we can dispense with continuity by Proposition~\ref{lipschitz-radii}. More precisely, suppose $u,g\in\mathcal K_M(g)$, $u$ is an extremal, $\cE_f(u)\leq\cE_f(g)$ and \eqref{GI} holds for $\varphi=v-u$ with $v\in\mathcal K_{M+1}(g)$. Then \eqref{bounded-gap} holds for each $0<c<\min\{a,\ell\}$ provided $\|Dg-A\|_2+\mu_1^{-1/2}\|f\|_2$ is sufficiently small. Indeed apply Lemma~\ref{energy-bound} to the modified integrand $\G$ to bound $\|Du-A\|_2$. Now apply the proof of Proposition~\ref{lipschitz-radii} to $\F$, with variation bound $R=\max\{1,2M\}$. The only use of \eqref{GI} is for the corrected variation $v_j-r_j\eta$, and $\|D(u_j+v_j-r_j\eta)\|_\infty\leq M+1$ for large $j$. If \eqref{GI} is known for $\G$ for all Sobolev variations, Theorem~\ref{small-gradient} gives an explicit threshold under exterior density for some $c>0$.
\end{remark}

Under the smooth data assumptions in the second part of Corollary~\ref{bounded-comparison}, any minimizer of the original problem known a priori to belong to $\mathcal K_M(g)$ coincides with the regular extremal. The surgery gives no comparison outside this class, since the ordering of the two integrands there is unspecified.

\smallskip\noindent\textit{Strong polyconvexity at the affine gradient.} In either part of Corollary~\ref{bounded-comparison}, for fixed $A$, suppose that $\F-\ell|\cdot|^2$ has a supporting affine function of the minors at $A$. In other words, there is an affine combination $P$ of minors such that
\[
 H(X):=\F(X)-\ell|X|^2-P(X)\geq0,\qquad H(A)=0.
\]
This holds in particular for a strongly polyconvex integrand with constant $\ell$, by taking a supporting plane to its convex representation after subtracting $\ell|\cdot|^2$. Then, on reducing the smallness threshold, \eqref{bounded-gap} holds for \emph{all} $v\in u+V_\infty$, with $c=\ell/2$. Indeed $H'(A)=0$ and, as $B\to A$,
\[
 H_B(Z)\geq-o(1)|Z|^2\qquad\text{uniformly in }Z .
\]
For $|Z|\leq1$ compare with $H_A(Z)\geq0$ by Taylor's formula and uniform continuity of $H''$ on a compact set. For $|Z|>1$ use $H_B(Z)\geq-H(B)-|H'(B)||Z|$. Both parts of the corollary give uniform smallness of $Du-A$. Take $B=Du$, $Z=Dv-Du$ and integrate, recalling that the shifted integral of $P$ vanishes. No G\aa rding inequality for unrestricted variations is needed here.

\section{Global \texorpdfstring{$\varepsilon$}{epsilon}-regularity and uniqueness for rough boundary data}\label{sec:global-iteration}
The question in this section is how to start an excess decay argument at \emph{every} point of $\Omega$. For an interior ball one measures the excess by the mean square oscillation of $Du$ about its average. In the classical partial regularity theory one assumes that this average is bounded and the excess sufficiently small. One then proves decay of the excess on smaller balls, whence H\"older continuity of the gradient in a neighbourhood of the centre. In the proof by blow-up, a Caccioppoli inequality gives compactness for the rescaled maps and the decay estimate follows from the linear system obtained by freezing at the average gradient. Gmeineder and the second author discuss this argument in the introduction to~\cite{GK19}.

In the development of the theory initiated by Evans~\cite{Ev1}, Fusco and Hutchinson~\cite{FH85} and Giaquinta and Modica~\cite{GM86} treated integrands depending also on the point and the map, with controlled $p$-growth in the gradient for $p\geq2$. Acerbi and Fusco~\cite{AF87} require polynomial growth of the integrand without imposing corresponding growth assumptions on its derivatives. Their later local theorem~\cite[Theorem~2.1]{AF89} uses strong quasiconvexity at the limiting gradient, smoothness near that matrix and convergence of the gradient to it in mean. Fusco and Hutchinson's account~\cite[pp.~60--62]{FH86} explains why comparison with a minimizer of a frozen nonlinear functional does not directly control the gradient difference under rank-one ellipticity. There the difficulty is overcome by combining Ekeland's variational principle with a blow-up argument. The second author and Taheri~\cite{KT03} proved partial regularity for strong local minimizers, including minimizers with respect to perturbations small in $\mathrm W^{1,q}$ for a fixed finite $q\geq p$. In this case one also has to verify that the comparison maps belong to the prescribed neighbourhood. The first author~\cite{CamposQJM} extended the interior partial regularity result for strong local minimizers to integrands $\F(x,u,Du)$ with H\"older dependence on $(x,u)$.

The $\mathbb A$-harmonic approximation method compares an approximate solution of a constant-coefficient elliptic system with an exact solution of $\diver(\mathbb A Dh)=0$. Duzaar and Steffen~\cite{DS02} introduced the approximation lemma in their work on almost minimizing currents. Duzaar and Grotowski~\cite{DG00} applied the method to nonlinear elliptic systems and Duzaar, Gastel and Grotowski~\cite{DGG00} to almost minimizers of quasiconvex integrals. Duzaar and Mingione~\cite{DM04,DM09} developed the method further, in particular by using $p$-harmonic approximation for degenerate problems.

For strongly quasiconvex integrals of linear growth on $\mathrm{BV}$, Gmeineder and the second author~\cite{GK19} obtained a direct estimate of the approximation error by solving an adjoint linear problem with a truncated right-hand side. They developed the method for relaxed minimizers under general $(p,q)$-growth in~\cite[Sections~9 and~10]{GK24}. There the trace-preserving operators control concentration in thin annuli in the Caccioppoli estimate of the gradient by the displacement from an affine map. For $p=1$ the direct comparison is made on balls selected to ensure sufficient regularity of the trace~\cite[Proposition~10.1]{GK24}. The second author, Prosi\'nski and Strong~\cite{KPS} extended the argument to the anisotropic case of mixed smoothness, with derivatives of different orders in different coordinate directions.

In our case the bound on $\F''$ and its uniform continuity allow us to dispense with the bound on the average gradient. This is important even for the Dirichlet integral, as we shall see. To obtain small excess on an initial ball about an arbitrary $x\in\Omega$, we compare the minimizer with a suitable extension of the boundary values on a succession of balls centred at a nearest boundary point. The radius of the initial interior ball is then comparable to $d(x)=\dist(x,\partial\Omega)$. It is this radius that occurs in the weighted Schauder estimates below. For H\"older continuous data of order less than one there is a restriction on how small the radius can be, which we discuss in Section~\ref{sec:holder-smallness}.

\subsection{An explicit approximation estimate}
\begin{lemma}\label{GK-quadratic}
Assume \eqref{H1}--\eqref{H2} and, in addition, that $\F''$ is globally Lipschitz with constant $\Lambda$. Let $u\in \mathrm{W}^{1,2}(B_R,\R^N)$ be an unforced extremal, fix $A\in\M$, and let $h\in u+\mathrm{W}^{1,2}_0(B_R,\R^N)$ solve
\[
 \diver(\F''(A)Dh)=0.
\]
For $1<q<n/(n-1)$ there is $C=C(n,N,L,\ell,\Lambda,q)$ such that, if $E=\fint_{B_R}|Du-A|^2\dd\leq1$, then
\begin{equation}\label{GK-L2-error}
 \fint_{B_R}\left|\frac{u-h}{R}\right|^2\dd\leq CE^q.
\end{equation}
Only extremality is used in this estimate. A local Lipschitz bound for $\F''$ on $\{|P-A|\leq1\}$ is sufficient, with the corresponding dependence of $C$.
\end{lemma}
\begin{proof}
Rescale to $B=B_1$ and write $\mathbb A=\F''(A)$, $\Psi=u-h$. Taylor's formula and the bounded Hessian give
\[
 |\F'(A+P)-\F'(A)-\mathbb A P|\leq C|P|^2.
\]
For $|P|\leq1$ use the Lipschitz bound on $\F''$ and for $|P|>1$ use \eqref{H1}. Subtracting the linear equation from the Euler--Lagrange equation therefore gives
\begin{equation}\label{GK-residual}
 \left|\int_B\mathbb A[D\Psi,D\varphi]\dd\right|
 \leq CE\norm{D\varphi}_\infty
\end{equation}
for $\varphi\in\mathrm W^{1,\infty}_0(B,\R^N)$. Put $p=q/(q-1)>n$ and $T(z)=z/\max\{1,|z|\}$. Solve
\[
 -\diver(\mathbb A D\varphi)=T(\Psi),\qquad
 \varphi\in \mathrm{W}^{1,2}_0(B,\R^N).
\]
The $\mathrm W^{2,p}$ estimate for the Dirichlet problem~\cite{ADN64} and Sobolev embedding yield
\[
 \norm{D\varphi}_\infty\leq C\norm{T(\Psi)}_{\mathrm{L}^p(B)}
 \leq C J^{1/p},\qquad
 J=\int_B\min\{|\Psi|^2,|\Psi|\}\dd.
\]
Here $p>n\geq2$, so $|T(z)|^p\leq\min\{|z|^2,|z|\}$. Testing the adjoint equation with $\Psi$ and using \eqref{GK-residual} gives $J\leq CEJ^{1/p}$, hence $J\leq CE^q$. Here we used the symmetry of $\mathbb A$ and $\varphi\in\mathrm W^{1,\infty}_0(B,\R^N)$.

Testing the equation for $h$ with $\Psi$ and subtracting the constant $A$ from $Dh$ gives, by \eqref{linear-coercivity}, $\norm{D\Psi}_2\leq CE^{1/2}$. For $n>2$, Sobolev's inequality implies
\[
 \int_{\{|\Psi|>1\}}|\Psi|^2\dd
 \leq\int_B|\Psi|^{2n/(n-2)}\dd
 \leq CE^{n/(n-2)}\leq CE^q.
\]
For $n=2$ use the $\mathrm{L}^4$ Sobolev bound and $q<2$. On $\{|\Psi|\leq1\}$ the square is bounded by the integrand of $J$. This proves \eqref{GK-L2-error} after scaling back.
\end{proof}

For the use of the adjoint problem with truncated right-hand side we follow~\cite{GK19}. In the setting of mixed smoothness, the second author, Prosi\'nski and Strong~\cite[Proposition~5.3]{KPS} estimate the error in the lower order derivatives in terms of the excess. Here the Lipschitz assumption on $\F''$ gives the explicit power in \eqref{GK-L2-error}.

Irving~\cite[Lemmas~2.1 and~2.4]{Irving} combines direct harmonic approximation with a Caccioppoli inequality for weak extremals whose gradients have small mean oscillation. We shall deduce small mean oscillation for minimizers from a condition on the data.

For an unforced minimizer and $B_r(x)\Subset\Omega$ define the gradient excess by
\begin{equation}\label{def:excess}
 \Phi(x,r)=\fint_{B_r(x)}|Du-(Du)_{B_r(x)}|^2\dd.
\end{equation}
Take $A=(Du)_{B_R(x)}$ in Lemma~\ref{GK-quadratic}, retaining the Lipschitz Hessian hypothesis for the moment. Combining \eqref{GK-L2-error} with the Caccioppoli inequality \eqref{caccioppoli-estimate} and the affine Taylor approximation to $h$ gives
\begin{equation}\label{GK-decay}
 \Phi(x,\theta R)
 \leq C\left(\theta^2+\theta^{-n-2}\Phi(x,R)^{q-1}\right)\Phi(x,R),
 \quad 0<\theta<1/4,
\end{equation}
provided $\Phi(x,R)\leq1$. Indeed, use the affine map $h(x)+Dh(x)(\,\cdot-x)$ in Caccioppoli on $B_{2\theta R}(x)$, and split its displacement from $u$ into $u-h$ and the Taylor remainder of $h$. The interior linear estimate $R\|D^2h\|_{\mathrm L^\infty(B_{R/2}(x))}\leq C\Phi(x,R)^{1/2}$ bounds the latter contribution by $C\theta^2\Phi(x,R)$. Restricting \eqref{GK-L2-error} contributes $C\theta^{-n-2}\Phi(x,R)^q$.

For any $0<\beta<1$, first choose $\theta$ with $C\theta^2\leq\tfrac12\theta^{2\beta}$ and then choose
\[
 \varepsilon_*\leq c\theta^{(n+2+2\beta)/(q-1)}.
\]
For $\Phi(x,R)<\varepsilon_*$, iteration gives $\Phi(x,r)\leq C(r/R)^{2\beta}\Phi(x,R)$ for $0<r\leq R$, by volume comparison between successive radii. For $y\in B_{R/2}(x)$ we can start at $B_{R/2}(y)$, on decreasing $\varepsilon_*$ by a dimensional factor. Summing the changes of gradient averages over concentric balls bounds $|Du(y)-A|$ at Lebesgue points. The Campanato--Meyers characterization~\cite{Giusti}, according to which mean square oscillation bounded by $Cr^{2\beta}$ on balls of radius $r$ gives a $\beta$-H\"older continuous representative, now yields, for any $A\in\M$,
\begin{equation}\label{interior-epsilon-bound}
 \begin{gathered}
 \fint_{B_R}|Du-A|^2\dd<\varepsilon_*\quad\Longrightarrow\\
 \norm{Du-A}_{\mathrm{L}^\infty(B_{R/2})}
 +R^\beta[Du]_{\mathrm{C}^{0,\beta}(B_{R/2})}
 \leq C\left(\fint_{B_R}|Du-A|^2\dd\right)^{1/2}.
 \end{gathered}
\end{equation}
For later use we give also the argument under \eqref{H1}--\eqref{H3} alone. Take $G$ affine of slope $(Du)_{B_R(x)}$ in \eqref{reverse-holder} and let $h$ be the harmonic replacement of $u-G$ on $B_{R/2}(x)$ for the tensor $\F''(DG)$. Lemma~\ref{harmonic-comparison} gives
\[
 \fint_{B_{R/2}(x)} |D(u-G-h)|^2\dd\le C\omega_p(C\Phi(x,R))\Phi(x,R).
\]
Subtract $DG+Dh(x)$ on $B_{\theta R}(x)$. By the interior estimate for $h$, \eqref{GK-decay} holds with $\theta^{-n}\omega_p(C\Phi(x,R))$ in place of $\theta^{-n-2}\Phi(x,R)^{q-1}$. Since $\omega_p(0+)=0$, we obtain \eqref{interior-epsilon-bound} as before, now with a threshold depending on $\omega$.

\subsection{Boundary excess decay and the geometric lemmas}\label{sec:boundary-excess}
At the boundary we may vary the normal derivative of a given extension of the trace without changing its boundary values. The corresponding affine correction on a half-ball is used in the boundary iterations of Kronz~\cite{Kronz}, Beck~\cite[Proposition~5.1]{Be} and the first author~\cite[Propositions~5.11--5.12]{CamposJFA}. The last two papers also treat integrands depending explicitly on $x$ and require differentiable boundary data with a controlled modulus of continuity of the derivative. For instance, passing from $u$ to $u-g$ in~\cite[proof of Proposition~5.11]{CamposJFA} introduces the integrand $\F(x,Z+Dg(x))$, whose continuity in $x$ enters the comparison. For integrands depending only on the gradient the error due to the extension occurs separately in Lemma~\ref{harmonic-comparison}. We first make this explicit on a half-ball.

Write $B_r^+=B_r(0)\cap\{x_n>0\}$ and $\Gamma_r=B_r(0)\cap\{x_n=0\}$. If $u=G$ on $\Gamma_R$, put $w=u-G$ and
\begin{equation}\label{boundary-excess-data}
 \begin{split}
 \mathcal E_\partial(r)&=\inf_{\xi\in\R^N}
       \fint_{B_r^+}|Dw-\xi\otimes e_n|^2\dd,
       \qquad \xi_r=(D_nw)_{B_r^+},\\
 \mathcal D_p(r;A)&=\left(\fint_{B_r^+}|DG-A|^p\dd\right)^{2/p},
       \qquad A\in\M.
 \end{split}
\end{equation}
Here $D_nw=\partial_{x_n}w$ and $2<p<p_*$, where $p_*>2$ is an exponent for which the boundary reverse H\"older estimate \eqref{reverse-holder} holds. The structural data in what follows are $n,N,\ell,L$ and $\omega$.

\begin{proposition}[The boundary one-step estimate]\label{boundary-one-step}
Assume \eqref{H1}--\eqref{H3}. Let $u\in\mathrm W^{1,2}(B_R^+,\R^N)$ minimize the unforced integral against variations in $\mathrm W^{1,2}_0(B_R^+,\R^N)$, and let $G\in\mathrm{W}^{1,p}(B_R^+,\R^N)$ have the same trace as $u$ on $\Gamma_R$. There are a constant $C$ and a nondecreasing function $\mu$, with $\mu(t)\to0$ as $t\downarrow0$, depending only on the structural data and $p$, such that
\begin{equation}\label{boundary-discrete-decay}
 \mathcal E_\partial(\theta R)
 \leq C\bigl(\theta^2+\theta^{-n}\mu(\mathcal E_\partial(R))\bigr)
                  \mathcal E_\partial(R)
       +C\theta^{-n}\mathcal D_p(R;A),
 \qquad 0<\theta<1/8.
\end{equation}
This holds for every $A\in\M$. One may take
$\mu(t)=\omega_p(c t)$ with a structural constant $c$, enlarging $C$ if necessary.
\end{proposition}
\begin{proof}
Set $\xi=\xi_R$, $z=w-\xi x_n$ and $\mathbb A=\F''(A+\xi\otimes e_n)$. The minimizing choice of $\xi$ is precisely Lemma~\ref{projection} with $v=e_n$. Both $z$ and its $\mathbb A$-harmonic replacement $h$ in $B_{R/2}^+$ have zero trace on $\Gamma_{R/2}$. On the remaining boundary give $h$ the trace of $z$.

Apply Lemma~\ref{caccioppoli} to the lift $G+\xi x_n$, freezing at $A+\xi\otimes e_n$. The lift error is still $DG-A$, and
\[
 \left(\fint_{B_{R/2}^+}|Dz|^p\dd\right)^{2/p}
 \leq C\bigl(\mathcal E_\partial(R)+\mathcal D_p(R;A)\bigr).
\]
The boundary Poincar\'e--Sobolev step here uses the zero extension and Lemma~\ref{exterior-density}, as explained in \eqref{boundary-zero-extension-Poincare}. The half-ball has exterior fraction $1/2$. Lemma~\ref{harmonic-comparison}, applied on $B_{R/2}^+$, now gives
\begin{equation}\label{boundary-gradient-comparison}
 \fint_{B_{R/2}^+}|D(z-h)|^2\dd
 \leq C\mu(\mathcal E_\partial(R))\mathcal E_\partial(R)
       +C\mathcal D_p(R;A).
\end{equation}
Indeed, if $\mathcal D_p(R;A)\leq\mathcal E_\partial(R)$, monotonicity of $\omega_p$ bounds both modulus terms by $\omega_p(c\mathcal E_\partial(R))$. In the opposite case all terms are bounded by $C\mathcal D_p(R;A)$.

Testing the equation for $h$ with $h-z\in\mathrm{W}^{1,2}_0(B_{R/2}^+,\R^N)$ yields
$\fint_{B_{R/2}^+}|Dh|^2\dd\leq C\mathcal E_\partial(R)$.
The local boundary estimates for constant coefficients~\cite[Section~5.4]{GiaquintaMartinazzi} and $h=0$ on the flat boundary give $Dh(0)=\zeta\otimes e_n$ for some $\zeta\in\R^N$ and
\[
 \fint_{B_{\theta R}^+}|Dh-\zeta\otimes e_n|^2\dd
 \leq C\theta^2\mathcal E_\partial(R).
\]
Use $\xi+\zeta$ as a competitor in the projection defining
$\mathcal E_\partial(\theta R)$, and restrict \eqref{boundary-gradient-comparison} to $B_{\theta R}^+$. The volume ratio costs $C\theta^{-n}$ and proves \eqref{boundary-discrete-decay}.
\end{proof}

\smallskip\noindent\textit{Iteration for differentiable data and passage to interior balls.}
Suppose $G\in\mathrm{C}^{1,\gamma}(\overline{B_R^+},\R^N)$, $0<\gamma<1$, and take $A=DG(0)$. With $K=[DG]_{\mathrm{C}^{0,\gamma}}$ one has $\mathcal D_p(r;A)\leq K^2r^{2\gamma}$. For each $0<\beta\leq\gamma$, choosing $\theta$ and then the initial smallness threshold gives
\begin{equation}\label{boundary-iterated-decay}
 \mathcal E_\partial(r)
 \leq C_{\beta,\gamma}(r/R)^{2\beta}
       \bigl(\mathcal E_\partial(R)+K^2R^{2\gamma}\bigr),
 \qquad 0<r\leq R,
\end{equation}
provided the expression in parentheses is sufficiently small. To verify this, choose
$C\theta^2\leq\frac14\theta^{2\beta}$ and then
$C\theta^{-n}\mu(\varepsilon)\leq\frac14\theta^{2\beta}$. The resulting recurrence has contraction factor $\frac12\theta^{2\beta}$ and forcing $C\theta^{-n}K^2R^{2\gamma}\theta^{2j\gamma}$. Divide by $\theta^{2(j+1)\beta}$ and sum the resulting geometric series, whose ratio is $1/2$. This gives \eqref{boundary-iterated-decay} at the successive radii and, on decreasing the initial threshold, keeps the excess below $\varepsilon$ at every step. Between successive radii use the minimizing property of $\xi_r$ and volume comparison. Moreover,
\[
 |\xi_{\theta r}-\xi_r|
 \leq\theta^{-n/2}\mathcal E_\partial(r)^{1/2},
\]
so the normal corrections converge.

For $y\in B_{R/4}^+$ at height $t$, one has $B_{t/2}(y)\subset B_{2t}^+((y',0))$. At the point $(y',0)$ we can start the iteration at radius $R/2$, using the correction $\xi_R$ there to bound the initial excess. Restriction to $B_{t/2}(y)$, \eqref{flat-boundary-projection} and the oscillation bound for $DG$ give an upper bound for $\Phi(y,t/2)$ by a constant times the right-hand side of \eqref{boundary-iterated-decay} with $r=t$. Thus \eqref{interior-epsilon-bound} applies on this ball.

On a curved boundary the direction of the normal varies. Formula~\eqref{curved-interior-transfer} records the resulting error. Below we carry out the comparison directly on $B_r(x_0)\cap\Omega$ using the signed distance as a defining function. This avoids changing the independent variables in the integrand.

\smallskip\noindent\textit{The same calculation with a rough weighted lift.}
For $1/2<b<1$, take $G=a+Q$, where $a$ is affine and $Q$ is the extension of $g-a$ in Proposition~\ref{holder-weighted-extension}. In a flat chart we have
\[
 \mathcal D_p(r;A)\leq C H^2r^{2b-2},
 \qquad H=\norm{g-a}_{\mathrm{C}^b},\quad A=Da,\quad
 2<p<\min\{p_*,(1-b)^{-1}\}.
\]
Indeed $|DG-A|\leq CHx_n^{b-1}$ and $p(1-b)<1$. Fix $0<\alpha<b$ and put
$\Psi_\alpha(r)=r^{2-2\alpha}\mathcal E_\partial(r)$. Multiplication of \eqref{boundary-discrete-decay} by $(\theta r)^{2-2\alpha}$ gives the recurrence
\begin{equation}\label{rough-boundary-discrete-decay}
 \begin{split}
 \Psi_\alpha(\theta r)
 \leq{}&C\theta^{2-2\alpha}
   \bigl(\theta^2+\theta^{-n}
       \mu(r^{2\alpha-2}\Psi_\alpha(r))\bigr)\Psi_\alpha(r)\\
 &+C\theta^{2-2\alpha-n}H^2r^{2(b-\alpha)}.
 \end{split}
\end{equation}
The last term tends to zero with $r$. The argument of $\mu$, however, is precisely $\mathcal E_\partial(r)$, and smallness of $\Psi_\alpha(r)$ gives no uniform control of this quantity. In Theorem~\ref{rough-natural-core} we keep the unweighted energy small down to a distance of order $H^{1/(1-b)}$ from the boundary. Theorem~\ref{rough-natural-core-sharp} shows why one cannot in general go further.

For comparison, Duzaar, Grotowski and Kronz~\cite[Lemma 4.1 and Theorem 4.2]{DGK04} establish a boundary comparison and an iteration for lower-order H\"older regularity with a $\mathrm{W}^{1,s}$ lift, $s>n$, for integrands of the form $(\mathbb A(x,u)Du\mathbin{\cdot}Du)^{p/2}$. In their comparison one freezes $(x,u)$ and can therefore exploit small oscillations of $u$. In our case the tensor $\F''(A)$ is obtained by freezing the gradient. We need small oscillations of $Du$ at the scale of comparison.

\subsection{Global \texorpdfstring{$\varepsilon$}{epsilon}-regularity for boundary data of order one}\label{sec:critical-trace}
What is needed of the boundary values in order to continue the iteration indefinitely? For a small continuous perturbation of affine data we ask that on each boundary ball of radius $r$ the perturbation can be approximated by an affine map with an error small compared with $r$. The affine map may change from ball to ball. The changes in the normal correction are bounded at each step, but need not be summable. This accounts for the logarithm in \eqref{critical-affine-estimate}.

Let $\Omega$ be smooth and bounded. Fix finitely many smooth boundary charts, slightly shrunk so that they still cover $\partial\Omega$. For $h\in\mathrm C(\partial\Omega,\R^N)$ write also $h$ for its expression in a chart. Denote by $H$ the sum of $\|h\|_\infty$ and the supremum of
\begin{equation}\label{critical-affine-trace}
 \frac1r\inf_{P}\|h-P\|_{\mathrm L^\infty(B'_r)}
\end{equation}
over balls $B'_r\subset\R^{n-1}$ contained in these coordinate patches. The infimum is over affine maps $P\colon\R^{n-1}\to\R^N$. Finiteness of $H$ defines the Zygmund space of order one, in its formulation by affine approximation. For a Lipschitz trace one may take $P$ constant, whence $H\le C\|h\|_{\mathrm C^{0,1}(\partial\Omega)}$.

The connection with bounded mean oscillation is classical. For a field $V\in\mathrm L^1(\Omega)$ put
\[
 [V]_{\mathrm{BMO}(\Omega)}
 =\sup_{U}\fint_U|V-(V)_U|\dd,\qquad U=B_r(x)\cap\Omega,\quad x\in\overline\Omega,\quad r>0.
\]
Finiteness of this seminorm defines $\mathrm{BMO}(\Omega)$. We write $v\in\mathrm W^1\mathrm{BMO}(\Omega)$ if $v\in\mathrm W^{1,1}(\Omega)$ and $Dv\in\mathrm{BMO}(\Omega)$. On a hyperplane Strichartz~\cite{Strichartz81} identifies the homogeneous Zygmund space of order one with the traces of $I_1(\mathrm{BMO})(\R^n)$, the homogeneous space of maps whose distributional gradient has bounded mean oscillation~\cite{Strichartz80}, modulo affine functions. The Gaussian, or heat, extension used by Strichartz~\cite{Strichartz81} gives a right inverse of the trace. In flat coordinates it is
\[
 Eh(x',t)=\bigl(e^{t^2\Delta_{x'}}h\bigr)(x').
\]
Here $\Delta_{x'}$ is the tangential Laplacian, so that at height $t$ the heat flow is evaluated at time $t^2$. We give the estimates needed here directly in boundary coordinates.

\begin{theorem}[Global $\varepsilon$-regularity for data of order one]\label{critical-affine-global}
Assume \eqref{H1}--\eqref{H3} and fix $0<\beta<1$. Let $u$ be a global minimizer of the unforced integral with trace $a+h$, where $a(x)=Ax+c$. There are $C$ and $\varepsilon>0$, depending on the structural bounds, $\Omega$ and $\beta$, such that $H\leq\varepsilon$ implies $u\in\mathrm C^{1,\beta}_{\loc}(\Omega)$ and
\begin{equation}\label{critical-affine-estimate}
 \begin{split}
 |Du(x)-A|&\leq CH\bigl(1+\log(D/d(x))\bigr),\\
 d(x)^\beta[Du]_{\mathrm C^{0,\beta}(B_{d(x)/2}(x))}&\leq CH ,
 \qquad D=1+\operatorname{diam}\Omega .
 \end{split}
\end{equation}
In particular $\|u-a\|_{\mathrm X_{\alpha,\beta}}\leq C_\alpha H$ for every $0<\alpha<1$, with the norm in \eqref{holder-weighted-norm} on p.~\pageref{holder-weighted-norm}. The constants are independent of $A$.
\end{theorem}
\begin{proof}
We first construct a trace-preserving lift $G$ of $h$. Write $U_r=\Omega\cap B_r(x_0)$ for $x_0\in\partial\Omega$. For all sufficiently small $r>0$ and any fixed finite $p\geq2$, the lift satisfies
\begin{equation}\label{critical-bmo-lift}
 \|DG\|_2\leq CH,\qquad
 \left(\fint_{U_r}|DG-(DG)_{U_r}|^p\dd\right)^{1/p}\leq C_p H,
 \qquad |(DG)_{U_r}|\leq CH(1+\log(D/r)).
\end{equation}
To see this, use inward normal coordinates $(y',t)$ in each chart and extend the coordinate trace by convolution in $y'$ with an even smooth probability kernel of radius $t$. Compare the convolution extension in~\cite[Section~2]{CKPdN21}. As with the first-order averaged Taylor polynomials in~\cite[Lemma~4.1]{GK24}, the property needed here is reproduction of affine functions. In the present coordinates the convolution preserves affine functions of $y'$. Before piecing the local extensions together, observe that each second derivative in $(y',t)$ annihilates affine functions and its kernel has $\mathrm L^1$ norm at most $C/t^2$. Subtracting an affine approximant on $B'_t(y')$ gives $|D^2G|\leq CH/t$ in these coordinates. At a fixed positive height first derivatives are bounded by $C\|h\|_\infty$, so integration in $t$ gives $|DG|\leq CH(1+\log(D/t))$. A smooth partition subordinate to smaller charts and a cutoff at a fixed height yield a global lift. The derivatives of the partition and of the coordinate changes add at most $CH(1+\log(D/t))$ to the second derivative estimate, which is absorbed by $CH/t$. 

For $x\in U_r$, first follow the inward normal to depth $r$, then join the resulting point to a fixed point $x_*$ above $x_0$ by a path of length $Cr$ staying at comparable depth. Integration gives
$|DG(x)-DG(x_*)|\leq CH(1+|\log(d(x)/r)|)$.
The $p$th power of the logarithm has bounded average on $U_r$, since $|U_r\cap\{d<s\}|\le Cr^{n-1}s$ for $0<s<r$. This proves \eqref{critical-bmo-lift}. For Lipschitz data one could use a Lipschitz extension. The point of \eqref{critical-bmo-lift} is that the gradient of the extension itself need not be bounded.

Fix $x_0\in\partial\Omega$. Take $\Phi$ to be signed distance, positive in $\Omega$, in a fixed metric neighbourhood of $\partial\Omega$. Then $\Phi=0$ on the boundary, $|D\Phi|=1$, and $|D\Phi-D\Phi(x_0)|\leq Cr$ on $U_r$ for every sufficiently small $r$. Write $\nu=D\Phi(x_0)$ for the inward unit normal. This single choice of $\Phi$ works for all boundary centres. With $w=u-a-G$, set
\[
 E(r)=\min_{\xi\in\R^N}\fint_{U_r}|Dw-\xi\otimes D\Phi|^2\dd ,
\]
and denote the minimizer by $\xi_r$. This is the normal projection from Lemma~\ref{projection}. Set $z=w-\xi_r\Phi$ and $B=A+(DG)_{U_r}+\xi_r\otimes\nu$. The lift $a+G+\xi_r\Phi$ differs in gradient from $B$ by at most
\[
 D_r=C_p H+Cr|\xi_r|
\]
in the averaged $\mathrm L^p(U_r)$ norm. Lemma~\ref{exterior-density} provides the zero-extension estimate \eqref{boundary-zero-extension-Poincare} on these caps. Here we have fixed an admissible $p>2$ in \eqref{reverse-holder}. That estimate gives $(\fint_{U_{r/2}}|Dz|^p\dd)^{2/p}\leq C(E(r)+D_r^2)$. Take the $\F''(B)$-harmonic replacement $h_0$ of $z$ on $U_{r/2}$ with its full trace. Applying Lemma~\ref{harmonic-comparison} and separating the cases $D_r^2\leq E(r)$ and $D_r^2>E(r)$ gives
\[
 \fint_{U_{r/2}} |D(z-h_0)|^2\dd\leq C\mu(E(r))E(r)+CD_r^2,
 \qquad \fint_{U_{r/2}}|Dh_0|^2\dd\leq C E(r).
\]
Here $\mu(s)\to0$ as $s\downarrow0$, uniformly in $B$ by \eqref{H3}. The second bound follows by testing the equation for $h_0$ with $h_0-z$. Since $h_0=0$ on $\partial\Omega\cap B_{r/2}(x_0)$, we have $Dh_0(x_0)=\zeta\otimes\nu$. Moreover,
\[
 \sup_{U_{r/4}}\bigl(|Dh_0|+r|D^2h_0|\bigr)\le C E(r)^{1/2}.
\]
Indeed, rescale to unit size and apply the local estimates for the homogeneous Dirichlet problem away from the spherical part of the boundary~\cite{ADN64,GiaquintaMartinazzi}. Equivalently, on flattening the smooth boundary, tangential difference quotients give the higher tangential derivatives in $\mathrm W^{1,2}$ on smaller half-balls. The equation gives the remaining derivatives since the coefficient of the second normal derivative is invertible by \eqref{LH}. Sobolev embedding gives the displayed bound. The rescaled charts have uniform bounds of every fixed order.
Joining $x_0$ to points of $U_{\theta r}$ by paths of length at most $C\theta r$ in $\overline U_{r/4}$, we obtain $|\zeta|\le CE(r)^{1/2}$ and $|Dh_0-\zeta\otimes D\Phi|\le C(\theta+r)E(r)^{1/2}$ on $U_{\theta r}$ for $0<\theta<1/8$. Using $\xi_r+\zeta$ as a competitor at $\theta r$ gives
\begin{equation}\label{critical-affine-step}
 E(\theta r)\leq C\bigl(\theta^2+r^2+\theta^{-n}\mu(E(r))\bigr)E(r)
       +C\theta^{-n}(H^2+r^2|\xi_r|^2).
\end{equation}
The change of projection satisfies
$|\xi_{\theta r}-\xi_r|\leq C\theta^{-n/2}E(r)^{1/2}$ by the projection formula on $U_{\theta r}$, the volume ratio of the two caps, and $|D\Phi|\geq1/2$.

Choose $\theta=2^{-m_0}$, $m_0$ a positive integer, so small that $C\theta^2\leq1/8$ and write $r_j=r_0\theta^j$. Lemma~\ref{energy-bound} with the comparison map $a+G$ gives $\|Du-A\|_2\leq CH$ and hence $E(r_0)^{1/2}+|\xi_{r_0}|\leq C r_0^{-n/2}H$. We claim $E(r_j)^{1/2}\leq KH$ for every $j$, with fixed $K$. If this holds through $j$, the change of projection gives $|\xi_{r_j}|\leq C_\theta KH(1+j)$ once $K\geq C r_0^{-n/2}$.

Choose $r_0$ first so small that the term with $r_j^2|\xi_{r_j}|^2$ in \eqref{critical-affine-step} is bounded by $K^2H^2/8$ for every $j$. This uses $\sup_j\theta^{2j}(1+j)^2<\infty$ and is independent of $K$. Decrease $r_0$ also to make $Cr_0^2\leq1/8$. Next choose $K\geq C r_0^{-n/2}$ large enough that $C\theta^{-n}H^2\leq K^2H^2/8$, and finally take $H$ so small that $C\theta^{-n}\mu(K^2 H^2)\leq1/8$. Induction proves the claim. Volume comparison and the projection formula give the same bounds at intermediate radii.

On $U_r$ it follows that $Du$ has averaged squared distance at most $CH^2$ from $B$, and $|B-A|\leq CH(1+\log(D/r))$. Here the extra error $Cr|\xi_r|$ is bounded by $CH$ and \eqref{critical-bmo-lift} controls the lift. Take $r$ comparable to $d(x)$ at a nearest boundary point so that $B_{d(x)}(x)\subset U_r$. The interior small-excess estimate \eqref{interior-epsilon-bound}, applied on $B_s(x)$ as $s\uparrow d(x)$, proves \eqref{critical-affine-estimate} for small $d(x)$ after reducing $\varepsilon$. For larger distances the same averages are bounded by $CH^2$ by the global energy comparison.

Integration of the gradient estimate along inward normals and along paths at depth comparable to the separation extends $u-a$ continuously to its trace. Its modulus is bounded by $CHs(1+\log(D/s))$ for separation $s$ in a single chart. Indeed the lift has this same trace modulus by its gradient estimate and convolution construction, and the normal integral from the boundary to depth $s$ is bounded by this expression. For two points at distance $s$ with the first at depth greater than $2s$, integrate on their segment. On the compact interior the gradient estimate and $\|u-a\|_2\le CH$ by Poincar\'e's inequality bound $\|u-a\|_\infty$ by $CH$. This also handles larger separations. Since $s^{1-\alpha}(1+\log(D/s))$ is bounded, the weighted conclusion follows.
\end{proof}

\subsection{The weighted Schauder endpoint and boundary continuity}
\begin{corollary}[Weighted Schauder estimates and bounded mean oscillation]\label{critical-gh-bmo}
Under the assumptions of Theorem~\ref{critical-affine-global}, let $V=Du-A$. Then
\begin{equation}\label{critical-whole-domain-gh}
 \|u-a\|_{\mathrm H_{1+\beta}^{(-1)}(\Omega)}
 +\|V\|_{\mathrm H_{\beta}^{(0)}(\Omega)}+[V]_{\mathrm{BMO}(\Omega)}\leq CH .
\end{equation}
The two Schauder norms are those of Gilbarg and H\"ormander~\cite[(2.1)]{GH}. They are respectively the suprema over $t>0$ with $\Omega_t\ne\varnothing$ of $t^\beta\|u-a\|_{\mathrm C^{1,\beta}(\Omega_t)}$ and $t^\beta\|V\|_{\mathrm C^{0,\beta}(\Omega_t)}$, where $\Omega_t=\{x\in\Omega:d(x)>t\}$. The example following Lemma~2.1 of~\cite{GH} explains the difficulty in passing from these weighted bounds at integer boundary order to an unweighted boundary norm.
\end{corollary}
\begin{proof}
For a relative ball of radius $r\leq d(x)/2$, \eqref{critical-affine-estimate} bounds the mean oscillation of $V$ by $CH$. When $d(x)<2r$, the relative ball lies in a boundary cap of radius $3r$ about a closest boundary point. The proof of Theorem~\ref{critical-affine-global} bounds the mean squared oscillation of $Du$ on that cap by $CH^2$. The volume ratio is bounded by smoothness of $\Omega$. Radii beyond the chart scale are covered by $\|V\|_2\leq CH$. This gives the asserted relative-ball seminorm.

Take $x,y\in\Omega_t$ and put $R=|x-y|$. For $R<t/4$, \eqref{critical-affine-estimate} gives $|V(x)-V(y)|\leq CH(R/t)^\beta$. For $R\geq t/4$, begin with balls of radius $t/8$ at $x$ and $y$. The same local estimate bounds the difference between each point value and its ball average by $CH$. Double the radii of the relative balls until they lie between $R$ and $2R$. Consecutive averages differ by at most $CH$ by the mean oscillation estimate and doubling of the volumes. A common relative ball of radius $4R$ compares the two final averages with the same bound. Thus
\[
 |V(x)-V(y)|\leq CH(1+\log(8R/t))\leq C_\beta H(R/t)^\beta .
\]
The pointwise logarithmic bound in \eqref{critical-affine-estimate} controls $t^\beta\|V\|_{\mathrm L^\infty(\Omega_t)}$, and $\|u-a\|_\infty\leq CH$ by Theorem~\ref{critical-affine-global}. These are exactly the remaining terms in \eqref{critical-whole-domain-gh}.
\end{proof}

The order of the trace assumption also follows directly from bounded mean oscillation of a gradient. Let $v\in\mathrm W^1\mathrm{BMO}(\Omega)$ and set $K=\|Dv\|_{\mathrm L^1(\Omega)}+[Dv]_{\mathrm{BMO}(\Omega)}$, with the relative-ball convention above. Choose a smooth boundary chart $x=\Psi(y)$ and a half-ball $B_r^+$ based on its flat boundary. A physical boundary cap $U$ of radius $Cr$ contains its image and has comparable volume. Write $M=(Dv)_U$. Jones's extension theorem~\cite{Jones80} applied to $Dv$, followed by the John--Nirenberg inequality~\cite[Section~6.3]{GiaquintaMartinazzi} on the containing ball and volume comparison, gives $(\fint_U|Dv-M|^p\dd)^{1/p}\leq C_p K$ for fixed $p>n$. Comparing averages on doubling caps up to the chart scale gives $|M|\leq CK(1+\log(D/r))$.

Subtract from $v\circ\Psi$ an affine function with gradient $M D\Psi(y_0)$, where $y_0$ is the centre of the base. The normalized $\mathrm L^p$ norm of the remaining gradient is at most $C_pK+Cr|M|\leq C_p K$. Morrey's inequality on the half-ball therefore bounds the oscillation of the remainder, including its trace, by $CKr$. Adjusting the affine constant gives precisely the approximation bound in \eqref{critical-affine-trace}. This local argument also gives a continuous trace representative. Subtracting $(v)_\Omega$ and using Poincar\'e's inequality at a fixed scale controls the supremum of the normalized trace by $CK$.

A field belongs to $\mathrm{VMO}(\Omega)$ if it has bounded mean oscillation and the supremum of its mean oscillations over relative balls of radius at most $r$ tends to zero as $r\downarrow0$.
\begin{corollary}[Vanishing oscillation and boundary regularity of the gradient]\label{critical-Dini-global}
Under the hypotheses of Theorem~\ref{critical-affine-global}, let $e_j$ be the supremum of \eqref{critical-affine-trace} over the boundary coordinate balls of radii $2^{-j-1}r_0<r\leq 2^{-j}r_0$, $j\geq0$, for a fixed sufficiently small chart radius $r_0$. If $e_j\to0$, then $Du\in\mathrm{VMO}(\Omega)$, with mean oscillations taken on relative balls. If $\sum_{j\geq0}e_j<\infty$, then $u\in\mathrm C^1(\overline\Omega)$. In particular, a continuously differentiable trace perturbation gives the first conclusion. It gives the second if its tangential derivative has a Dini modulus $m$, meaning $\int_0^{r_0}m(t)\,\mathrm dt/t<\infty$. If the trace is of class $\mathrm C^{1,\gamma}$, $0<\gamma<1$, then $u\in\mathrm C^{1,\gamma}(\overline\Omega,\R^N)$. In each assertion only $H$ in Theorem~\ref{critical-affine-global} must be small.
\end{corollary}
\begin{proof}
Put $R_j=2^{-j}r_0$. On a strip $R_{j+1}<d\leq R_j$, the affine cancellation in the proof of \eqref{critical-bmo-lift} gives
\[
 |D^2G|\leq C R_j^{-1}b_j,\qquad
 b_j=\max_{|i-j|\leq c}e_i+CH R_j(1+j).
\]
Here $c$ is fixed, and we put $e_i=H$ for $i<0$. The finite enlargement accounts for the chart constants. The last term accounts for the partition and coordinate changes by the gradient bound for the lift. The sequence $b_j$ tends to zero or is summable under the corresponding assumption on $e_j$.

In $U_{R_j}$ compare $DG$ with its value at a point at height comparable to $R_j$ above the centre. Join the points at that height and then integrate down normal segments as in \eqref{critical-bmo-lift}. Each additional strip of depth comparable to $R_{j+k}$ contributes at most $Cb_{j+k}$, on a set of relative measure at most $C2^{-k}$. Thus, for the fixed $p>2$ of the boundary comparison, Minkowski's inequality bounds the normalized $\mathrm L^p$ oscillation of $DG$ on the cap by
\[
 \delta_j=C\sum_{k\geq0}2^{-k/p}\max_{|i-j-k|\leq c} b_i ,
\]
where finitely many negative indices may be assigned the value $C H$. The same convolution preserves convergence to zero and summability. When $\sum b_j<\infty$, integration along each normal also shows that $DG$ extends continuously to the boundary, by uniform convergence.

Keep the signed distance and the dyadic ratio $\theta=2^{-m_0}$ of Theorem~\ref{critical-affine-global} in \eqref{critical-affine-step}. Retaining $\delta_{m_0 j}$ as the lift error at $r_j=r_0\theta^j$ gives, uniformly in the boundary centre,
\[
 E(r_{j+1})^{1/2}\leq\sigma E(r_j)^{1/2}
       +C_\theta\bigl(\delta_{m_0 j}+H r_j(1+j)\bigr),\qquad \sigma<1.
\]
The smallness threshold and the logarithmic bound for $\xi_{r_j}$ are those of Theorem~\ref{critical-affine-global}. If $e_j\to0$, this recurrence gives $E(r_j)\to0$ uniformly. Adding back the lift and normal correction, whose gradient oscillations are bounded by $\delta_{m_0 j}$ and $C r_j|\xi_{r_j}|$, gives vanishing oscillation of $Du$ on boundary caps of every sufficiently small radius by volume comparison. Relative balls of radius comparable to or larger than their centre's boundary distance lie in comparable caps. For smaller balls tending to the boundary, the vanishing cap excess at the scale of that distance and the interior estimate \eqref{interior-epsilon-bound} give vanishing oscillation uniformly on its smaller subballs. On compact interior sets use continuity of $Du$. This proves the first conclusion.

If $\sum e_j<\infty$, the errors due to the lift and to curvature are summable and the geometric recurrence gives $\sum_{j\geq k}E(r_j)^{1/2}\to0$ uniformly in the centre. The projection estimate following \eqref{critical-affine-step} gives uniform convergence of the normal slopes. At each fixed radius they depend continuously on the centre, by the projection formula and continuity of integrals over moving balls. Adding the boundary gradient of the lift gives a continuous limiting matrix, which the same interior estimate identifies as the boundary limit of $Du$. Finally, Taylor's formula gives $e_j\leq C m(C R_j)$ for $\mathrm C^1$ data in the fixed charts, with $m$ the common modulus of their coordinate derivatives. This proves the assertions for continuous and Dini-continuous tangential derivatives.

If $h$ is of class $\mathrm C^{1,\gamma}$, the first assertion and Irving~\cite[Hypotheses~1.7 and Theorem~1.8]{Irving} already give $u\in\mathrm C^{1,\alpha}(\overline\Omega,\R^N)$ for $0<\alpha<\gamma$. Indeed \eqref{H1}, \eqref{H3} and \eqref{LH} give his hypotheses with $p=2$, and the infinitesimal mean oscillation in~\cite[(7)]{Irving} vanishes. For the exponent $\gamma$ itself we resume the iteration once $Du$ is continuous up to the boundary. We give the details on p.~\pageref{holder-boundary-endpoint}, including the case of a body force.
\end{proof}

\subsubsection*{Comparison with the harmonic Dirichlet problem}\phantomsection\label{harmonic-comparison-examples}
For harmonic functions Widman~\cite[Theorems~2.3--2.4]{Widman67} proved boundary gradient continuity on domains with Dini-continuous normal under his assumptions on the extensions of the boundary values and their moduli. His later paper~\cite[Theorem~3]{Widman71} treats boundary H\"older continuity of solutions of quasilinear systems. For the gradient endpoint on a smooth domain one can use Acquistapace~\cite[Theorem~2.2 and Remark~2.5]{Acquistapace92}. Subtracting a Lipschitz lift $Q$ reduces the harmonic problem to one with zero boundary values and divergence datum $DQ\in\mathrm L^\infty$. The resulting gradient belongs to $\mathrm{BMO}(\Omega)$. Hile and Stanoyevitch~\cite[Theorems~2--3]{HileStan99} give the corresponding logarithmic pointwise estimate, including the case of planar Dini-smooth Jordan domains.

On the unit disk the role of the Dini condition can be read directly from the Poisson formula. If $v$ is the Poisson extension of a continuously differentiable function $h$, then $\partial_\theta v$ is the Poisson extension of $h'$ and $r\partial_r v$ is its harmonic conjugate with zero mean. For $h'$ with modulus $m$, the contribution from $|t|<\delta$ in the boundary conjugate integral, after subtracting $h'(\theta)$, is bounded uniformly in $\theta$ by $C\int_0^\delta m(t)\,\mathrm dt/t$. Under the Dini condition the truncated boundary integrals converge uniformly to a continuous function. Its Poisson extension gives the normal derivative in the limit $r\uparrow1$. Corollary~\ref{critical-Dini-global} obtains the corresponding nonlinear conclusion by summing the changes of normal slope.

The logarithmic growth in \eqref{critical-affine-estimate} already occurs for Lipschitz traces and the Dirichlet integral on the disk. Take $h(e^{i\theta})=\varepsilon|\theta|$ for $-\pi\leq\theta\leq\pi$. Its harmonic extension $v$ along the positive real radius satisfies
\[
 v(r,0)=\varepsilon\left(\frac\pi2-\frac4\pi\sum_{k\geq1,\ k\ {\rm odd}}\frac{r^k}{k^2}\right),\qquad
 |\partial_r v(r,0)|=\frac{2\varepsilon}{\pi r}\log\frac{1+r}{1-r}.
\]
These formulas follow by integrating the cosine coefficients of $|\theta|$ on $(0,\pi)$. Scaling this trace gives an unbounded normal derivative for arbitrarily small Lipschitz norm.

Even an arbitrarily small $\mathrm C^1$ trace can have a harmonic extension with unbounded gradient. Choose a smooth nonnegative even cutoff $\chi$ supported in $(-1/2,1/2)$ and equal to one near zero. Let $h$ be the periodic primitive of mean zero of the continuous, odd function
\[
 h'(t)=\varepsilon\chi(t)\frac{\operatorname{sgn}(t)}{\log(e/|t|)},\qquad h'(0)=0 .
\]
For the harmonic extension $v$ of $h$ on the disk, $r\partial_r v(r,0)$ is the conjugate Poisson integral of $h'$ at angle zero. On $1-r<t<c$ the absolute value of the conjugate Poisson kernel $2r\sin t/(1-2r\cos t+r^2)$ is comparable to $1/t$, and the two halves of the integral have the same sign. Hence $|\partial_r v(r,0)|$ is bounded below by $c\varepsilon\log\log(e/(1-r))$ as $r\uparrow1$. Nevertheless $Dv$ has vanishing mean oscillation by Corollary~\ref{critical-Dini-global}.

The summability in Corollary~\ref{critical-Dini-global} can hold even when the tangential derivative has no Dini modulus. In angular coordinates on the circle, take
\[
 h(\theta)=\varepsilon\sum_{j\geq1}2^{-j}j^{-2}\sin(2^j\theta).
\]
Its derivative series converges uniformly. On a ball of radius comparable to $2^{-k}$ use the first Taylor polynomials of the terms with $j\leq k$ and the supremum bounds for the remaining terms. This gives
$e_k\leq C\varepsilon\sum_{j\geq1}2^{-|j-k|}j^{-2}$ (with $r_0$ fixed), a summable sequence. Yet the average of $h'(0)-h'(t)$ over $0<t<2\pi 2^{-k}$ is at least $\varepsilon\sum_{j\geq k}j^{-2}$. Its modulus at this scale is therefore at least $c\varepsilon/k$.

\subsection{Uniqueness from small mean oscillation}\label{sec:uniqueness-oscillation}
The variational estimates also settle the uniqueness question. The next comparison applies to any two extremals once their gradient oscillations are small.

\begin{corollary}[Uniqueness after the boundary estimate]\label{ift-uniqueness-cor}
Under the assumptions of Theorem~\ref{critical-affine-global}, a sufficiently small value of $H$ gives a unique global minimizer. More generally, under \eqref{H1}--\eqref{H3} on a bounded Lipschitz domain, two weak extremals with the same trace and load coincide if both gradients have sufficiently small mean oscillation on all relative balls. The threshold is independent of their mean gradients.
\end{corollary}
\begin{proof}
The Legendre--Hadamard condition \eqref{LH} controls rank-one matrices. We explain how small oscillation gives coercivity on gradients. Let $\mathbb B(x)$ be a bounded measurable field on $\R^n$ of real symmetric bilinear forms on $\M$, with uniform Legendre--Hadamard constant $\lambda>0$. We claim that if $[\mathbb B]_{\mathrm{BMO}(\R^n)}$ is sufficiently small, then
\[
 \int_{\R^n}\mathbb B[Dv,Dv]\dd\geq (\lambda/2)\|Dv\|_2^2
 \qquad(v\in\mathrm W^{1,2}(\R^n,\R^N)).
\]
To see this, choose real smooth functions $s_k$ on the unit sphere with $\sum_k s_k^2=1$, supported in finitely many caps of diameter $\eta$ about $\theta_k$. Extend them by homogeneity of degree zero and let $S_k=s_k(D)$ be the self-adjoint Fourier multipliers defined by $\widehat{S_k v}(\xi)=s_k(\xi/|\xi|)\widehat v(\xi)$ for $\xi\ne0$, with Fourier convention $\widehat{D_j v}=i\xi_j\widehat v$. We extend the forms complex bilinearly and denote complex conjugation by a bar. With $W=Dv$, commuting $\mathbb B$ past one $S_k$ in $I=\sum_k S_k^2$ gives
\[
 \left|\int\mathbb B[W,W]\dd-\sum_k\int\mathbb B[S_kW,\overline{S_kW}]\dd\right|
 \leq C_\eta [\mathbb B]_{\mathrm{BMO}}\|W\|_2^2.
\]
Indeed each $S_k$ is the sum of a constant multiple of the identity and a singular integral with a smooth homogeneous kernel of degree $-n$ and mean zero on the sphere. The commutator $S_k(\mathbb B W)-\mathbb B S_kW$ has norm in $\mathrm L^2$ at most $C_\eta[\mathbb B]_{\mathrm{BMO}}\|W\|_2$ by the commutator estimate of Coifman, Rochberg and Weiss~\cite{CRW76}, applied componentwise. See also Janson~\cite[Lemma~11]{JansonComm}.

On each cap, Plancherel bounds $\|S_k Dv-i f_k\otimes\theta_k\|_2\leq \eta\|f_k\|_2$, where $f_k=S_k|D|v$ and $|D|$ has symbol $|\xi|$. The rank-one inequality applies separately to the real and imaginary parts of $f_k$. Also $\sum_k\|f_k\|_2^2=\|Dv\|_2^2$. It follows that the integral is bounded below by
\[
 \bigl(\lambda-C\eta\|\mathbb B\|_\infty-C_\eta[\mathbb B]_{\mathrm{BMO}}\bigr)\|Dv\|_2^2 .
\]
Choose $\eta$ first and then the oscillation threshold. This proves the claim.

Let $u_0,u_1$ be the two extremals and extend their gradient fields componentwise to $G_0,G_1$ on $\R^n$ using Jones's extension theorem for $\mathrm{BMO}$, applicable in particular on bounded Lipschitz domains~\cite{Jones80}. The interior-ball seminorm required there is bounded by the relative-ball seminorm used here. If the latter is at most $\delta$, then $[G_i]_{\mathrm{BMO}(\R^n)}\leq C_\Omega\delta$. For $0\leq t\leq1$ let $G_t=(1-t)G_0+tG_1$. Comparison with $\F''((G_t)_B)$ on each ball $B$, and concavity in \eqref{H3}, give $[\F''(G_t)]_{\mathrm{BMO}}\leq 4L\omega(C_\Omega\delta)$. By \eqref{LH} we may take $\lambda=2\ell$. The claim therefore applies uniformly for all $t$ when $\delta$ is sufficiently small. Test the difference of the two Euler--Lagrange equations with $v=u_1-u_0$, extend $v$ by zero and integrate along the segment between $Du_0$ and $Du_1$. The result is
\[
 0=\int_0^1\int_{\R^n}\F''(G_t)[Dv,Dv]\dd\,\mathrm dt
 \geq (\lambda/2)\|Dv\|_2^2 .
\]
The traces agree, giving $u_0=u_1$. For the stated data Corollary~\ref{critical-gh-bmo} supplies the smallness assumption for every minimizer. Existence follows from mean coercivity and weak lower semicontinuity on the fixed Dirichlet class, as recalled in Section~\ref{sec:prelim}.
\end{proof}

For earlier sufficiency results for Lipschitz extremals whose second variation bounds a positive multiple of $\|D\varphi\|_2^2$ from below see the second author and Taheri~\cite[Theorem~6.1]{KT03}, the first author~\cite[Section~4]{CamposJFA} and Spector and Spector~\cite{SpectorTaylor}. In Corollary~\ref{ift-uniqueness-cor} small oscillation of both gradients gives a common coercivity constant along their segment. This proves uniqueness once the boundary estimate is available.

The same argument gives uniqueness among Lipschitz extremals without a growth condition. Under the structural assumptions of Corollary~\ref{bounded-comparison} on a smooth domain, let $u_0,u_1\in\mathcal K_M(g)$ solve \eqref{EL} for the same load. They coincide if
\[
 \max_{i=0,1}\ \sup_{x\in\overline\Omega,\ r>0}
 \fint_{U}|Du_i-(Du_i)_U|\dd\leq\delta,\qquad U=B_r(x)\cap\Omega ,
\]
where $\delta>0$ may depend on $\F,M,\Omega$. Indeed both solve the equation for the same modified integrand $\G$ in the proof of Corollary~\ref{bounded-comparison}. The load cancels on subtraction. The argument requires no continuity of either gradient.

\subsection{Global \texorpdfstring{$\varepsilon$}{epsilon}-regularity with a body force}\label{sec:forced-critical}
We return to $\cE_f$ in \eqref{energy-intro} and now also allow loads in the following larger class. Throughout this subsection, integrals of the load over balls use its zero extension outside $\Omega$. Put $D=1+\operatorname{diam}\Omega$, let $a(x)=Ax+c$, and denote the order-one norm of $g-a$ defined in \eqref{critical-affine-trace} by $H$. For $\max\{1,2n/(n+2)\}<m<n$ and $f\in\mathrm L^m(\Omega,\R^N)$ set
\begin{equation}\label{forced-load-amplitude}
 b_m(x,r)=r\left(\fint_{B_r(x)}|f|^m\dd\right)^{1/m},\qquad
 S=H+\sup_{x\in\overline\Omega,\ 0<r\leq2D} b_m(x,r).
\end{equation}
On a smooth bounded domain the load acts continuously on $\mathrm W^{1,2}(\Omega,\R^N)$ by Sobolev embedding. The factor $r$ in \eqref{forced-load-amplitude} is the one produced by dilation of the Euler--Lagrange equation.

\begin{theorem}[Global $\varepsilon$-regularity with a body force]\label{forced-global}
Suppose $\Omega$ is smooth and bounded and \eqref{H1}--\eqref{H3} hold. If $S$ is below a threshold depending only on the structural constants, $m$ and $\Omega$, there is a unique global minimizer $u$ with
\[
 [Du]_{\mathrm{BMO}(\Omega)}+\|Du-A\|_{\mathrm L^2(\Omega)}\leq CS .
\]
Here mean oscillations are taken on relative balls. Suppose further that $n<q\leq\infty$, $f\in\mathrm L^q(\Omega,\R^N)$, and put $\delta=1-n/q$ (with $1/\infty=0$) and $K=H+D^\delta\|f\|_{\mathrm L^q(\Omega)}$. Fix $0<\beta<1$ with $\beta\leq\delta$. If $S$ is sufficiently small, now also depending on $\beta$, then
\begin{equation}\label{forced-weighted-endpoint}
 \begin{split}
 |Du(x)-A|&\leq CK\bigl(1+\log(D/d(x))\bigr),\\
 d(x)^\beta[Du]_{\mathrm C^{0,\beta}(B_{d(x)/2}(x))}
 +\|u-a\|_{\mathrm H_{1+\beta}^{(-1)}(\Omega)}
 +\|Du-A\|_{\mathrm H_\beta^{(0)}(\Omega)}&\leq CK .
 \end{split}
\end{equation}
In particular $u\in\mathrm C^{1,\beta}_{\loc}(\Omega,\R^N)$. Smallness of $K$ suffices since $S\leq C K$. More generally the threshold concerns $S$ alone, while the H\"older estimate uses the actual $\mathrm L^q$ norm of $f$. For such $f$ a Dini-continuous tangential derivative of $g-a$ gives $u\in\mathrm C^1(\overline\Omega,\R^N)$. If $g\in\mathrm C^{1,\gamma}(\partial\Omega,\R^N)$ with $0<\gamma<1$, then $u\in\mathrm C^{1,\alpha}(\overline\Omega,\R^N)$ with $\alpha=\min\{\gamma,\delta\}$. These two boundary conclusions require only the first smallness condition on $S$, independently of $\gamma$ and the $\mathrm C^{1,\gamma}$ norm of the datum.
\end{theorem}

\begin{proof}
We first record how the load enters the comparison on $U_r=\Omega\cap B_r(x)$. The same argument applies when $B_r(x)\subset\Omega$. Let $Q_r=D\Delta^{-1}(\mathbf 1_{U_r}f)$ on $\R^n$, with $\mathbf 1_{U_r}$ the indicator function, taking the Newtonian potential componentwise, so $\operatorname{div}Q_r=f$ on $U_r$. The kernel for $D\Delta^{-1}$ is bounded by $C|x|^{1-n}$. By the Hardy--Littlewood--Sobolev inequality~\cite[Chapter~V]{Stein}, with $s=nm/(n-m)>2$, we have at all radii $r\leq2D$
\[
 \left(\fint_{U_r}|Q_r|^s\dd\right)^{1/s}\leq C_\Omega b_m(x,r).
\]
Here the centre lies in $\overline\Omega$ and $|U_r|\geq c_\Omega r^n$, valid on this bounded range of radii. Thus for every test map $v\in\mathrm W^{1,2}_0(U_r,\R^N)$ the load term on $U_r$ equals $-\int_{U_r} Q_r:Dv\dd$. At radius $2D$ this observation also gives $|\int_\Omega f\cdot w\dd|\leq CS\|Dw\|_2$ for $w\in\mathrm W^{1,2}_0$. Comparison with $a+G$, with $G$ the lift in \eqref{critical-bmo-lift}, now gives $\|Du-A\|_2\leq CS$ by the proof of Lemma~\ref{energy-bound}. Existence follows by the same Dirichlet-class lower semicontinuity and coercivity as in Corollary~\ref{ift-uniqueness-cor}, since the load is weakly continuous on that class.

On all subballs of $U_r$ retain this one field $Q_r$. In the proof of Lemma~\ref{caccioppoli}, its contribution is bounded by $\int |Q_r||D(\eta w)|\dd$ for the cutoff $\eta$ and the difference $w$ from the lift. Young's inequality absorbs the term with $\eta Dw$ into the estimate obtained by Widman's hole filling trick and leaves $C\int |Q_r|^2\dd$ in addition to the displacement term. The inhomogeneous Gehring estimate \eqref{reverse-holder} consequently has the additional term $C(\fint_{U_r}|Q_r|^p\dd)^{2/p}$ for some $2<p<s$, decreasing the structural exponent there if necessary. In Lemma~\ref{harmonic-comparison} the extra test integral is $\int Q_r:D(w-h_0)\dd$, where $h_0$ is the homogeneous frozen replacement. Absorption gives an additional $C\fint_{U_{r/2}}|Q_r|^2\dd$ on the right. Both errors on these comparable sets are bounded by $Cb_m(x,r)^2$. Choosing $m$ once in the indicated interval fixes all the exponents in this comparison.

For a boundary centre use the normal slope $\xi_r$ and the squared excess $E(r)$ from the proof of Theorem~\ref{critical-affine-global}. The two estimates just obtained give
\begin{equation}\label{forced-cap-step}
 \begin{split}
 E(\theta r)\leq {}& C\bigl(\theta^2+r^2+\theta^{-n}\mu(E(r))\bigr)E(r)\\
 &+C\theta^{-n}\bigl(H^2+r^2|\xi_r|^2+b_m(x,r)^2\bigr),
 \qquad 0<\theta<1/8 ,
 \end{split}
\end{equation}
where $\mu(t)\to0$ as $t\downarrow0$, uniformly in the frozen gradient. Indeed, the reverse H\"older bound for the corrected gradient gains $Cb_m(x,r)^2$. When the sum of this term and the squared lift error is at most $E(r)$, the modulus in the harmonic comparison is bounded by $\mu(E(r))$. Otherwise the full error is bounded by a constant times that sum. The estimates for the frozen replacement and the change of normal slope are unchanged. The induction following \eqref{critical-affine-step}, starting with $\|Du-A\|_2\leq CS$, thus gives $E(r)^{1/2}\leq CS$ and $|\xi_r|\leq CS(1+\log(D/r))$. It also bounds the mean-square oscillation of $Du$ on every boundary cap by $CS^2$.

On an interior ball set $e(x,r)=(\fint_{B_r(x)}|Du-(Du)_{B_r(x)}|^2\dd)^{1/2}$. Apply the same comparison on the concentric ball $B_{r/2}(x)$ with an affine lift of slope $(Du)_{B_r(x)}$. The oscillation of the gradient of the frozen replacement on $B_{\theta r}(x)$ has root mean square at most $C\theta e(x,r)$ by the interior linear estimate. Restriction of the comparison error from $B_{r/2}(x)$ costs $C\theta^{-n/2}$. For any $0<\nu<1$ one can first choose $\theta\in(0,1/8)$ and then the excess threshold so that
\begin{equation}\label{forced-interior-step}
 e(x,\theta r)\leq \theta^\nu e(x,r)+C_\theta b_m(x,r)
 \qquad\text{whenever }e(x,r)\text{ is below that threshold}.
\end{equation}
Indeed, the coefficient of $e(x,r)$ before choosing $\theta$ is at most $C\theta+C\theta^{-n/2}\sqrt{\mu(e(x,r)^2)}$. As above, if $b_m(x,r)>e(x,r)$ the comparison error itself is bounded by $C b_m(x,r)$.

For every interior centre $y$ start with $R$ a fixed small multiple of $d(y)$ when $d(y)$ is small, and a fixed interior radius otherwise. The cap estimate and the global energy estimate respectively give $e(y,R)\leq CS$. Iterating \eqref{forced-interior-step} with, for example, $\nu=1/2$ bounds all the smaller excesses by $CS$ if $S$ is small enough. Intermediate radii follow by volume comparison. Larger relative balls near the boundary fit in a comparable boundary cap and the fixed large radii are controlled by the global energy. This bounds the mean square oscillation on all relative balls by $CS^2$ and proves the asserted seminorm estimate.

The estimate applies, in particular, to a load small in weak $\mathrm L^n$. Indeed, writing $M=\sup_{t>0}t|\{|f|>t\}|^{1/n}$, integration of $m t^{m-1}\min\{|B_r|,(M/t)^n\}$ over $t>0$ gives $b_m(x,r)\leq C M$. For two minimizers the forcing cancels on subtraction of their Euler--Lagrange equations, so the coercivity argument of Corollary~\ref{ift-uniqueness-cor} gives uniqueness at this same level of smallness.

For $f\in\mathrm L^q$ we have $b_m(y,r)\leq C r^\delta\|f\|_q$. Choose $\beta<\nu<1$. Starting at the preceding radius $R$, iteration of \eqref{forced-interior-step} gives
\[
 e(y,t)\leq C(t/R)^\beta\bigl(e(y,R)+R^\delta\|f\|_q\bigr),
 \qquad 0<t\leq R .
\]
This follows by summing a geometric series with ratio $\theta^{\nu-\beta}$ and using $\delta\geq\beta$. Since the mean square oscillation is bounded by $CS^2$ on all interior balls, we can take $R=d(x)/4$ for every $y\in B_{d(x)/2}(x)$ after decreasing the threshold for $S$. The Campanato--Meyers characterization gives the weighted H\"older bound in \eqref{forced-weighted-endpoint} on balls of radius $R/2$ about all such $y$. For pairs in $B_{d(x)/2}(x)$ at distance greater than $R/2$, divide their segment into at most eight equal parts and sum these bounds.

Summing the changes of gradient averages gives $|Du(y)-(Du)_{B_R(y)}|\leq CK$. For $y=x$ and $d(x)$ small, the boundary estimate for the normal slope and \eqref{critical-bmo-lift} bound the mean relative to $A$ by $CK(1+\log(D/d(y)))$. On the compact interior use the fixed-scale energy estimate. Integrating along normals and along interior paths as in Theorem~\ref{critical-affine-global} bounds $\|u-a\|_\infty$. The comparison of averages on successively doubled relative balls in Corollary~\ref{critical-gh-bmo} now proves the two weighted norm bounds.

For the boundary assertion observe that the load errors are summable, since $b_m(x,r)\leq C r^\delta\|f\|_q$. With the first threshold on $S$ alone, the boundary summation in Corollary~\ref{forced-potential-continuity} below gives, for Dini-continuous tangential derivatives, the asserted continuity on $\overline\Omega$ directly from \eqref{forced-cap-step} and \eqref{forced-interior-step}.

The same summation is the starting point for the assertion about $\mathrm C^{1,\gamma}$ boundary values, proved on p.~\pageref{holder-boundary-endpoint}. Neither argument requires the choice of $\nu>\beta$ used for the quantitative estimate.
\end{proof}

\smallskip\noindent\textit{Continuity at the critical load exponent.}
Summing the load errors in \eqref{forced-interior-step} leads to the truncated potential used by De Filippis in the interior partial regularity theory~\cite[Theorems~1--3]{DF22}. For the zero extension of $f$ it is
\[
 \mathcal I^f_{1,m}(x,R)=\int_0^R b_m(x,s)\,\frac{\mathrm ds}{s}.
\]
In the quadratic setting considered here the cap estimate supplies the initial interior excess at every point. This gives the following consequence of the forced iteration.

\begin{corollary}[Gradient continuity for loads with vanishing potential]\label{forced-potential-continuity}
Under \eqref{H1}--\eqref{H3} on a smooth bounded domain, with $m$ and $f$ as in \eqref{forced-load-amplitude}, suppose that the sum of the order-one trace size $H$ and $\sup_{x\in\overline\Omega,\,0<r\leq 2D} b_m(x,r)$ is sufficiently small. If $\mathcal I^f_{1,m}(x,R)\to0$ locally uniformly for $x\in\Omega$ as $R\downarrow0$, then every minimizer has a continuous gradient in $\Omega$. If the convergence is uniform on $\overline\Omega$ and the tangential derivative of the trace in smooth boundary coordinates has a Dini modulus, then $u\in\mathrm C^1(\overline\Omega)$. \phantomsection\label{lorentz-load-norm}In particular these conclusions apply under smallness of $H+\|f\|_{\mathrm L(n,1)}$, with the Dini condition for the boundary assertion. We use $\|f\|_{\mathrm L(n,1)}=\int_0^\infty|\{|f|>t\}|^{1/n}\,\mathrm dt$ for the Lorentz norm.
\end{corollary}
\begin{proof}
For $r_j=\theta^j R$, $0<\theta<1/2$, comparison with the integrals over $r_j<s<2r_j$ gives
\[
 \sum_{j\ge k} b_m(x,r_j)\leq C(n,m)\mathcal I^f_{1,m}(x,2r_k).
\]
Indeed $b_m(x,r_j)\leq C b_m(x,s)$ on each such interval and the intervals are disjoint. The same bound with a fixed multiple of $2r_k$ holds for fixed dilations of the radii.

On a compact interior set take $R$ small enough to start \eqref{forced-interior-step} uniformly at every centre. Write $e_j$ for the square root of the mean-square gradient excess on $B_{r_j}(x)$. The recurrence $e_{j+1}\leq\sigma e_j+C b_m(x,r_j)$, $\sigma<1$, gives $e_k\to0$ uniformly by geometric convolution. Summing from $k$ gives $\sum_{j\ge k}e_j\leq C(e_k+\mathcal I^f_{1,m}(x,2r_k))$. Consecutive gradient means differ by at most $C_\theta e_j$. They are continuous functions of the centre at each fixed radius, and hence converge uniformly on compact sets to a continuous representative of $Du$.

At a boundary centre use \eqref{forced-cap-step} and retain the scale-dependent error of the lift as in the proof of Corollary~\ref{critical-Dini-global}. A Dini tangential derivative makes these errors uniformly summable. The curvature terms in the recurrence for the square root of the cap excess are bounded by $C r_j(1+j)$ by the logarithmic bound for the normal slopes. The remaining errors $b_m(x,r_j)$ have uniformly small tails by the potential hypothesis. The same summation now gives uniform convergence of the normal slopes at boundary centres and vanishing cap excess. The limit together with the continuous gradient of the lift defines a continuous boundary gradient. To identify it as the interior limit, take an interior ball of radius comparable to $d(x)$ in a comparable cap at a nearest boundary point. Its gradient mean tends to this boundary value by the cap estimate and its initial excess tends uniformly to zero. The interior sum just proved bounds the difference from $Du(x)$ by this initial excess times a constant plus $C\mathcal I^f_{1,m}(x,Cd(x))$, which tends to zero as well.

For the Lorentz assertion use the distribution function $\mu(t)=|\{x:|f(x)|>t\}|$. Minkowski's inequality applied to the layer-cake representation of $|f|$ gives
\[
 \sup_x\mathcal I^f_{1,m}(x,R)
 \leq \int_0^\infty\int_0^R
       \min\{1,\mu(t)/|B_s|\}^{1/m}\,\mathrm ds\,\mathrm dt
 \leq C_{n,m}\int_0^\infty \min\{R,\mu(t)^{1/n}\}\,\mathrm dt .
\]
The last step uses $m<n$. Dominated convergence and the finiteness of the Lorentz norm prove uniform vanishing. The comparison on $[r,2r]$ gives the required bound on $b_m$ in terms of the same norm.
\end{proof}

\smallskip\noindent\textit{The exponent up to the boundary.}\phantomsection\label{holder-boundary-endpoint}
It remains to justify the last assertions of Corollary~\ref{critical-Dini-global} and Theorem~\ref{forced-global}. Let $g\in\mathrm C^{1,\gamma}(\partial\Omega,\R^N)$, $0<\gamma<1$, and $f\in\mathrm L^q(\Omega,\R^N)$, $n<q\le\infty$. Put $\delta=1-n/q$ and $\alpha=\min\{\gamma,\delta\}$. We already know that $Du$ is continuous on $\overline\Omega$. Indeed the potential is bounded by $C R^\delta\|f\|_q/\delta$ and the tangential derivative of $g$ has a Dini modulus. For $f=0$ we can simply use the summability assertion of Corollary~\ref{critical-Dini-global}.

For exponents strictly less than $\alpha$ one can also appeal to Irving~\cite[Hypotheses~5.1 and Theorem~5.3]{Irving}. To see this, solve $\Delta v=f$ with zero boundary values. The $\mathrm W^{2,q}$ estimate and Morrey embedding give $Dv\in\mathrm C^{0,\delta}$ for finite $q$, and one takes an arbitrarily large finite exponent for $q=\infty$. The flux $\F'(Z)-Dv(x)$ then satisfies his hypotheses with growth exponent two and any spatial exponent below $\alpha$. The averages of $Du$ are bounded and its mean oscillations are uniformly small on sufficiently small balls by continuity.

For the exponent $\alpha$ itself, take a $\mathrm C^{1,\gamma}$ extension $G$ of $g-a$, for instance by keeping the values constant on short normals and multiplying by a smooth cutoff. Form $E(r)$ and $\xi_r$ as before with $w=u-a-G$. At a boundary point $x_0$, the relation $w=0$ on $\partial\Omega$ gives $Dw(x_0)=\xi\otimes D\Phi(x_0)$ for some $\xi$ with $|\xi|\leq\|Dw\|_\infty$. Testing with this $\xi$ shows that $E(r)\to0$ uniformly in $x_0$. Also $|\xi_r|\leq\|Dw\|_\infty$. The comparison giving \eqref{forced-cap-step} uses $H$ only to bound the averaged $\mathrm L^p$ oscillation of $DG$. For the present choice of extension this oscillation is at most $C[DG]_{\mathrm C^{0,\gamma}}r^\gamma$. Thus, for $M=\|Dw\|_\infty+[DG]_{\mathrm C^{0,\gamma}}+\|f\|_q$ and $0<r<1$ sufficiently small,
\[
 E(\theta r)^{1/2}\le
 C\bigl(\theta+r+\theta^{-n/2}\sqrt{\mu(E(r))}\bigr)E(r)^{1/2}
 +C_\theta M r^\alpha .
\]
Fix $\alpha<\nu<1$. Choose $\theta$ and then $r_*>0$ so that the coefficient of $E(r)^{1/2}$ is at most $\theta^\nu$ for $r\le r_*$. Dividing by $(\theta r)^\alpha$ gives a contraction with factor $\theta^{\nu-\alpha}$. Iteration and volume comparison give $E(r)^{1/2}\le C_* r^\alpha$, hence also
\[
 \left(\fint_{U_r}|Du-(Du)_{U_r}|^2\dd\right)^{1/2}\le C_*r^\alpha
\]
by \eqref{curved-interior-transfer} and the oscillation bound for $DG$. The starting radius and $C_*$ may depend on the solution and the $\mathrm C^{1,\gamma}$ norm of the datum. The smallness threshold on the original data is unchanged.

By uniform continuity of $Du$ we can likewise start \eqref{forced-interior-step} with this $\nu$ on every sufficiently small interior ball. For a centre $y$ near the boundary, $B_{d(y)/2}(y)$ is contained in a cap of radius $2d(y)$ of comparable volume, giving $e(y,d(y)/2)\le C_*d(y)^\alpha$. Dividing \eqref{forced-interior-step} by $(\theta r)^\alpha$ as above gives $e(y,r)\le C_*r^\alpha$ at all smaller radii. Away from the boundary we start at a fixed radius. Larger relative balls near the boundary lie in comparable caps, so the same oscillation estimate holds on every relative ball, increasing $C_*$ for large radii. For $x,y\in\overline\Omega$ at distance $s>0$, sum the differences of gradient averages at each centre over radii $2^{-j}s$, $j\ge0$, and compare the two initial averages on $B_{2s}(x)\cap\Omega$. The volume ratios are bounded and the averages tend to the point values. Thus $|Du(x)-Du(y)|\le C_*s^\alpha$, as claimed. This completes the proof also of Theorem~\ref{intro-thm-critical}, since the Lipschitz norm controls the order-one norm in \eqref{critical-affine-trace} and $S\leq CK$.

\smallskip\noindent\textit{The effect of the load on interior regularity.}
For $H+\|f\|_{\mathrm L^n}$ small, \eqref{forced-interior-step} gives vanishing mean oscillation of $Du$ on compact subsets, since $b_m(x,r)\leq C\|f\|_{\mathrm L^n(B_r(x))}$ tends to zero uniformly by absolute continuity. Continuity of $Du$ can fail even for the Dirichlet integral. We give three scalar examples for $\F(Z)=|Z|^2/2$, each of which can be placed in one component of a vector-valued map.

On the unit ball take $u(x)=\varepsilon\chi(|x|)x_1\log\log(e/|x|)$, with $u(0)=0$ and a smooth radial cutoff equal to one near zero and supported in $B_{1/2}$. Its gradient is unbounded, whereas $|\Delta u|\leq C\varepsilon/(|x|\log(e/|x|))$ near zero. This belongs to $\mathrm L^n$ for $n\geq2$. Integration by parts outside $B_r$ and passage to the limit give the same weak Laplacian, since the boundary term is $O(r^{n-1}\log\log(e/r))$. Taking $f=\Delta u$ gives the unique zero-trace minimizer of the forced Dirichlet integral.

A small $\mathrm L(n,1)$ load can preclude any positive H\"older exponent for the gradient, even for zero trace and the Dirichlet integral on $B_1$. For $a>0$ take
\[
 u(x)=\varepsilon\chi(|x|)x_1\bigl(\log(e/|x|)\bigr)^{-a},\qquad u(0)=0,
\]
where $\chi$ is smooth, compactly supported in $[0,1)$ and equal to one near zero. For $f=\Delta u$ this is the unique minimizer of $\int_{B_1} (|Dv|^2/2+fv)\dd$. Near zero $|f(x)|\leq C\varepsilon |x|^{-1}(\log(e/|x|))^{-1-a}$, a radial majorant in $\mathrm L(n,1)$ since $\int_0^{1/2}(\log(e/r))^{-1-a}\,\mathrm dr/r<\infty$. Since $Du$ extends continuously to zero with value zero, integration by parts across shrinking spheres gives the same formula for the weak Laplacian. Along the $x_2$-axis the first derivative equals $\varepsilon(\log(e/|x|))^{-a}$ near zero. Thus $Du$ fails to be H\"older at the origin for every positive exponent, however small $\varepsilon>0$ is.

For finite $q>n$, the restriction $\beta\leq1-n/q$ in \eqref{forced-weighted-endpoint} is also sharp. Given $1-n/q<\beta<1$, choose $1-n/q<\kappa<\beta$ and take $u(x)=\varepsilon\chi(|x|)|x|^{1+\kappa}$ on the same ball. Then $\Delta u\in\mathrm L^q$, since $q(1-\kappa)<n$, while $Du$ has order $|x|^\kappa$ at zero and fails to be $\beta$-H\"older there.

\section{The sharp boundary distance for small H\"older traces}\label{sec:holder-smallness}
Let $\Omega$ be a smooth bounded domain, $a(x)=Ax+c$ and
\[
 h=(g-a)|_{\partial\Omega},\qquad H=\norm h_{\mathrm C^b(\partial\Omega)},\qquad 0<b<1.
\]
How far towards the boundary can we ensure regularity of a minimizer by taking $H$ small? On a boundary ball of radius $r$ the oscillation of $h$ is at most $C H r^b$. It is the quotient $H r^{b-1}$ which enters the estimates for the gradient. We shall see that, for $b>1/2$, the distance at which this quotient ceases to be small gives the precise answer, up to a constant factor.

\subsection{The extension and the finite-energy threshold}
Recall the norms of Gilbarg and H\"ormander~\cite[(2.1)]{GH}. For nonintegral $s>1$ set
\[
 \norm v_{\mathrm H_s^{(-b)}(\Omega)}
 =\sup_{t>0,\ \Omega_t\ne\varnothing}t^{s-b}\norm v_{\mathrm C^s(\Omega_t)},
 \qquad \Omega_t=\{x\in\Omega:d(x)>t\}.
\]
For $s=1+\beta$, $0<\beta<1$, an equivalent norm is
\begin{equation}\label{holder-weighted-norm}
 \begin{split}
 \norm v_{\mathrm X_{b,\beta}}
 := {}&\norm v_{\mathrm C^b(\overline\Omega)}
       +\sup_{x\in\Omega}d(x)^{1-b}|Dv(x)|\\
 &+\sup_{x\in\Omega}d(x)^{1+\beta-b}
              [Dv]_{\mathrm C^{0,\beta}(B_{d(x)/2}(x))}.
 \end{split}
\end{equation}
Indeed, Lemma~2.1 of~\cite{GH} gives the $\mathrm C^b$ bound. Taking $t=d(x)/2$ estimates the last term and comparison with difference quotients at distance $d(x)/4$ then bounds the middle one. Conversely, for $x,y\in\Omega_t$ with $|x-y|<t/2$ use the last term, and for the remaining pairs use the bound for $|Dv|$.

\begin{proposition}\label{holder-weighted-extension}
There is an extension $Q\in \mathrm C^\infty(\Omega,\R^N)\cap \mathrm C^b(\overline\Omega,\R^N)$ of $h$ with
\begin{equation}\label{holder-extension-bounds}
 \norm Q_{\mathrm X_{b,\beta}}\leq C H,\qquad
 |D^kQ(x)|\leq C_k H d(x)^{b-k}\quad(k\geq1).
\end{equation}
Moreover $\norm Q_{\mathrm H_s^{(-b)}(\Omega)}\leq C_sH$ for every nonintegral $s>1$. If $b>1/2$, then
\begin{equation}\label{holder-extension-energy}
 \int_\Omega |DQ|^2\dd\leq C_b H^2.
\end{equation}
For $0<b\leq1/2$ there are boundary data of arbitrarily small $\mathrm C^b$ norm which admit no $\mathrm W^{1,2}$ extension.
\end{proposition}
\begin{proof}
In normal coordinates $(x',t)$ near the boundary we extend each localized trace by convolution in $x'$ at scale $t$, as in~\cite[Lemma~2.3]{GH}. We use a smooth kernel of compact support and integral one. Its differentiated kernels have integral zero. Subtracting the value of the trace at $x'$ therefore gives the stated derivative bounds. Summing over the charts and cutting off at a fixed positive height gives the extension. The convolution formula controls the $\mathrm C^b$ norm up to $t=0$ by comparing the arguments of the localized trace at two points. On $B_{d(x)/2}(x)$ interpolation of the bounds for $DQ$ and $D^2Q$ gives
\[
 [DQ]_{\mathrm C^{0,\beta}(B_{d(x)/2}(x))}\leq CH d(x)^{b-1-\beta}.
\]
For general $s$ use the same argument with the two successive integer orders on either side of $s$ and compare pairs in $\Omega_t$ as above. Finally, $\int_0^1t^{2b-2}\,\mathrm dt$ is finite precisely for $b>1/2$, which proves~\eqref{holder-extension-energy}.

For the last assertion consider on the circle
\[
 h_\varepsilon(\theta)=\varepsilon\sum_{j=1}^\infty 2^{-bj}\cos(2^j\theta),\qquad \varepsilon>0 .
\]
For an angular increment $\tau$, splitting at $2^j|\tau|=1$ gives $\norm{h_\varepsilon}_{\mathrm C^b}\leq C_b\varepsilon$. The harmonic extension to the disk is obtained by inserting the factors $r^{2^j}$ in the series. By orthogonality its Dirichlet integral is
\[
 \pi\varepsilon^2\sum_{j=1}^\infty 2^{(1-2b)j}.
\]
If there were a finite-energy extension, its harmonic replacement would be the Poisson extension and have no greater energy. This is impossible for $b\leq1/2$. Even the smooth partial sums have unbounded least Dirichlet energy in this range. One may use a single target component. By the trace theorem $h_\varepsilon\notin\mathrm W^{1/2,2}$. After decomposing it by a smooth partition of unity on the circle we thus have an example supported in a single chart. In higher dimensions multiply this function in local coordinates by a smooth cutoff in the additional variables, equal to one on a ball. In~\eqref{fractional-seminorm} restricting the separation in these variables to at most the separation in the first variable recovers the divergent one-dimensional integral.
\end{proof}

\begin{remark}[An additional Lipschitz bound]
If $K=\norm h_{\mathrm C^{0,1}(\partial\Omega)}$ is bounded, then for $\max\{b,1/2\}<\sigma<1$ interpolation gives
\[
 \norm h_{\mathrm C^\sigma(\partial\Omega)}
 \leq C H^{(1-\sigma)/(1-b)} K^{(\sigma-b)/(1-b)} .
\]
Thus the estimate below applies with $\sigma$ in place of $b$. The Lipschitz bound alone need not make the gradient small at every depth. On the circle the traces $(M/k)\cos(k\theta)$ tend to zero in $\mathrm C^b$ for fixed $M>0$ as $k\to\infty$, whereas the gradients of their harmonic extensions have modulus $M(1-1/k)^{k-1}$ at distance $1/k$ from the boundary.
\end{remark}

\subsection{Energy estimates for H\"older traces}
We return to the unforced integral $\cE_0$. For $n\geq3$ and $\F$ uniformly convex with bounded, uniformly continuous Hessian, Dan\v e\v cek and Viszus~\cite[Theorem~2.3 and Remark~2.4]{DV13} give a related criterion for H\"older continuity of $Du$ on $\Omega_\rho$. Applied to the system for $u-a$ with flux $Z\mapsto\F'(A+Z)-\F'(A)$, their criterion involves the excess on balls of radius $\rho$. It suffices that $\rho^{-n/2}\|DQ\|_2$ be small for some lift $Q$ of $h$. For $b>1/2$ the global estimate \eqref{holder-extension-energy} thus gives a sufficient distance of order $H^{2/n}$.

Here we estimate the energy on boundary balls of radius $r$. As long as $H r^{b-1}$ is small we can use the same affine map throughout the comparison. This gives the distance $C H^{1/(1-b)}$ under strong quasiconvexity.

\begin{theorem}[Regularity down to the scale of the trace]\label{rough-natural-core}
Assume \eqref{H1}--\eqref{H3} and let $1/2<b<1$, $0<\beta<1$. There are positive constants $c_*,C,\rho_0$, depending only on $n,N,\ell,L,\omega,\Omega,b,\beta$, such that the following holds for every global minimizer $u$ of $\cE_0$ with trace $g$. If $0<\rho<\rho_0$ and $H\leq c_*\rho^{1-b}$, then
\begin{equation}\label{rough-natural-core-bound}
 \|Du-A\|_{\mathrm L^\infty(\Omega_\rho)}
 +\rho^\beta[Du]_{\mathrm C^{0,\beta}(\overline{\Omega_\rho})}
 \leq C H\rho^{b-1}.
\end{equation}
In particular, for sufficiently small $H$, every singular point belongs to $\{d\leq C H^{1/(1-b)}\}$. We call an interior point singular if it has no neighbourhood on which the gradient is H\"older continuous.
\end{theorem}
\begin{proof}
Put $v=u-a$ and, for $x_0\in\partial\Omega$, write $U_r=\Omega\cap B_r(x_0)$ and $E(r)=\fint_{U_r}|Dv|^2\dd$. Fix $2<p<\min\{p_*,1/(1-b)\}$, where $p_*$ is an exponent in~\eqref{reverse-holder}. We shall use the extension $Q$ of Proposition~\ref{holder-weighted-extension}. Its relevant property is
\[
 \left(\fint_{U_r}|DQ|^p\dd\right)^{2/p}\leq C H^2 r^{-2(1-b)} .
\]
Indeed, in normal coordinates this follows by integrating $t^{-p(1-b)}$ from zero to $r$. The same estimate therefore holds for the infimum $T(r)$ of the left-hand side over all $\mathrm W^{1,p}$ extensions on $U_r$ of $h|_{\partial\Omega\cap B_r(x_0)}$, with no prescription on the spherical part.

We claim that, for all sufficiently small $R$ and $0<\theta<1/8$,
\begin{equation}\label{rough-trace-local-recurrence}
 E(\theta R)\leq C_0 E(R)+C_0\theta^{-n}\mu(E(R))E(R)
                          +C_0\theta^{-n} T(R),
\end{equation}
where $\mu$ is bounded and nondecreasing with $\mu(0+)=0$. Take any extension in the definition of $T(R)$, again denoted by $Q$, and write $D_Q=(\fint_{U_R}|DQ|^p\dd)^{2/p}$. Put $z=v-Q$ and let $h_0$ be its $\F''(A)$-harmonic replacement in $U_{R/2}$. Both maps have zero trace on $\partial\Omega\cap B_{R/2}(x_0)$. By~\eqref{reverse-holder}, applied with lift $a+Q$, we have
\[
 \left(\fint_{U_{R/2}}|Dz|^p\dd\right)^{2/p}\leq C(E(R)+D_Q).
\]
If $D_Q\leq E(R)$, Lemma~\ref{harmonic-comparison} gives
\[
 \fint_{U_{R/2}}|D(z-h_0)|^2\dd\leq C\mu(E(R))E(R)+CD_Q,
 \qquad \mu(t)=\omega_p(Ct).
\]
If $D_Q>E(R)$, the linear energy estimate alone bounds the left-hand side by $CD_Q$. The local boundary estimate for the constant-coefficient system, as in the proof of Theorem~\ref{critical-affine-global}, gives
\[
 \sup_{U_{R/4}}|Dh_0|^2\leq C\fint_{U_{R/2}}|Dh_0|^2\dd\leq C(E(R)+D_Q).
\]
Averaging the square of $Dv=DQ+D(z-h_0)+Dh_0$ on $U_{\theta R}$ and taking the infimum over $Q$ now gives~\eqref{rough-trace-local-recurrence}.

Put $\gamma=2(1-b)>0$. First choose $\theta$ so small that $C_0\theta^\gamma\leq1/4$ and then $\varepsilon>0$ so small that $C_0\theta^{\gamma-n}\mu(\varepsilon)\leq1/4$. For $r_k=\theta^k R_0$, with $R_0$ a fixed admissible radius, we thus have
\[
 r_{k+1}^\gamma E(r_{k+1})\leq
 \tfrac12 r_k^\gamma E(r_k)+C_\theta H^2
 \qquad\text{provided }E(r_k)\leq\varepsilon .
\]
Applying \eqref{data-energy} with the global lift $a+Q$ from Proposition~\ref{holder-weighted-extension} and using~\eqref{holder-extension-energy} gives $R_0^\gamma E(R_0)\leq C_1H^2$. Choose $K\geq\max\{2C_\theta,C_1\}$ and $c_*$ so small that $Kc_*^2\leq\varepsilon$. For $r_k\geq\rho$ we have $KH^2r_k^{-\gamma}\leq\varepsilon$. Hence induction gives $E(r_k)\leq KH^2r_k^{-\gamma}$ at all these radii. Comparing $U_r$ with the smallest such cap containing it gives $E(r)\leq C H^2r^{-\gamma}$ for $\rho\leq r\leq R_0$, uniformly in $x_0$.

If $\rho\leq d=d(x)<R_0/4$, a cap of radius $2d$ about a closest boundary point contains $B_{d/2}(x)$ and has comparable volume. Consequently
\[
 \fint_{B_{d/2}(x)}|Du-A|^2\dd\leq C H^2 d^{-\gamma}.
\]
For $d\geq R_0/4$ the same inequality follows from the global energy estimate, with a constant depending on $\Omega$ and $R_0$. Taking $\rho_0<R_0/4$ and decreasing $c_*$ if necessary, we can apply~\eqref{interior-epsilon-bound} to obtain
\[
 |Du(x)-A|+d^\beta[Du]_{\mathrm C^{0,\beta}(B_{d/4}(x))}\leq CHd^{b-1}
 \qquad(d(x)\geq\rho).
\]
This gives~\eqref{rough-natural-core-bound} for pairs at distance less than $\rho/4$. For the other pairs use the pointwise estimate.
\end{proof}

\smallskip\noindent\textit{The effect of a body force.}
For a minimizer of $\cE_f$ with $f\in\mathrm L^q(\Omega,\R^N)$, $n<q\leq\infty$, put $\lambda=1-n/q$, $D=1+\operatorname{diam}\Omega$ and $H_f=H+D^\lambda\|f\|_q$. Theorem~\ref{rough-natural-core} holds with $H_f$ in place of $H$ whenever $0<\beta<1$ and $\beta\leq\lambda$, with constants now depending also on $q$. Indeed, \eqref{data-energy} gives $E(R_0)\leq C H_f^2$. By the local comparison in the proof of Theorem~\ref{forced-global}, decreasing $p>2$ if necessary, the additional term in~\eqref{rough-trace-local-recurrence} is at most $C\theta^{-n}R^{2\lambda}\|f\|_q^2$. After multiplication by $(\theta R)^\gamma$ it is bounded by $C_\theta H_f^2$. The induction therefore applies without further changes. On $B_{d/2}(x)$ the force contributes at most $Cd^\lambda\|f\|_q\leq C_\Omega H_f d^{b-1}$. Iterating~\eqref{forced-interior-step} with $\beta<\nu<1$ as in Theorem~\ref{forced-global} gives the assertion.

\smallskip\noindent\textit{What would suffice for regularity throughout $\Omega$?}
It suffices to control the oscillation of $Du$ on one ball at each of the remaining points. Indeed put
\[
 B_x=B_{d(x)/2}(x),\qquad
 e_x=\left(\fint_{B_x}|Du-(Du)_{B_x}|^2\dd\right)^{1/2}.
\]
In the setting of Theorem~\ref{rough-natural-core} there are constants $\eta>0$ and $H_0>0$ with the same dependencies as in that theorem such that, if $0<H\leq H_0$ and
\[
 e_x\leq\eta\qquad\text{whenever }d(x)<r_H:=(H/c_*)^{1/(1-b)},
\]
then
\begin{equation}\label{rough-Whitney-global}
 u\in\mathrm C^{1,\beta}_{\loc}(\Omega,\R^N),\qquad
 \|u-a\|_{\mathrm H_{1+\beta}^{(-b)}(\Omega)}\leq C H .
\end{equation}
The same assertion holds with $H_f$ in place of $H$, also in the definition of $r_H$, for the loads and exponents specified above. The case $H_f=0$ follows directly from strong quasiconvexity.

To see this take $H_0$ so small that $r_H<\rho_0$ and every point at distance less than $2r_H$ from the boundary has a unique nearest boundary point. For $s=d(x)\geq r_H$, the proof of Theorem~\ref{rough-natural-core} with $\rho=r_H$ gives
\[
 |Du(x)-A|+s^\beta[Du]_{\mathrm C^{0,\beta}(B_{s/4}(x))}\leq CHs^{b-1}.
\]
For $s<r_H$, apply~\eqref{interior-epsilon-bound} with the mean gradient on $B_x$, choosing $\eta$ sufficiently small. The second term is then at most $C\eta$. With a load, the bound is $C(\eta+s^{1-n/q}\|f\|_q)$ by~\eqref{forced-interior-step} and its iteration.

Compare the values of $Du$ along the inward normal through $x$, increasing the depth by a factor $9/8$ at each step until reaching $r_H$, with a shorter last step if necessary. Each pair belongs to the ball of radius one quarter of the smaller depth centred at the shallower point. Thus each change is bounded, and since $Hr_H^{b-1}=c_*$ we obtain
\[
 |Du(x)-A|\leq C\bigl(1+\log(r_H/s)\bigr)\leq C_b Hs^{b-1}.
\]
Here $1+\log z\leq C_b z^{1-b}$ for $z\geq1$. Also $Hs^{b-1}\geq c_*$ for $s<r_H$, so the bound for the scaled seminorm holds at these depths as well. To pass from $B_{s/4}(x)$ to $B_x$, use the local estimates at centres of comparable depth for pairs at separation less than $s/8$ and the pointwise estimate for the others.

Integrating $|D(u-a)|\leq CHd^{b-1}$ along inward normals gives uniform convergence to continuous boundary values, necessarily $h$ by the trace theorem. For each $x\in\Omega$ and a nearest boundary point $x_0$, the distance to the boundary along $[x_0,x]$ equals the distance to $x_0$, whence $|(u-a)(x)-h(x_0)|\leq CHd(x)^b$. For two points at separation $t$ with both depths at least $2t$, integrate on their segment. Otherwise both depths are at most $3t$ and one can use the preceding estimate and the trace modulus. This proves~\eqref{rough-Whitney-global} by~\eqref{holder-weighted-norm}.

In particular, suppose the order-one Zygmund norm of $g-a$ defined by~\eqref{critical-affine-trace} and the supremum norm is at most a fixed sufficiently small $\delta$. Then~\eqref{critical-affine-estimate} gives $e_x\leq C\delta$ for every $x$. Since the order-one norm controls the $\mathrm C^b$ norm by Theorem~\ref{critical-affine-global} and restriction to the boundary, we can ensure $H\leq H_0$. Thus~\eqref{rough-Whitney-global} gives a bound by $C\|g-a\|_{\mathrm C^b(\partial\Omega)}$ even for families for which the order-one norm stays fixed while the $\mathrm C^b$ norm tends to zero. For instance, on the circle the traces $\delta k^{-1}\sin(k\theta)$ have order-one norms comparable to $\delta$ and $\mathrm C^b$ norms comparable to $\delta k^{b-1}$. The estimate retains this latter rate. For a load, impose the fixed bound on the sum of the order-one norm and $D^{1-n/q}\|f\|_q$ and apply~\eqref{forced-weighted-endpoint}. The right-hand side is then $CH_f$.

\subsection{Sharpness of the boundary distance}
We now show that the smallness of $H$ alone cannot ensure the preceding oscillation bound. The point is to keep both the domain and the integrand fixed while moving the singularity towards the boundary. We do this by cutting off a singular minimizer and adjoining one scalar harmonic function. Its gradient determines the position in the region where we have changed the map. This allows us to compensate for the cutoff by changing the integrand, keeping it independent of $x$.

\begin{theorem}[GPT Astra 6.3][Sharpness of the boundary distance]\label{rough-natural-core-sharp}
There are a ball $B\subset\R^3$ and a smooth uniformly convex integrand
$\F\colon\R^{6\times3}\to\R$, equal to a strictly convex quadratic polynomial outside a ball, with the following property.
There are smooth traces $g_r$ on $\partial B$, $0<r<1/2$, such that for every $0<b<1$
\[
 c_b r^{1-b}\le H_r:=\|g_r\|_{\mathrm C^b(\partial B)}\le C_b r^{1-b}.
\]
The unique minimizer $u_r$ of $\cE_0$ with trace $g_r$ fails to be differentiable at an interior point whose distance to $\partial B$ is $r$. The Lipschitz constants of the $u_r$ are bounded independently of $r$.
\end{theorem}
\begin{proof}
We use the following property of the example of \v Sver\'ak and Yan~\cite[(1.4)--(1.5) and Section~3]{SY00}. Identify the trace-free symmetric $3\times3$ matrices isometrically with $\R^5$ and put
\[
 U(z)=\frac{z\otimes z}{|z|}-\frac{|z|}{3}I_3\quad(z\ne0),\qquad U(0)=0.
\]
There are a quadratic null Lagrangian $L$ on $\R^{5\times3}$ and a smooth integrand $\F_*$ with bounded Hessian and $\F_*''\ge\mu I$, $\mu>0$, such that $\F_*'(DU)=L'(DU)$ off the origin. In particular $d_0=L-\F_*$ has zero derivative on $DU(\mathbb S^2)$ and is constant there, since this set is the smooth image of the sphere.

Write $e=e_3$, fix $\chi\in\mathrm C_c^\infty(B_{1/4}(0))$ equal to one on $B_{1/8}(0)$, and set
\[
 w(y)=\chi(y-e)U(y-e),\qquad \varphi(y)=|y+e|^{-1},\qquad M(y)=Dw(y),\qquad q(y)=D\varphi(y).
\]
The scalar function $\varphi$ is harmonic in the upper half-space. Its gradient $q(y)=-(y+e)/|y+e|^3$ maps $\R^3\setminus\{-e\}$ diffeomorphically onto $\R^3\setminus\{0\}$. Thus we can define a matrix $A(q)$ and a scalar $k(q)$ by
\[
 A(q(y))=d_0'(M(y)),\qquad k(q(y))=d_0(M(y))-A(q(y)):M(y).
\]
On the punctured inner ball these functions are constant, with $A=0$, since $DU$ is homogeneous of degree zero. Outside $B_{1/4}(e)$ their values are the constants determined by $M=0$. They thus extend to smooth bounded functions on all of $\R^3$ with compactly supported derivatives. Differentiating with respect to $q$ we get
\[
 Dk(q(y))[s]+DA(q(y))[s]:M(y)=0\qquad(s\in\R^3,\ y\ne e,-e).
\]
Indeed the two terms containing the derivative of $M$ with respect to $q$ cancel. This identity will ensure that the last component still solves Laplace's equation.

Take $T_R(P)=\zeta(P/R)P$ on $\R^{5\times3}$ with $\zeta\in\mathrm C_c^\infty(B_2)$ equal to one on $B_1$. Then $\|T_R\|_\infty\le CR$, $\|DT_R\|_\infty\le C$ and $\|D^2T_R\|_\infty\le C/R$. For $(P,q)\in\R^{5\times3}\times\R^3$ consider
\[
 \G(P,q)=\F_*(P)+A(q):T_R(P)+k(q)+\tfrac\Lambda2|q|^2.
\]
First take $R>\|M\|_\infty$ sufficiently large that $\partial^2_{PP}\G\ge (\mu/2)I$.
The mixed block has norm at most $C\|DA\|_\infty$, and
$\partial^2_{qq}\G\ge(\Lambda-CR\|D^2A\|_\infty-\|D^2k\|_\infty)I$.
Choosing $\Lambda$ large and applying Young's inequality to the mixed term gives uniform convexity of $\G$. All its second derivatives are bounded.
For almost every $y$ in the upper half-space we now have
\[
 \partial_P\G(M(y),q(y))=L'(Dw(y)),\qquad \partial_q\G(M(y),q(y))=\Lambda D\varphi(y).
\]
The first field is divergence-free in the sense of distributions, since $L$ is a quadratic null Lagrangian and $w$ is Lipschitz. This follows also by smoothing $w$ and using linearity of $L'$. The second field is divergence-free in the upper half-space. The pair $(w,\varphi)$ therefore minimizes on every bounded Lipschitz subdomain there with its own trace, and uniform convexity gives uniqueness.

Throughout the upper half-space $|q|\le1$ and $|M|\le\|M\|_\infty$. Choose $Q(X)=a_0|X|^2-C_0$ with $2a_0>\|\G''\|_\infty$ and with $Q<\G-1$ on a ball containing all these gradients. The smooth maximum $\F=\mathsf M_1(\G,Q)$ from the proof of Theorem~\ref{extqc} agrees with $Q$ outside a larger ball. It is uniformly convex, as is seen by subtracting a common small multiple of $|X|^2$ before taking the maximum. It preserves the two identities above and has bounded, uniformly continuous Hessian.

Let $B=B_1(e)$ and $u_r(x)=r(w(x/r),\varphi(x/r))$. Dilation gives $Du_r(x)=(Dw(x/r),D\varphi(x/r))$. The two divergence identities persist by change of variables, so uniform convexity makes $u_r$ the unique minimizer with its trace. Its Lipschitz constant is bounded by that of $(w,\varphi)$ on the upper half-space. Its first five components are supported in $B_{r/4}(re)\Subset B$ and agree with $U(x-re)$ near $re$, by homogeneity. The even, nonzero map $U$ is one-homogeneous and hence cannot be differentiable at zero. Thus $u_r$ is singular at $re$, which has distance $r$ to $\partial B$.

The only nonzero component of $g_r$ is the boundary restriction of $r^2/|x+re|$. This function has supremum at most $r$ and Lipschitz constant at most one on $\overline B$. Interpolating these two bounds gives the upper estimate for $H_r$. At the point $0\in\partial B$ the component equals $r$. At $x_r=(r,0,1-\sqrt{1-r^2})\in\partial B$ it is at most $r/\sqrt2$, and $|x_r|\le 2r$. These two points give the lower estimate.
\end{proof}
Thus the distance $H^{1/(1-b)}$ in Theorem~\ref{rough-natural-core} is optimal up to constants. A weighted Schauder estimate on all of $B$ would give an ordinary local H\"older estimate for $Du_r$ near $re$, since the distance weight is strictly positive there.

\begin{proposition}[GPT Astra 6.3][A planar counterexample]\label{planar-rough-sharp}
The assertions concerning the traces and minimizers in Theorem~\ref{rough-natural-core-sharp} hold on $B_1(e_2)\subset\R^2$ for a smooth strongly polyconvex integrand $\F\colon\R^{7\times2}\to\R$ equal to a strictly convex quadratic polynomial outside a ball.
\end{proposition}
\begin{proof}
Use the map $U\colon\R^2\to\R^6$ of Guerra and Tione~\cite[Theorem~1.2 and Section~3]{GT}. Identifying $\R^2$ with $\mathbb C$ and $\R^6$ with $\mathbb C^3$, we have
\[
 U(te^{i\theta})=(t^{1+i}e^{i\theta},t^{1+2i}e^{i\theta},t^{1+3i}e^{3i\theta}),
 \qquad U(0)=0 .
\]
Here $t^{i\ell}=\exp(i\ell\log t)$ for $t>0$. The map is Lipschitz, smooth off zero and not differentiable at zero. Their smooth strongly polyconvex integrand $\F_*$ has bounded Hessian, is nonnegative and vanishes on $DU$ almost everywhere. On the unit disk $U$ is the unique minimizer with its trace. With $e=e_2$, choose a planar cutoff $\chi$ as above and let $w(y)=\chi(y-e)U(y-e)$. Take
\[
 \varphi(y)=\arg(y_1+i(y_2+1)),\qquad q(y)=D\varphi(y)=\frac{J(y+e)}{|y+e|^2},\qquad J(s,t)=(-t,s).
\]
The branch $0<\varphi<\pi$ is bounded and harmonic on the upper half-plane and $|D\varphi|\le1$ there. The formula for $q$ again defines a diffeomorphism of punctured planes. Let $0\le\vartheta\le1$ be a smooth cutoff with $\{\vartheta=1\}=\overline B_{1/32}(e)$ and support in $B_{1/16}(e)$. Choose a smooth matrix field $M_0$ equal to $Dw$ off $B_{1/32}(e)$ by multiplying $Dw$ by a cutoff vanishing near $e$. Regard $M_0$ and $\vartheta$ as functions of $q$ using the diffeomorphism and extend them by zero at $q=0$. They are smooth with compact support away from $q=0$. Define
\[
 S(P,q)=\vartheta(q)\F_*(P)+(1-\vartheta(q))|P-M_0(q)|^2 .
\]
For a common $\eta>0$ the function $S(\cdot,q)-\eta|\cdot|^2$ is polyconvex for every $q$. Also $S\ge0$ and $S(Dw(y),D\varphi(y))=0$ almost everywhere. Indeed, wherever $\vartheta>0$ the cutoff defining $w$ is constant one, and wherever $\vartheta<1$ we have $M_0=Dw$.

Put $\widetilde S=\mathsf M_1(S,a_0|P|^2-c_0)$, choosing $a_0>\eta$ large enough to dominate the uniform quadratic upper growth of $S$ and then $c_0$ large enough to have $\widetilde S=S$ for $|P|\le1+\|Dw\|_\infty$. At large $|P|$ it agrees with $a_0|P|^2-c_0$ uniformly in $q$, and for $q$ outside a compact set it is independent of $q$. Thus its Hessian is bounded and uniformly continuous. The smooth maximum commutes with subtraction of $\eta|P|^2$ from both arguments and is convex and nondecreasing in them. Hence $\widetilde S(\cdot,q)-\eta|\cdot|^2$ is still polyconvex.

We claim that
\[
 \G(P,q)=\widetilde S(P,q)+\tfrac\Lambda2|q|^2
\]
is strongly polyconvex for large $\Lambda$. Write $m(P)$ for the vector of the fifteen two-row determinants of $P\in\R^{6\times2}$. For fixed $q$ take a supporting plane to the convex representation in $(P,m(P))$ at the given point. Restoring $\eta|P|^2$ gives $B\in\R^{6\times2}$ and $c\in\R^{15}$ such that
\[
 \widetilde S(P+Z,q)-\widetilde S(P,q)
 \geq B:Z+c\cdot(m(P+Z)-m(P))+\eta|Z|^2 .
\]
If $K$ bounds the mixed and $q$ derivatives of order two of $\widetilde S$, Taylor's formula at $(P+Z,q)$ yields
\[
 \begin{split}
 \G(P+Z,q+s)-\G(P,q)\geq{}&
 B:Z+c\cdot(m(P+Z)-m(P))+\partial_q\G(P,q)\cdot s\\
 &+\eta|Z|^2-K|Z||s|+\tfrac{\Lambda-K}{2}|s|^2 .
 \end{split}
\]
Choose $\Lambda$ so that the last line dominates $\tau(|Z|^2+|s|^2)$ for some $\tau>0$. Subtracting $\tau(|P|^2+|q|^2)$ from $\G$ gives at each point a lower support affine in $(P,m(P),q)$ with equality there. The supremum of these supports gives the required convex representation, independent of the minors involving the last row. These supports also give~\eqref{H2} directly, since the increments of the minors integrate to zero for zero-trace variations.

This supremum is finite everywhere. To see this keep $q$ fixed and note that every $(P,Y)$ is a convex combination of points $(P',m(P'))$. For each of the fifteen coordinates $j$ choose $Z_j$ supported on the corresponding two rows with determinant $15(Y-m(P))_j$ there. All the other determinants of $Z_j$ vanish. Averaging the two graph points for $P\pm Z_j$ gives $(P,m(P)+m(Z_j))$, and averaging these midpoints over $j$ gives $(P,Y)$. Convexity now bounds the supremum at $(P,Y,q)$ by the average of its finite values on the graph. The same observation ensures finiteness of the representation used to obtain the first supporting plane.

As in the preceding proof take the smooth maximum $\F$ of $\G$ and a strictly convex quadratic polynomial in $(P,q)$ so that $\F=\G$ on a neighbourhood of the attained gradients and $\F$ agrees with the polynomial outside a ball. Subtracting a common small quadratic before taking the maximum again preserves polyconvexity.

On $r^{-1}B_1(e)$ the pair $(w,\varphi)$ minimizes the integral with integrand $\G$ for its trace. Indeed $\widetilde S$ is nonnegative and vanishes on its gradients, while $\varphi$ minimizes the scalar Dirichlet integral. Equality forces the last component to be $\varphi$. For the first six components, say $v$, it forces $S(Dv,D\varphi)=0$ almost everywhere. On the connected complement of $\overline B_{1/32}(e)$ this gives $Dv=Dw$ and the outer trace fixes the additive constant. In the inner disk $\F_*(Dv)=0$ and $v$ has the trace of $U(\cdot-e)$. Paste $v$ on this disk into $U(\cdot-e)$ on $B_1(e)\subset r^{-1}B_1(e)$. The resulting map still has zero $\F_*$-energy and the same trace as the translated Guerra--Tione minimizer. Their uniqueness theorem gives $v=w$ also on the inner disk. Since $\F\geq\G$ with equality on the gradients of $(w,\varphi)$, uniqueness persists for $\F$.

By dilation $u_r(x)=r(w(x/r),\varphi(x/r))$ is the unique minimizer on $B_1(e)$ for its trace. Its Lipschitz constant is bounded by that of $(w,\varphi)$ on the upper half-plane. Its first six components vanish on the boundary and the map fails to be differentiable at $re$. The only nonzero component of its trace is bounded by $\pi r$ and has Lipschitz constant at most one. At $0$ and $(r,1-\sqrt{1-r^2})$ its values differ by at least $cr$, since the angle at the latter point is $\arctan(1+(1-\sqrt{1-r^2})/r)$ whereas the angle at $0$ is $\pi/2$. This gives the two bounds for the trace norm as before.
\end{proof}

We end by returning to the G\aa rding inequality. In Theorem~\ref{rough-natural-core-sharp} uniform convexity gives~\eqref{GI} without a lower-order term. In the planar example the inequality fails at the unique minimizer for every $r$. Indeed, since $\F''$ is bounded, Corollary~\ref{spatial-regularity} would otherwise give a locally H\"older continuous gradient at $re$. Thus even for one fixed strongly polyconvex integrand, uniqueness and a uniform Lipschitz bound on the minimizers do not imply~\eqref{GI}, however small the smooth boundary data are in $\mathrm C^b$ for a fixed $0<b<1$.

\renewcommand{\baselinestretch}{0.90}


\begin{thebibliography}{99}
\setlength{\itemsep}{0pt}
\raggedright
\bibitem{AF87} E.~Acerbi and N.~Fusco: A regularity theorem for minimizers of quasiconvex integrals. \textit{Arch.~Ration.~Mech.~Anal.} \textbf{99} (1987), 261--281. \href{https://doi.org/10.1007/BF00284509}{doi:10.1007/BF00284509}.
\bibitem{AF89} E.~Acerbi and N.~Fusco: Local regularity for minimizers of non convex integrals. \textit{Ann.~Scuola Norm.~Sup.~Pisa Cl.~Sci.} (4) \textbf{16} (1989), no.~4, 603--636.
\bibitem{Acquistapace92} P.~Acquistapace: On BMO regularity for linear elliptic systems. \textit{Ann.~Mat.~Pura Appl.} (4) \textbf{161} (1992), 231--269. \href{https://doi.org/10.1007/BF01759640}{doi:10.1007/BF01759640}.
\bibitem{Agazzi26} A.~Agazzi, K.~Astala, R.~Ba\~nuelos, G.~Bruno, G.~Cassese, D.~Faraco, A.~Guerra, M.~Hormozi, B.~Kirchheim, A.~Koski, V.~Kova\v{c}, J.~Kristensen, F.~Pasqualotto, I.~Prause, E.~Saksman, V.~\v{S}ver\'ak, L.~Sz\'ekelyhidi, R.~Tione, A.~Volberg and H.~Yang: Sharp higher integrability theory, Part I: The $\mathrm L^p$-norm of the Beurling--Ahlfors transform. Preprint (2026). \href{https://arxiv.org/abs/2609.28311v2}{arXiv:2609.28311v2}.
\bibitem{ADN64} S.~Agmon, A.~Douglis and L.~Nirenberg: Estimates near the boundary for solutions of elliptic partial differential equations satisfying general boundary conditions II. \textit{Comm.~Pure Appl.~Math.} \textbf{17} (1964), 35--92.
\bibitem{Be} L.~Beck: Boundary regularity results for variational integrals. \textit{Q.~J.~Math.} \textbf{62} (2011), no.~4, 791--824. \href{https://doi.org/10.1093/qmath/haq019}{doi:10.1093/qmath/haq019}.
\bibitem{Beck13} L.~Beck: Regularity versus singularity for elliptic problems in two dimensions. \textit{Adv.~Calc.~Var.} \textbf{6} (2013), 415--432. \href{https://doi.org/10.1515/acv-2012-0004}{doi:10.1515/acv-2012-0004}.
\bibitem{BG} W.T.~Bitew and Y.~Grabovsky: Higher regularity of uniform local minimizers in Calculus of Variations. \textit{Proc.~Amer.~Math.~Soc.} \textbf{145} (2017), no.~12, 5215--5222. \href{https://doi.org/10.1090/proc/13639}{doi:10.1090/proc/13639}.
\bibitem{BLR25} S.~Buccheri, T.~Leonori and J.D.~Rossi: The best approximation of a given function in $\mathrm L^2$-norm by Lipschitz functions with gradient constraint. \textit{Adv.~Calc.~Var.} \textbf{18} (2025), no.~1, 49--71. \href{https://doi.org/10.1515/acv-2023-0058}{doi:10.1515/acv-2023-0058}.
\bibitem{CamposThesis} J.~Campos Cordero: \textit{Regularity and uniqueness in the calculus of variations}. DPhil thesis, University of Oxford, 2014. \href{https://doi.org/10.5287/ora-yr1zjpm2a}{doi:10.5287/ora-yr1zjpm2a}.
\bibitem{CamposJFA} J.~Campos Cordero: Boundary regularity and sufficient conditions for strong local minimizers. \textit{J.~Funct.~Anal.} \textbf{272} (2017), no.~11, 4513--4587. \href{https://doi.org/10.1016/j.jfa.2017.02.027}{doi:10.1016/j.jfa.2017.02.027}.
\bibitem{CamposQJM} J.~Campos Cordero: Partial regularity for local minimizers of variational integrals with lower-order terms. \textit{Q.~J.~Math.} \textbf{73} (2022), no.~3, 805--847. \href{https://doi.org/10.1093/qmath/haab056}{doi:10.1093/qmath/haab056}.
\bibitem{CCKK} J.~Campos Cordero, B.~Kirchheim, J.~Kol\'a\v r and J.~Kristensen: Convexity and uniqueness in the calculus of variations. Preprint, 2026.
\bibitem{CampKoum} J.~Campos Cordero and K.~Koumatos: Necessary and sufficient conditions for the strong local minimality of extremals on a class of non-smooth domains. \textit{ESAIM Control Optim. Calc. Var.} \textbf{26} (2020), no.~49, 34pp. \href{https://doi.org/10.1051/cocv/2019019}{doi:10.1051/cocv/2019019}.
\bibitem{CKPdN11} M.~Carozza, J.~Kristensen and A.~Passarelli di Napoli: Higher differentiability of minimizers of convex variational integrals. \textit{Ann.~Inst.~H.~Poincar\'e Anal.~Non Lin\'eaire} \textbf{28} (2011), 395--411. \href{https://doi.org/10.1016/j.anihpc.2011.02.005}{doi:10.1016/j.anihpc.2011.02.005}.
\bibitem{CKPdN21} M.~Carozza, J.~Kristensen and A.~Passarelli di Napoli: A trace preserving operator and applications. \textit{J.~Math.~Anal.~Appl.} \textbf{501} (2021), no.~1, Paper No.~124170. \href{https://doi.org/10.1016/j.jmaa.2020.124170}{doi:10.1016/j.jmaa.2020.124170}.
\bibitem{CK17} C.Y.~Chen and J.~Kristensen: On coercive variational integrals. \textit{Nonlinear Anal.} \textbf{153} (2017), 213--229. \href{https://doi.org/10.1016/j.na.2016.09.011}{doi:10.1016/j.na.2016.09.011}.
\bibitem{CRW76} R.R.~Coifman, R.~Rochberg and G.~Weiss: Factorization theorems for Hardy spaces in several variables. \textit{Ann.~of Math.} (2) \textbf{103} (1976), 611--635. \href{https://doi.org/10.2307/1970954}{doi:10.2307/1970954}.
\bibitem{Dacorogna} B.~Dacorogna: \textit{Direct Methods in the Calculus of Variations}. Second edition. Applied Mathematical Sciences \textbf{78}, Springer, 2008.
\bibitem{DV13} J.~Dan\v e\v cek and E.~Viszus: \href{https://ejde.math.txstate.edu/Volumes/2013/121/danecek.pdf}{Regularity on the interior for the gradient of weak solutions to nonlinear second-order elliptic systems}. \textit{Electron.~J.~Differential Equations} \textbf{2013} (2013), no.~121, 1--17.
\bibitem{DF22} C.~De Filippis: Quasiconvexity and partial regularity via nonlinear potentials. \textit{J.~Math.~Pures Appl.} (9) \textbf{163} (2022), 11--82. \href{https://doi.org/10.1016/j.matpur.2022.05.001}{doi:10.1016/j.matpur.2022.05.001}.
\bibitem{DKK24} C.~De Filippis, L.~Koch and J.~Kristensen: Quantified Legendreness and the regularity of minima. \textit{Arch.~Ration.~Mech.~Anal.} \textbf{248} (2024), no.~4, article~69, 51~pp. \href{https://doi.org/10.1007/s00205-024-02008-5}{doi:10.1007/s00205-024-02008-5}.
\bibitem{DFKMS} C.~De Filippis, J.~Kristensen, G.~Mingione and A.~Strong: The singular set of minima of multiple integrals. \href{https://arxiv.org/abs/2609.11546v2}{arXiv:2609.11546v2}, 3 October 2026.
\bibitem{Thelin84} F.~de Th\'elin: Quelques r\'esultats d'existence et de non-existence pour une E.D.P. elliptique non lin\'eaire. \textit{C.~R.~Acad.~Sci.~Paris S\'er.~I Math.} \textbf{299} (1984), no.~18, 911--914.
\bibitem{Thelin86} F.~de Th\'elin: Sur l'espace propre associ\'e \`a la premi\`ere valeur propre du pseudo-laplacien. \textit{C.~R.~Acad.~Sci.~Paris S\'er.~I Math.} \textbf{303} (1986), no.~8, 355--358.
\bibitem{DGG00} F.~Duzaar, A.~Gastel and J.F.~Grotowski: Partial regularity for almost minimizers of quasi-convex integrals. \textit{SIAM J.~Math.~Anal.} \textbf{32} (2000), 665--687. \href{https://doi.org/10.1137/S0036141099374536}{doi:10.1137/S0036141099374536}.
\bibitem{DG00} F.~Duzaar and J.F.~Grotowski: Optimal interior partial regularity for nonlinear elliptic systems: the method of $\mathbb A$-harmonic approximation. \textit{Manuscripta Math.} \textbf{103} (2000), 267--298. \href{https://doi.org/10.1007/s002290070007}{doi:10.1007/s002290070007}.
\bibitem{DGK04} F.~Duzaar, J.F.~Grotowski and M.~Kronz: Partial and full boundary regularity for minimizers of functionals with nonquadratic growth. \textit{J.~Convex Anal.} \textbf{11} (2004), no.~2, 437--476.
\bibitem{DM04} F.~Duzaar and G.~Mingione: Regularity for degenerate elliptic problems via $p$-harmonic approximation. \textit{Ann.~Inst.~H.~Poincar\'e Anal.~Non Lin\'eaire} \textbf{21} (2004), 735--766. \href{https://doi.org/10.1016/j.anihpc.2003.09.003}{doi:10.1016/j.anihpc.2003.09.003}.
\bibitem{DM09} F.~Duzaar and G.~Mingione: Harmonic type approximation lemmas. \textit{J.~Math.~Anal.~Appl.} \textbf{352} (2009), 301--335. \href{https://doi.org/10.1016/j.jmaa.2008.09.076}{doi:10.1016/j.jmaa.2008.09.076}.
\bibitem{DS02} F.~Duzaar and K.~Steffen: Optimal interior and boundary regularity for almost minimizers to elliptic variational integrals. \textit{J.~Reine Angew.~Math.} \textbf{546} (2002), 73--138. \href{https://doi.org/10.1515/crll.2002.046}{doi:10.1515/crll.2002.046}.
\bibitem{Ev1} L.C.~Evans: Quasiconvexity and partial regularity in the calculus of variations. \textit{Arch.~Ration.~Mech.~Anal.} \textbf{95} (1986), 227--252.
\bibitem{FBS} J.~Fern\'andez Bonder and A.M.~Salort: On the first eigenvalue of the generalized Laplacian. \textit{Michigan Math.~J.}, to appear. \href{https://arxiv.org/abs/2403.05933}{arXiv:2403.05933}.
\bibitem{FM05} I.~Fonseca and J.~Mal\'y: From Jacobian to Hessian: distributional form and relaxation. \textit{Riv.~Mat.~Univ.~Parma} (7) \textbf{4*} (2005), 45--74.
\bibitem{Fusco15} N.~Fusco: The quantitative isoperimetric inequality and related topics. \textit{Bull.~Math.~Sci.} \textbf{5} (2015), 517--607. \href{https://doi.org/10.1007/s13373-015-0074-x}{doi:10.1007/s13373-015-0074-x}.
\bibitem{FH85} N.~Fusco and J.E.~Hutchinson: $\mathrm C^{1,\alpha}$ partial regularity of functions minimising quasiconvex integrals. \textit{Manuscripta Math.} \textbf{54} (1985), 121--143. \href{https://doi.org/10.1007/BF01171703}{doi:10.1007/BF01171703}.
\bibitem{FH86} N.~Fusco and J.E.~Hutchinson: Partial regularity for solutions of variational problems. In: \textit{Miniconference on Geometry and Partial Differential Equations} (Canberra, 1985). Proceedings of the Centre for Mathematical Analysis, Australian National University \textbf{10} (1986), 57--67.
\bibitem{GiaquintaMartinazzi} M.~Giaquinta and L.~Martinazzi: \textit{An Introduction to the Regularity Theory for Elliptic Systems, Harmonic Maps and Minimal Graphs}. Second edition. Appunti, Scuola Normale Superiore di Pisa (Nuova Serie) \textbf{11}, Edizioni della Normale, 2012.
\bibitem{GM86} M.~Giaquinta and G.~Modica: Partial regularity of minimizers of quasiconvex integrals. \textit{Ann.~Inst.~H.~Poincar\'e Anal.~Non Lin\'eaire} \textbf{3} (1986), 185--208.
\bibitem{GH} D.~Gilbarg and L.~H\"ormander: Intermediate Schauder estimates. \textit{Arch.~Ration.~Mech.~Anal.} \textbf{74} (1980), no.~4, 297--318. \href{https://doi.org/10.1007/BF00249677}{doi:10.1007/BF00249677}.
\bibitem{Giusti} E.~Giusti: \textit{Direct Methods in the Calculus of Variations}. World Scientific, 2003.
\bibitem{GK19} F.~Gmeineder and J.~Kristensen: Partial regularity for $\mathrm{BV}$ minimizers. \textit{Arch.~Ration.~Mech.~Anal.} \textbf{232} (2019), no.~3, 1429--1473. \href{https://doi.org/10.1007/s00205-018-01346-5}{doi:10.1007/s00205-018-01346-5}.
\bibitem{GK24} F.~Gmeineder and J.~Kristensen: Quasiconvex functionals of $(p,q)$-growth and the partial regularity of relaxed minimizers. \textit{Arch.~Ration.~Mech.~Anal.} \textbf{248} (2024), no.~5, article~80, 125~pp. \href{https://doi.org/10.1007/s00205-024-02013-8}{doi:10.1007/s00205-024-02013-8}.
\bibitem{GM} Y.~Grabovsky and T.~Mengesha: Sufficient conditions for strong local minima: the case of $\mathrm{C}^1$ extremals. \textit{Trans.~Amer.~Math.~Soc.} \textbf{361} (2009), no.~3, 1495--1541.
\bibitem{GT} A.~Guerra and R.~Tione: A singular minimizer of a smooth strongly polyconvex functional in two dimensions. \href{https://arxiv.org/abs/2609.32404v1}{arXiv:2609.32404v1}, 26 September 2026.
\bibitem{HileStan99} G.N.~Hile and A.~Stanoyevitch: Gradient bounds for harmonic functions Lipschitz on the boundary. \textit{Appl.~Anal.} \textbf{73} (1999), 101--113. \href{https://doi.org/10.1080/00036819908840767}{doi:10.1080/00036819908840767}.
\bibitem{Hormander} L.~H\"ormander: The boundary problems of physical geodesy. \textit{Arch.~Ration.~Mech.~Anal.} \textbf{62} (1976), 1--52. \href{https://doi.org/10.1007/BF00251855}{doi:10.1007/BF00251855}. Correction: \textbf{65} (1977), 395.
\bibitem{Irving} C.~Irving: $\mathrm{BMO}$ $\varepsilon$-regularity results for solutions to Legendre--Hadamard elliptic systems. \textit{Calc.~Var.~Partial Differential Equations} \textbf{62} (2023), no.~5, article~166, 42~pp. \href{https://doi.org/10.1007/s00526-023-02492-9}{doi:10.1007/s00526-023-02492-9}.
\bibitem{JansonComm} S.~Janson: Mean oscillation and commutators of singular integral operators. \textit{Ark.~Mat.} \textbf{16} (1978), 263--270. \href{https://doi.org/10.1007/BF02386000}{doi:10.1007/BF02386000}.
\bibitem{Jones80} P.W.~Jones: Extension theorems for BMO. \textit{Indiana Univ.~Math.~J.} \textbf{29} (1980), 41--66. \href{https://doi.org/10.1512/iumj.1980.29.29005}{doi:10.1512/iumj.1980.29.29005}.
\bibitem{Kalayanamit} P.~Kalayanamit: \textit{Problems of stability and well-posedness in the calculus of variations and related PDEs}. DPhil thesis, University of Oxford, 2022. \href{https://doi.org/10.5287/ora-z6gapxedq}{doi:10.5287/ora-z6gapxedq}.
\bibitem{KnopsStuart} R.J.~Knops and C.A.~Stuart: Quasiconvexity and uniqueness of equilibrium solutions in nonlinear elasticity. \textit{Arch.~Ration.~Mech.~Anal.} \textbf{86} (1984), 233--249.
\bibitem{KS19} K.~Koumatos and S.~Spirito: Quasiconvex elastodynamics: weak-strong uniqueness for measure-valued solutions. \textit{Comm.~Pure Appl.~Math.} \textbf{72} (2019), 1288--1320. \href{https://doi.org/10.1002/cpa.21801}{doi:10.1002/cpa.21801}.
\bibitem{KoVi} K.~Koumatos and A.P.~Vikelis: $\mathcal A$-quasiconvexity, G\aa rding inequalities, and applications in PDE constrained problems in dynamics and statics. \textit{SIAM J.~Math.~Anal.} \textbf{53} (2021), no.~4, 4178--4211. \href{https://doi.org/10.1137/20M1345128}{doi:10.1137/20M1345128}.
\bibitem{Kri99} J.~Kristensen: On the non-locality of quasiconvexity. \textit{Ann.~Inst.~H.~Poincar\'e Anal.~Non Lin\'eaire} \textbf{16} (1999), 1--13. \href{https://doi.org/10.1016/S0294-1449(99)80006-7}{doi:10.1016/S0294-1449(99)80006-7}.
\bibitem{Kri15} J.~Kristensen: A necessary and sufficient condition for lower semicontinuity. \textit{Nonlinear Anal.} \textbf{120} (2015), 43--56. \href{https://doi.org/10.1016/j.na.2015.02.018}{doi:10.1016/j.na.2015.02.018}.
\bibitem{KPS} J.~Kristensen, A.~Prosi\'nski and A.~Strong: Regularity for minimizers of mixed-smoothness variational integrals. \textit{Nonlinear Anal.}, accepted for publication. \href{https://arxiv.org/abs/2610.15844}{arXiv:2610.15844}, 2026.
\bibitem{KT03} J.~Kristensen and A.~Taheri: Partial regularity of strong local minimizers in the multi-dimensional calculus of variations. \textit{Arch.~Ration.~Mech.~Anal.} \textbf{170} (2003), 63--89.
\bibitem{Kronz} M.~Kronz: Boundary regularity for almost minimizers of quasiconvex variational problems. \textit{NoDEA Nonlinear Differential Equations Appl.} \textbf{12} (2005), no.~3, 351--382. \href{https://doi.org/10.1007/s00030-005-0018-3}{doi:10.1007/s00030-005-0018-3}.
\bibitem{LO77} H.B.~Lawson, Jr. and R.~Osserman: Non-existence, non-uniqueness and irregularity of solutions to the minimal surface system. \textit{Acta Math.} \textbf{139} (1977), 1--17. \href{https://doi.org/10.1007/BF02392232}{doi:10.1007/BF02392232}.
\bibitem{Lindqvist93} P.~Lindqvist: On non-linear Rayleigh quotients. \textit{Potential Anal.} \textbf{2} (1993), no.~3, 199--218. \href{https://doi.org/10.1007/BF01048505}{doi:10.1007/BF01048505}.
\bibitem{MS16} C.~Mooney and O.~Savin: Some singular minimizers in low dimensions in the calculus of variations. \textit{Arch.~Ration.~Mech.~Anal.} \textbf{221} (2016), 1--22. \href{https://doi.org/10.1007/s00205-015-0955-x}{doi:10.1007/s00205-015-0955-x}.
\bibitem{Morrey52} C.B.~Morrey, Jr.: Quasi-convexity and the lower semicontinuity of multiple integrals. \textit{Pacific J.~Math.} \textbf{2} (1952), no.~1, 25--53. \href{https://doi.org/10.2140/pjm.1952.2.25}{doi:10.2140/pjm.1952.2.25}.
\bibitem{Rindler18} F.~Rindler: \textit{Calculus of Variations}. Universitext, Springer, Cham, 2018. \href{https://doi.org/10.1007/978-3-319-77637-8}{doi:10.1007/978-3-319-77637-8}.
\bibitem{Schmidt08} T.~Schmidt: Regularity of minimizers of $\mathrm W^{1,p}$-quasiconvex variational integrals with $(p,q)$-growth. \textit{Calc.~Var.~Partial Differential Equations} \textbf{32} (2008), 1--24.
\bibitem{SS18} J.~Sivaloganathan and S.J.~Spector: On the uniqueness of energy minimizers in finite elasticity. \textit{J.~Elasticity} \textbf{133} (2018), 73--103. \href{https://doi.org/10.1007/s10659-018-9671-8}{doi:10.1007/s10659-018-9671-8}.
\bibitem{Spadaro} E.N.~Spadaro: Non-uniqueness of minimizers for strictly polyconvex functionals. \textit{Arch.~Ration.~Mech.~Anal.} \textbf{193} (2009), 659--678.
\bibitem{SpectorTaylor} D.E.~Spector and S.J.~Spector: Taylor's theorem for functionals on BMO with application to BMO local minimizers. \textit{Quart.~Appl.~Math.} \textbf{79} (2021), 409--417. \href{https://doi.org/10.1090/qam/1586}{doi:10.1090/qam/1586}.
\bibitem{Stein} E.M.~Stein: \textit{Singular Integrals and Differentiability Properties of Functions}. Princeton Mathematical Series~30, Princeton University Press, Princeton, NJ, 1970.
\bibitem{Strichartz80} R.S.~Strichartz: Bounded mean oscillation and Sobolev spaces. \textit{Indiana Univ.~Math.~J.} \textbf{29} (1980), 539--558. \href{https://doi.org/10.1512/iumj.1980.29.29041}{doi:10.1512/iumj.1980.29.29041}.
\bibitem{Strichartz81} R.S.~Strichartz: Traces of BMO--Sobolev spaces. \textit{Proc.~Amer.~Math.~Soc.} \textbf{83} (1981), no.~3, 509--513. \href{https://doi.org/10.1090/S0002-9939-1981-0627680-8}{doi:10.1090/S0002-9939-1981-0627680-8}.
\bibitem{SY00} V.~\v Sver\'ak and X.~Yan: A singular minimizer of a smooth strongly convex functional in three dimensions. \textit{Calc.~Var.~Partial Differential Equations} \textbf{10} (2000), no.~3, 213--221. \href{https://doi.org/10.1007/s005260050151}{doi:10.1007/s005260050151}.
\bibitem{SY02} V.~\v Sver\'ak and X.~Yan: Non-Lipschitz minimizers of smooth uniformly convex functionals. \textit{Proc.~Natl.~Acad.~Sci.~USA} \textbf{99} (2002), 15269--15276. \href{https://doi.org/10.1073/pnas.222494699}{doi:10.1073/pnas.222494699}.
\bibitem{Taheri03} A.~Taheri: Quasiconvexity and uniqueness of stationary points in the multi-dimensional calculus of variations. \textit{Proc.~Amer.~Math.~Soc.} \textbf{131} (2003), 3101--3107. \href{https://doi.org/10.1090/S0002-9939-03-06852-7}{doi:10.1090/S0002-9939-03-06852-7}.
\bibitem{Valent} T.~Valent: \textit{Boundary Value Problems of Finite Elasticity: Local Theorems on Existence, Uniqueness, and Analytic Dependence on Data}. Springer Tracts in Natural Philosophy \textbf{31}, Springer-Verlag, New York, 1988. \href{https://doi.org/10.1007/978-1-4612-3736-5}{doi:10.1007/978-1-4612-3736-5}.
\bibitem{Widman67} K.-O.~Widman: Inequalities for the Green function and boundary continuity of the gradient of solutions of elliptic differential equations. \textit{Math.~Scand.} \textbf{21} (1967), 17--37. \href{https://doi.org/10.7146/math.scand.a-10841}{doi:10.7146/math.scand.a-10841}.
\bibitem{Widman71} K.-O.~Widman: H\"older continuity of solutions of elliptic systems. \textit{Manuscripta Math.} \textbf{5} (1971), 299--308. \href{https://doi.org/10.1007/BF01367766}{doi:10.1007/BF01367766}.
\bibitem{Zhang91} K.~Zhang: Energy minimizers in nonlinear elastostatics and the implicit function theorem. \textit{Arch.~Ration.~Mech.~Anal.} \textbf{114} (1991), no.~2, 95--117. \href{https://doi.org/10.1007/BF00375399}{doi:10.1007/BF00375399}.
\bibitem{Zhang92} K.~Zhang: Remarks on quasiconvexity and stability of equilibria for variational integrals. \textit{Proc.~Amer.~Math.~Soc.} \textbf{114} (1992), 927--930. \href{https://doi.org/10.1090/S0002-9939-1992-1037211-6}{doi:10.1090/S0002-9939-1992-1037211-6}.
\end{thebibliography}
\end{document}